\documentclass[11pt,a4paper]{article}
\usepackage[T1]{fontenc}
\usepackage[margin=29mm,top=27mm,bottom=28mm,headheight=15pt,headsep=13pt]{geometry}
\usepackage{amsmath,amsthm,mathtools,newtxtext,newtxmath}
\usepackage{enumitem,fancyhdr,xcolor}
\definecolor{ink}{RGB}{22,67,88}
\usepackage{booktabs,tikz,microtype}
\usepackage{array,placeins,needspace}
\usetikzlibrary{arrows.meta,calc,angles,quotes,positioning}
\definecolor{teal}{HTML}{006961}
\definecolor{rust}{HTML}{A34520}
\usepackage[colorlinks=true,linkcolor=ink,citecolor=ink,urlcolor=ink]{hyperref}
\newcommand{\PaperTitle}{Matroid Valuations and the Geometry of Cyclic Flats}
\ifdefined\pdfglyphtounicode
  \pdfglyphtounicode{ij}{0069 006A}
  \begingroup
  \def\mapoperator#1#2{%
    \pdfglyphtounicode{#1text}{#2}\pdfglyphtounicode{#1display}{#2}}
  \mapoperator{product}{220F}       \mapoperator{summation}{2211}
  \mapoperator{intersection}{22C2}  \mapoperator{union}{22C3}
  \mapoperator{logicaland}{22C0}    \mapoperator{logicalor}{22C1}
  \mapoperator{unionsq}{2A06}       \mapoperator{circlemultiply}{2A02}
  \def\mapdelimiter#1#2{%
    \pdfglyphtounicode{#1big}{#2}\pdfglyphtounicode{#1Big}{#2}%
    \pdfglyphtounicode{#1bigg}{#2}\pdfglyphtounicode{#1Bigg}{#2}}
  \mapdelimiter{parenleft}{0028}    \mapdelimiter{parenright}{0029}
  \mapdelimiter{bracketleft}{005B}  \mapdelimiter{bracketright}{005D}
  \mapdelimiter{braceleft}{007B}    \mapdelimiter{braceright}{007D}
  \mapdelimiter{floorleft}{230A}    \mapdelimiter{floorright}{230B}
  \mapdelimiter{ceilingleft}{2308}  \mapdelimiter{ceilingright}{2309}
  \pdfglyphtounicode{parenlefttpA}{239B}\pdfglyphtounicode{parenrighttpA}{239E}
  \pdfglyphtounicode{parenleftexA}{239C}\pdfglyphtounicode{parenrightexA}{239F}
  \pdfglyphtounicode{parenleftbtA}{239D}\pdfglyphtounicode{parenrightbtA}{23A0}
  \endgroup
\fi
\hypersetup{bookmarksdepth=2,pdftitle={\PaperTitle},pdfauthor={Miao Wang and Suijie Wang},
  pdfkeywords={Matroid valuations, cyclic flats, base polytopes, Schubert coefficients, beta invariant, nested matroids, paving matroids},
  pdfsubject={Cyclic chains, volume, Schubert coefficients and faces of matroid polytopes}}
\setlist[enumerate]{label=(\roman*),ref=\roman*,leftmargin=2em,itemsep=2pt,topsep=4pt}
\numberwithin{equation}{section}
\numberwithin{figure}{section}
\newcommand{\abs}[1]{\lvert #1\rvert}

\newtheorem{theorem}{Theorem}[section]
\newtheorem{mainresult}[theorem]{Theorem}

\newtheorem{lemma}[theorem]{Lemma}
\newtheorem{proposition}[theorem]{Proposition}
\newtheorem{corollary}[theorem]{Corollary}
\theoremstyle{definition}
\newtheorem{definition}[theorem]{Definition}
\newtheorem{example}[theorem]{Example}
\theoremstyle{remark}
\newtheorem{remark}[theorem]{Remark}
\newcommand{\R}{\mathbb R}
\newcommand{\Z}{\mathbb Z}
\newcommand{\aff}{\operatorname{aff}}
\newcommand{\cl}{\operatorname{cl}}
\newcommand{\rk}{\operatorname{rk}}
\newcommand{\conv}{\operatorname{conv}}
\newcommand{\ind}{\mathbf 1}
\newcommand{\lab}{\overline{\Omega}_{r,n}}
\newcommand{\unlab}{\Omega_{r,n}}
\newcommand{\cB}{\mathcal B}
\newcommand{\cD}{\mathcal D}
\newcommand{\GF}{G(M,N)}
\newcommand{\FP}{\mathscr B_{r,E}}
\newcommand{\MP}{\overline\Omega_{r,E}^{\,\circ}}
\newcommand{\allfl}{\mathscr F_{r,E}}
\newcommand{\Lfl}{\mathscr L_{r,E}}
\newcommand{\vf}{\mathbf v}
\newcommand{\ptM}{\mathbf p}
\DeclareMathOperator{\Span}{span}
\DeclareMathOperator{\face}{face}
\DeclareMathOperator{\supp}{supp}

\colorlet{Ink}{ink}
\colorlet{Teal}{teal}
\colorlet{Ochre}{rust}
\colorlet{ochre}{rust}
\newcommand{\Q}{\mathbb Q}
\newcommand{\one}{\mathbf 1}
\newcommand{\Pol}{\mathsf P}
\newcommand{\Relax}{\mathsf B}
\newcommand{\Cf}{\mathcal F}
\newcommand{\Hyp}{\mathcal H}
\newcommand{\stab}{\operatorname{STAB}}
\newcommand{\fracp}{\operatorname{FRAC}}
\newcommand{\xc}{\operatorname{xc}}
\newcommand{\Ftwo}{\mathbb F_2}

\newcommand{\tocgroup}[1]{\addtocontents{toc}{\protect\par\protect\medskip
  \protect\noindent\protect\textbf{#1}\protect\par\protect\nobreak\protect\smallskip}}
\makeatletter
\newcommand{\setsectionlevel}[1]{%
  \def\toclevel@section{#1}%
  \edef\toclevel@subsection{\number\numexpr#1+1\relax}}
\makeatother
\newcommand{\majorpart}[4]{%
  \par\FloatBarrier
  \Needspace{13\baselineskip}%
  \stepcounter{part}%
  \pdfbookmark[0]{#1}{matroidpart.\arabic{part}}%
  \tocgroup{#1}%
  \section*{#1}%
  \noindent\emph{Sections~\ref{#2}--\ref{#3}.}\enspace #4\par}

\begin{document}
\thispagestyle{plain}
{\centering
{\LARGE\bfseries \PaperTitle\par}
\vspace{\baselineskip}
{\large Miao Wang and Suijie Wang\par}
{\small School of Mathematics, Hunan University, Changsha 410082, Hunan, P. R. China\par}
{\small
\href{mailto:miaowangmath@hnu.edu.cn}{\texttt{miaowangmath@hnu.edu.cn}}\qquad
\href{mailto:wangsuijie@hnu.edu.cn}{\texttt{wangsuijie@hnu.edu.cn}}\par}
}

\vspace{.55\baselineskip}
{\linespread{1}\selectfont\setlength{\leftmargini}{0pt}
\begin{abstract}
We prove the conjecture of Hamre, Schr\"oter, Vecchi and Verkama
that the normalized volume of a connected matroid $M$ of rank $r$
on $n\ge2$ elements satisfies ${V(M)\ge\binom{n-2}{r-1}\beta(M)}$,
where $\beta$ is Crapo's beta invariant. Equality holds exactly
for the minimal matroid and $U_{2,4}$. The difference is maximal
precisely for sparse paving matroids. This proves Hamre's conjecture
that a connected matroid is sparse paving if and only if its non-hook
Schubert coefficients agree with those of the uniform matroid.

On matroids without loops or coloops, normalized volume functions
and their iterated commutators span the real invariant valuations
that vanish on lower-dimensional base polytopes. For $r\ge3$ and
corank $q\ge2$, we recover every point of the unlabeled coloopless
paving face from $q-1$ Schubert coefficients. This number is optimal
for affine recovery. On the face without loops or coloops in rank
three, $n=8$ is the first size at which the dimension-$(n-1)$
Schubert vector fails to determine all invariant additive valuations.

In the polytope of all labeled matroids of fixed rank on a given
ground set, the smallest face containing any two vertices is affinely
isomorphic to a cube. In the unlabeled polytope we characterize
nested vertices and prove that every clique of them spans a simplex
face. We determine the maximum number of cyclic flats in ranks three
and four. Without a rank constraint the best sparse paving construction
is asymptotically optimal for almost all ground-set sizes.
\end{abstract}}
\vspace{.7\baselineskip}

\setcounter{tocdepth}{1}
\makeatletter
{\small\linespread{.88}\selectfont
 \setlength{\medskipamount}{4pt plus 1pt minus 1pt}%
 \setlength{\smallskipamount}{1.6pt plus .5pt minus .5pt}%
 \renewcommand*\l@section{\@dottedtocline{1}{0em}{2.1em}}
 \medskip
 {\noindent\large\bfseries\contentsname\par}
 \smallskip
 \@starttoc{toc}}
\makeatother

\par\vfill
\noindent\begin{minipage}{\textwidth}
\footnotesize
\hrule width .28\linewidth height .4pt
\smallskip
\end{minipage}\par
\newpage

\setsectionlevel{0}
\section{Introduction}\label{sec:intro}

A matroid base polytope determines its bases. Averaging its indicator
over all permutations of the ground set forgets the labels. We ask
what information is lost if we also identify functions that agree
outside a finite union of lower-dimensional polytopes.

Consider two cuts of the hypersimplex
\[
             \Delta(3,6)=\{x\in[0,1]^6:\textstyle\sum_i x_i=3\}.
\]
The hyperplane $x_1+x_2+x_3=1$ cuts it into two matroid base
polytopes. On the lower side $\{1,2,3\}$ is a cyclic flat of rank
one. On the upper side $\{4,5,6\}$ is a cyclic flat of rank two.
Cutting instead at $x_1+x_2=1$ gives cyclic flats of sizes two and four.

For each cut, take the midpoint of the two indicators in the real
vector space of functions and average over labels. The counts of
cyclic flats of each size distinguish the resulting points.
Yet the sum of the two indicators in each pair is the indicator
of $\Delta(3,6)$ plus the indicator of the section. Thus every
real invariant valuation $f$ vanishing on lower-dimensional base
polytopes takes the value $f(U_{3,6})/2$ at both points, where
$U_{3,6}$ is the uniform matroid.

Three results describe the relation between valuations and faces.
Theorem~\ref{main:volume} determines both extrema of the difference
between normalized volume and a multiple of the beta invariant.
Theorem~\ref{main:columns} gives a minimal set of Schubert coefficients
that recovers the coloopless paving face. Before averaging, the
smallest face containing two matroid points is always a cube
(Theorem~\ref{thm:pairintro} and Theorem~\ref{thm:cube}). Its
dimension leads to the packing problem in Theorem~\ref{main:cyclic}.

\subsection{Coordinates and complementary cuts}

Unless otherwise stated, fix an $n$-element set $E$ and a rank
$1\le r<n$, and put $q=n-r$. Write $U=U_{r,n}$ for the uniform
matroid, whose bases
are all $r$-subsets of $E$. For a rank-$r$ matroid $M$ on $E$, let
$\rho_M$ be its rank function and $\cB(M)$ its set of bases. Put
\[
     P(M)=\conv\{\ind_B:B\in\cB(M)\},\qquad
     \ptM_M=\ind_{P(M)}.
\]
Here $\ind_B$ is the incidence vector of $B$ and $\ind_{P(M)}$
is the indicator function of $P(M)$. Write $x(F)=\sum_{e\in F}x_e$
and $\Delta=\Delta(r,n)=P(U)$. We normalize volume in the affine lattice
$x(E)=r$ so that a unimodular simplex has volume one.

A matroid valuation satisfies the signed subdivision formula
\eqref{eq:matroid-valuation}. It is \emph{invariant} if relabeling
preserves its value and \emph{additive} if it vanishes whenever
$\dim P(M)<n-1$. Valuations in the introduction take real values.

The convex hull of the $\ptM_M$ is the polytope $\lab$ of all
labeled matroids of rank $r$ on $E$~\cite{FF}. Averaging over
permutations sends $\ptM_M$ to a point $q_M$ of the unlabeled
polytope $\unlab=\conv\{q_M\}$. Invariant valuations extend
affinely to $\unlab$ and separate its points. Thus they determine
$q_M$, although nonisomorphic matroids can have the same image.

A loop belongs to no basis and a coloop to every basis. A circuit
is a minimal dependent set. A matroid is simple if it has no loops
or two-element circuits. Restriction $M|F$ keeps ranks on subsets
of $F$, and contraction $M/F$ has rank
$\rho_{M/F}(Y)=\rho_M(F\cup Y)-\rho_M(F)$ for $Y\subseteq E\setminus F$.
A flat contains every element whose addition preserves its rank.
A hyperplane is a flat of rank $r-1$. A flat is \emph{cyclic} if
it is a union of circuits, equivalently if its restriction has no
coloops. Write $\mathcal Z^\circ(M)$ for
the nonempty proper cyclic flats. Each such $F$ has type
\[
                 t(F)=(s,b)=(\rho_M(F),|F|-\rho_M(F)).
\]
Rank and nullity both increase strictly along a chain of cyclic
flats. Let $z_D(M)$ count chains in $\mathcal Z^\circ(M)$ with
prescribed type list $D$, including $z_\varnothing(M)=1$.
A matroid is \emph{nested} if its cyclic flats form a chain.
For each feasible list $D$, let $N_D$ be the nested matroid,
up to isomorphism, whose nonempty proper cyclic flats have type
list $D$. Thus $N_\varnothing=U$.

Derksen and Fink~\cite{DF} constructed the universal invariant
valuation. Expansions in terms of nested matroids appear in
Hampe~\cite{Hampe}, Ferroni~\cite{FerroniChains} and Ferroni
and Fink~\cite[Theorem~2.13]{FF}. Here the change of coordinates is
given by the sublist relation
$z_D(N_A)=\ind\{D\subseteq A\}$.
Theorem~\ref{thm:cycinc} gives its integral inverse. Marking a
flat $F$ in a chain splits the list into two chains, one in
$M|F$ and one in $M/F$. On matroids without loops or coloops,
moving the mark accounts for all linear relations among the
resulting counts (Theorem~\ref{thm:cut26}).

We call the pair (rank, corank) the bidegree. For $t=(s,b)$ with
$1\le s<r$ and $1\le b<q$, put $\bar t=(r-s,q-b)$. Given invariant
functions $f,g$ on matroids of bidegrees $t,\bar t$, respectively,
define
\[
    (f*g)(M)=\sum_{t(F)=t} f(M|F)g(M/F),\qquad
                     [f,g]=f*g-g*f ,
\]
where the sum runs over $F\in\mathcal Z^\circ(M)$ of type $t$.
In $g*f$ the summation type is $\bar t$.

\begin{mainresult}[Volume and jumps]\label{main:jumps}
On matroids without loops or coloops, every real invariant
additive valuation is a linear combination of normalized volume
and iterated commutators of the volume functions in smaller
bidegrees. The coefficient of volume is unique.
\end{mainresult}

Derksen and Fink~\cite[Theorem~1.7]{DF} identify the algebra of
rational invariant valuations and the Lie algebra of rational
additive invariants with completed free algebras on two generators.
Our result gives a geometric recursion over $\R$ in each positive
rank and corank (Theorem~\ref{thm:jumps} and Corollary~\ref{cor:volgen}).
Across $x(F)=s$, the jump of an averaged indicator is a scalar
multiple of a commutator of evaluations on the two minors.
These jumps determine the function on the open regions up to
a common constant, which is fixed by its integral.

A matroid is \emph{elementary split} if its nonempty proper cyclic
flats are pairwise incomparable~\cite{BKS}. Ferroni and
Schr\"oter~\cite[Theorem~B]{FSTutte} proved that on this class every
invariant valuation is a linear specialization of the Tutte polynomial.
On the corresponding face of $\unlab$ without loops or coloops,
the only nonconstant cyclic chain counts are $m_t=z_{(t)}$.
The Tutte polynomial therefore determines every point of this face.

In the opening example the first cut pairs $(1,2)$ with $(2,1)$,
and the second pairs $(1,1)$ with $(2,2)$. The Tutte polynomial
distinguishes the two midpoints, but no invariant additive valuation
does. The next theorem identifies the common kernel of these
valuations on the direction space of the face.

\begin{mainresult}[The additive kernel]\label{main:opposite}
Two points on the elementary split face without loops or coloops
agree on every invariant additive valuation if and only if their
coordinate difference $\delta=(\delta_t)_t$ satisfies
\[
             \delta_t=\delta_{\bar t}\quad\text{for all }t,
             \qquad \sum_t\delta_t=0.
\]
\end{mainresult}

At each intermediate cyclic flat both minors are uniform. Thus
commutators measure $m_t-m_{\bar t}$. Once these differences
are fixed, volume determines $\sum_t m_t$. Theorem~\ref{thm:splitker}
computes the dimension of this kernel for any set of allowed types.

\subsection{A volume comparison and its equality cases}

A matroid is connected if $\rho_M(S)+\rho_M(E\setminus S)>r$
for every proper nonempty $S$. Write $V(M)$ for the normalized
$(n-1)$-volume of $P(M)$. With Crapo's beta invariant put
\[
  \beta(M)=(-1)^r\sum_{X\subseteq E}(-1)^{|X|}\rho_M(X),
  \qquad \mathfrak d(M)=V(M)-\binom{n-2}{r-1}\beta(M).
\]
The \emph{minimal matroid} $T_{r,n}$ is obtained from $U_{r,r+1}$
by replacing one element by a parallel class of size $q$~\cite{FerroniT}.
A matroid is \emph{paving} if every $(r-1)$-set is independent.
The bases of the dual are the complements of the original bases.
A matroid is \emph{sparse paving} if it and its dual are paving.
A circuit-hyperplane is a set that is both a circuit and a hyperplane.

\begin{mainresult}[The two extrema]\label{main:volume}
For every connected matroid of rank $r$ on $n$ elements,
\[
           0\le\mathfrak d(M)\le\mathfrak d(U).
\]
Equality on the left holds precisely for $T_{r,n}$ and $U_{2,4}$
up to isomorphism. Equality on the right holds precisely for
sparse paving matroids.
\end{mainresult}

Hamre, Schr\"oter, Vecchi and Verkama~\cite[Conjecture~6.5]{HSVV}
conjectured the lower bound and its equality cases. The inequality
alone also follows from the degree identity and the Schur positivity
theorem of Larson and Stapledon~\cite{LS26}. Our proof in
Section~\ref{sec:volbeta} chooses a greedy basis with weights
$\beta(M\setminus e)$. Pyramids with this basis as apex give the
bound, its equality cases and, for $r,q\ge3$, a quantitative
gap. The proof does not require Schur positivity.

For the upper bound we use the corank subdivision. For any
invariant additive valuation $f$ and any loopless coloopless
matroid $M$, it gives
\begin{equation}\label{eq:introloss}
       f(U)-f(M)=\sum_{F\in\mathcal Z^\circ(M)}
                        f\big((M/F)\square(M|F)\big).
\end{equation}
A basis of the free product $(M/F)\square(M|F)$ meets
$E\setminus F$ in an independent set of $M/F$ and $F$ in a
spanning set of $M|F$ (Lemma~\ref{lem:outside}). For
$f=\mathfrak d$ each summand is nonnegative and vanishes exactly
when $F$ is a circuit-hyperplane. This gives the upper equality
case. Section~\ref{sec:mixedcost} computes the beta invariant
of each cell from Tutte coefficients of the two minors.

\subsection{How much of a matroid do Schubert coefficients retain?}

Let $\eta$ be a partition of $n-1$ in an $r$ by $q$ rectangle.
Write $\eta^c$ for its complement rotated by $180^\circ$ and
$d_{\eta^c}(M)$ for the corresponding Schubert coefficient of the
matroid Chow class. We take the component of dimension $n-1$,
which vanishes on disconnected matroids. The hook $h=(q,1^{r-1})$
gives $d_{h^c}(M)=\beta(M)$. Weighting the remaining coefficients
by the numbers of standard tableaux of their respective shapes
$\eta$ gives $\mathfrak d(M)$ (Lemma~\ref{lem:chow}).
For connected $M$, agreement with $U$ at all non-hook shapes
therefore forces sparse paving. Hamre proved the other implication
and conjectured the equivalence~\cite[Theorem~1.1 and Conjecture~1.3]{Hamre}. The link between the
two conjectures was noted in~\cite[\S6.4]{HSVV}.

For paving matroids of rank at least two, the coefficients at
shapes with a full first row satisfy
\[
 \frac{\beta(M)}{\beta(U)}
 \le \frac{d_{\eta^c}(M)}{d_{\eta^c}(U)}\le 1
       \qquad(\eta_1=q).
\]
Theorem~\ref{thm:fullrow26} proves this directly by counting
tableaux. When $q>r$, shapes with a full first row give too few
independent functions to distinguish all points of the coloopless
paving face. For $r\ge3$ we can instead use shapes with a full
first column, that is, with exactly $r$ rows.

\begin{mainresult}[Schubert recovery]\label{main:columns}
For $r\ge3$ and $q\ge2$, the list~\eqref{eq:smallfamily} of $q-1$ Schubert
coefficients recovers every invariant valuation on the coloopless
paving face. Each shape $\eta$ has a full first column.
The number $q-1$ is minimal for affine recovery on this face.
\end{mainresult}

The proof of Theorem~\ref{thm:colrec} relates the last descent of a
standard tableau to the multiplicity of one letter in a semistandard
tableau. Two triangular changes of columns reduce the inversion to a
system of equations on a path and a single independent equation.

For $r\ge3$ and $q\ge2$, restrict the face in
Theorem~\ref{main:opposite} to matroids whose nonempty proper cyclic
flats have rank $1$ or $r-1$. Adding one shape to~\eqref{eq:smallfamily}
gives $q$ Schubert coefficients with exactly the same kernel on this
subface as all invariant additive valuations (Theorem~\ref{thm:boundary}).
When $r=3$ this covers the entire face. For $(r,n)=(3,8)$ the following table gives the affine
dimensions of the three images. All rows exclude loops and coloops.
\begin{center}
\small
\renewcommand{\arraystretch}{1.14}
\begin{tabular}{@{}lrrr@{}}
\toprule
Domain & All invariant valuations & Additive invariants & Schubert coefficients\\
\midrule
Paving face & $4$ & $4$ & $4$\\
Elementary split face & $8$ & $5$ & $5$\\
Full face & $14$ & $7$ & $6$\\
\bottomrule
\end{tabular}
\end{center}
A hyperplane is large if it contains at least $r$ elements.
Here the four possible sizes of large hyperplanes are $3,4,5,6$.
There are eight types of nonempty proper cyclic flats and six
two-member lists. This gives the first column by
Proposition~\ref{prop:hereditary}. Theorems~\ref{thm:colrec}
and~\ref{thm:boundary} give the two
face calculations. For the last row, the direct sum
$U_{1,2}\oplus U_{2,6}$ gives the zero vector in both additive
images, so the dimensions are the ranks in
Corollary~\ref{cor:rankthreecompare}. Thus all additive information
on the elementary split face is present in the Schubert vector.
On the full face without loops or coloops, a double commutator
separates two convex combinations with the same Schubert vector
(Example~\ref{ex:witness}).

\subsection{Which points span a face?}

The counts $z_D$ distinguish a nested point by its single maximal
list. Bonin~\cite[p.~46]{BoninSlides26} asked which of these points
are vertices. His free-product criteria include an obstruction
involving consecutive pairs of increments~\cite[Corollary~4.9
and Theorem~4.10]{BoninFP}. The full test involves consecutive
blocks of arbitrary length.

\begin{mainresult}[Nested vertices]\label{main:nested}
Let $(a_i,b_i)_{i=1}^m$ be the successive rank and nullity
increments of a nested matroid, including the steps from
$\varnothing$ and to $E$. Assume all increments are positive.
The point is a vertex of $\unlab$ exactly when, for every $i<j$,
\[
               a_i<\sum_{k=i+1}^j a_k
        \qquad\text{or}\qquad
               b_j<\sum_{k=i}^{j-1} b_k.
\]
Every clique of nested vertices spans a simplex face.
\end{mainresult}

Corollary~\ref{cor:bonin26} gives the vertex criterion.
Theorem~\ref{thm:branch26} tests whether two lists can occur as
branches in the cyclic-flat lattice of a single matroid. Such
branches give a midpoint identity. In their absence an integer-valued
valuation exposes the simplex. Corollary~\ref{cor:branchends} treats
loops and coloops.

For the labeled problem let $\allfl$ consist of all chains
$\varnothing=F_0\subsetneq F_1\subsetneq\cdots\subsetneq F_r=E$.
For loopless $M$, the entry of $\vf_M$ at such a chain is one if
every $F_i$ is a flat of rank $i$ and zero otherwise. Put
\begin{equation}\label{eq:intro-inclusion}
    \MP=\conv\{\vf_M\},\qquad
    \FP=\aff\{\vf_M\}\cap\R_{\ge0}^{\allfl}.
\end{equation}
Here $M$ ranges over loopless rank-$r$ matroids on $E$.
Theorem~\ref{thm:flag-hull} identifies $\MP$ as the integer hull
of $\FP$. The disagreement graph $G(M,N)$ has a vertex for each
subset on which the two ranks differ. Distinct vertices are adjacent
if one contains the other or if they differ by exchanging one
element for another.

\begin{mainresult}[Two labeled vertices]\label{thm:pairintro}
For loopless $M,N$ the minimal face through $\vf_M,\vf_N$
coincides in $\MP$ and $\FP$. It is an affine cube with one independent
choice of ranks per component of $G(M,N)$.
\end{mainresult}

Theorem~\ref{thm:cube} also allows loops. It answers the labeled
part of Ferroni and Fink's adjacency question~\cite[Question~7.4]{FF}.
For the unlabeled polytope, Section~\ref{sec:trades} gives a
certificate of nonadjacency of polynomial size at fixed rank when
$n$ is given in unary. Finding such a certificate is a separate
algorithmic problem.

Let $C(M,N)$ denote the smallest labeled face containing the two
matroid points. Define $M^\sharp$ by taking as bases all $r$-sets
except the circuit-hyperplanes of $M$.

\begin{mainresult}[Projection to the sparse paving face]\label{main:sharp}
For $r,q\ge2$, the map $M\mapsto M^\sharp$ induces an affine
retraction onto the sparse paving face. On $C(U,M)$ it keeps
one cube coordinate for each circuit-hyperplane of $M$.
For $r,q\ge3$ and $M$ without loops or coloops,
\[
 \min\left\{\binom{n-3}{r-1},\binom{n-3}{r-2}\right\}
 \dim C(M^\sharp,M)\le\mathfrak d(U)-\mathfrak d(M).
\]
\end{mainresult}

The discarded coordinates correspond to components containing
no circuit-hyperplane (Theorem~\ref{thm:retract}). Corollary~\ref{cor:metricbound}
bounds their number using the beta invariants of the cells
in~\eqref{eq:introloss}.

Three vertices can behave differently. For a finite simple graph
$G$ write $\stab(G)$ for the convex hull of its stable-set indicators
and $\fracp(G)$ for the relaxation in $[0,1]^{V(G)}$ defined by
$x_i+x_j\le1$ on edges.

\begin{mainresult}[Three labeled vertices]\label{main:three}
For every finite simple graph $G$ and every integer $r\ge2$, there
exist a finite ground set $E$ and three isomorphic rank-$r$ paving
matroids on $E$ that are pairwise adjacent in both polytopes
in~\eqref{eq:intro-inclusion}. Let $F$ and $F'$ be the smallest
faces containing the three vertices in $\MP$ and $\FP$, respectively.
The same equations define subfaces of $F$ and $F'$ affinely
isomorphic to $\stab(G)$ and $\fracp(G)$, respectively.
The triple may be chosen so that the image of $F$ under label
averaging is a nondegenerate segment.
\end{mainresult}

The first construction in Section~\ref{sec:compare} uses
$r-2+18(|V(G)|+|E(G)|+3)$ labels. Every matroid at a vertex
of $F$ has a rational realization, and the three specified
vertices have the same image under averaging. A second construction
makes all large hyperplanes have the same size, giving the segment
in Theorem~\ref{thm:oneline}. The face $F$ can still have extension
complexity $2^{\Omega(\sqrt n)}$ (Corollary~\ref{cor:linecomplexity}).

\subsection{The unweighted extremal problem}

For $2\le r\le n-2$, let $A_r(n)$ be the largest size of a
family of $r$-sets on $n$ labels in which no $(r-1)$-set occurs
twice. This packing number equals both the largest dimension of
$C(M,N)$ and the largest number of circuit-hyperplanes
(Theorem~\ref{thm:max}). Bonin and de Mier
\cite[Problem~6.2]{BdM} ask how many cyclic flats a matroid
on $n$ elements can have when there is no rank restriction.

Let $z_{n,r}$ be the maximum number of cyclic flats of a rank-$r$
matroid on $n$ elements, including the end flats when cyclic.
Put $z_n=\max_r z_{n,r}$ and, for $n\ge4$,
$A(n)=\max_{2\le r\le n-2}A_r(n)$. For $n\ge3$, let $D(n)$
be the largest size of a family of triples on $n$ points in which
each pair occurs at most once. Thus $D(n)=A_3(n)$ for $n\ge5$.

\begin{mainresult}[Cyclic-flat maxima]\label{main:cyclic}
The exact values in ranks three and four are
\[
 \begin{aligned}
 z_{n,3}&=2+\max\left\{D(n),\binom{\lfloor n/2\rfloor+1}{2}\right\}
                   &&(n\ge6),\\
 z_{n,4}&=2+\left\lfloor nD(n-1)/4\right\rfloor &&(n\ge8).
 \end{aligned}
\]
For fixed $0<\theta<1$, outside $O_\theta(N^\theta)$ integers
$n\in[N,2N]$,
\[
              z_n=2+A(n)+O_\theta\!\left(\frac{A(n)}{\log n}\right).
\]
\end{mainresult}

Section~\ref{sec:rankthreecalc} explains the contribution from
parallel classes in rank three. In rank four the quadruple
packing theorem of Bao and Ji~\cite{BaoJi} attains our upper bound
(Theorem~\ref{thm:rankfour}). For higher ranks a weighted
contraction argument gives the conditional equality criterion in
Theorem~\ref{thm:higherrank}. Theorem~\ref{thm:mostorders} bounds the number of ground-set
sizes for which a maximizer has a short circuit or cocircuit.
The exact value of $z_n$ remains open in general.

\subsection*{Organization}
Sections~\ref{sec:local}--\ref{sec:split} develop flag and cyclic
chain coordinates and use them to study additive valuations.
The volume inequality in Section~\ref{sec:volbeta} can be read
independently. Sections~\ref{sec:schubert}--\ref{sec:cost26}
relate equality in this inequality to Schubert coefficients and
to the Tutte polynomial.

Sections~\ref{sec:proof}--\ref{sec:compare} study faces before
and after averaging. Section~\ref{sec:proof}
treats pairs of labeled vertices, Sections~\ref{sec:nested}
and~\ref{sec:trades} address unlabeled adjacency, and
Section~\ref{sec:compare} shows how the geometry changes for three
labeled vertices.

Sections~\ref{sec:cyclic} and~\ref{sec:fixed} use the packing
number from Section~\ref{sec:proof} to bound the number of cyclic
flats, first without a rank constraint and then at fixed rank.
We conclude in Section~\ref{sec:closing}
with open questions on Schubert coefficients, unlabeled adjacency
and the maximum number of cyclic flats.

\setsectionlevel{1}
\majorpart{Valuations and cyclic chains}{sec:local}{sec:split}{%
A complete flag records how
rank changes as labels are added. A chain of cyclic flats records
rank inequalities defining a nested matroid. Passing between these
coordinates lets us compare a valuation on individual matroids
with its values on a face of the averaged polytope.}

\section{Flag coordinates and the nonnegative relaxation}\label{sec:local}
A complete flag records the successive closures in a greedy ordering.
We first recover the base-polytope indicator from such flags.
We then ask when a valuation can be written as a nonnegative
combination of flag indicators. The answer involves a relaxation
of the labeled polytope whose integer points we determine below.

Fix a set $E$ of size $n$ and a rank $1\le r\le n$. For a matroid
$M$ on $E$, write $\rho_M(S)=\rk_M S$ for the size of a maximal
independent subset of $S$. We use the rank axioms throughout.
Rank vanishes on the empty set, increases by zero or one on
adjoining a label, and is submodular. The closure of $S$ is
\[
 \cl_M(S)=\{e\in E:\rho_M(S\cup\{e\})=\rho_M(S)\}.
\]
The closed sets form the lattice $\mathcal L(M)$ of flats ordered
by inclusion. We omit the subscript $M$ when it is clear.
Restriction $M|F$ keeps the ranks of subsets of $F$, and
$\rho_{M/F}(Y)=\rho_M(F\cup Y)-\rho_M(F)$ for $Y\subseteq E\setminus F$.
We write $M\setminus e$ for deletion and
$\rho^*(X)=|X|-r+\rho(E\setminus X)$ for the dual rank.

\subsection{Matroid-polytope valuations}

Our convention for the Tutte polynomial is
\[
       T_M(x,y)=\sum_{S\subseteq E}
       (x-1)^{r-\rho_M(S)}(y-1)^{|S|-\rho_M(S)}.
\]

Recall that the base polytope of $M$ is
\[
 P(M)=\conv\{\mathbf 1_B:B\text{ is a basis of }M\}
       \subseteq\R^E.
\]
A \emph{matroid subdivision} of $P(M)$ is a polyhedral subdivision all
of whose cells are matroid base polytopes on the same ground set and of
the same rank. If $Q$ is a cell, write $M_Q$ for its matroid.

\begin{definition}
A function $f$ on matroids of fixed rank on $E$, with values in an
abelian group, is a \emph{matroid valuation} if for every matroid
subdivision $\mathcal S$ of $P(M)$,
\begin{equation}\label{eq:matroid-valuation}
 f(M)=\sum_{Q\in\mathcal S_{\rm int}}
       (-1)^{\dim P(M)-\dim Q}f(M_Q),
\end{equation}
where $\mathcal S_{\rm int}$ consists of the nonempty cells not
contained in the relative boundary of $P(M)$, including those of
smaller dimension. A vector-valued map is valuative if each
coordinate is valuative.
\end{definition}

Derksen and Fink's universal isomorphism-invariant valuation
$\mathcal G$ specializes to the Tutte polynomial~\cite{DF}.
Ardila, Fink and Rinc\'on described valuations arising from subset
ranks and basis activities~\cite{AFR}. Bonin and Kung showed that
$\mathcal G(M)$ and the catenary data of $M$ determine one
another~\cite{BK}. The latter count maximal chains of flats by
the sizes of their successive increments. For applications to
large classes of matroids see~\cite{FS}. We use the indicator
coordinates of Ferroni and Fink~\cite{FF} and the flag coordinates
of Hampe~\cite{Hampe}.

For every rank-$r$ matroid on $E$, let
\[
 \mathbf p_M=\ind_{P(M)} .
\]
By Derksen and Fink~\cite{DF}, real-valued subdivision valuations
are precisely the linear functionals on the span of the indicators
$\mathbf p_M$. The labeled polytope $\lab$ of Ferroni and
Fink~\cite{FF} is their convex hull in this model.
For each $r$-set $B$, evaluation at $\ind_B$ gives one if $B$
is a basis and zero otherwise. These evaluations distinguish
matroids, so no $\mathbf p_M$ is a convex combination of the others.
Averaging over permutations of $E$ sends $\lab$ onto the unlabeled
polytope $\unlab$. Different isomorphism classes can have the same
image $q_M$, and some $q_M$ are not vertices.

\subsection{Rank words}

For a permutation $\pi$ of $E$ let $S_i^\pi$ be the set of its
first $i$ elements. Index the standard basis vectors by the possible
rank words $(\rho_M(S_i^\pi))_{i=1}^n$, and let $v_\pi(M)$ be the
vector indexed by the word of $M$ in order $\pi$.
Put $v(M)=(v_\pi(M))_\pi$. We give a direct inverse to the
rank-chain description of valuations~\cite{AFR,DF}.

\begin{lemma}\label{lem:coords}
The assignments $\mathbf p_M\mapsto v(M)$ and $v(M)\mapsto \mathbf p_M$ extend
linearly. The indicators of prescribed ranks along any fixed chain,
and the rank of any subset, are therefore linear functionals of $\mathbf p_M$.
\end{lemma}
\begin{proof}
Choose an integer base $b>r+1$ and consider the linear form
$L(x)=\sum_{i=1}^n b^{n-i} x(S_i^\pi)$, where $x(S)=\sum_{e\in S}x_e$.
A greedy basis attains all prefix ranks at once. The maximum of $L$
on $P(M)$ is an integer encoding the word. The test that this maximum
is at least $a$ is linear on indicators. Indeed intersect with the
closed halfspace $L\ge a$ and take the additive Euler characteristic
with compact supports, which is one on nonempty compact convex polytopes
and zero on the empty set. Equivalently, use a common finite polyhedral
decomposition and sum the indicator values on relatively open cells
with signs $(-1)^{\dim}$. Differencing successive integer thresholds
isolates a word.

Conversely, on $x(E)=r$ we have
\begin{equation}\label{eq:inverse}
 \mathbf p_M(x)=\sum_{X_1\subsetneq\cdots\subsetneq X_j}
 (-1)^j\prod_{i=1}^j \ind\{x(X_i)>\rho_M(X_i)\},
\end{equation}
where the sum includes the empty chain and uses nonempty proper subsets.
Off this hyperplane put the answer equal to zero.
By the rank inequalities of Edmonds~\cite{Edmonds}, $x$ lies
in $P(M)$ exactly when no inequality is violated.
For sufficiency, order an arbitrary linear objective decreasingly and
express it as a multiple of $x(E)$ plus a nonnegative combination of
prefix sums. A greedy basis attains the resulting upper bound, so
separation proves the assertion.

If the poset of violations is nonempty, choose a minimizer $D$ of the
submodular function $f(X)=\rho_M(X)-x(X)$. For every violation $X$,
\[
 f(X\cup D)\le f(X)+f(D)-f(X\cap D)\le f(X)<0 .
\]
Thus $X\mapsto X\cup D$ is an ascending closure operator on the
poset of violations, with image having least element $D$. The identity
and the constant map to $D$ both lie pointwise below this operator.
Comparable order maps induce homotopic maps on order complexes, as
one sees by triangulating the product with an interval. Hence the
order complex is contractible. The sum in~\eqref{eq:inverse} is one
minus its Euler characteristic and therefore vanishes. For any
permutation refining a given chain, the product for that chain is a
sum of indicators of the rank words that violate all its inequalities.
\end{proof}

\subsection{Fixed flat-chain indicators}

We recall the fixed-chain theorem of Ferroni and
Schr\"oter~\cite[Theorem~6.2]{FS}. Fix a chain
\[
 \mathcal S=(S_0\subsetneq S_1\subsetneq\cdots\subsetneq S_m\subseteq E)
\]
and a list of integers $\mathbf r=(r_0,\ldots,r_m)$. The function
\begin{equation}\label{eq:flat-chain-indicator}
 \delta_{\mathcal S,\mathbf r}(M)=
 \begin{cases}
 1,&S_j\text{ is a flat of }M\text{ and }\rk_M(S_j)=r_j
       \text{ for every }j,\\
 0,&\text{otherwise}
 \end{cases}
\end{equation}
is a matroid valuation. The simultaneous conditions matter here,
since products of arbitrary valuations need not be valuative.

Here is a proof that also allows loops. Write the chain as
$F_0,\ldots,F_l$, appending $E$ with rank $r$ if necessary.
No assumption on the rank gaps is needed.

For each consecutive pair $F_j\subsetneq F_{j+1}$ form
\[
 \sum_{F_j\subseteq S\subseteq F_{j+1}}
 (-1)^{|S\setminus F_j|}\ind\{\rho_M(S)=\rho_M(F_j)\}.
\]
This is the indicator that $F_{j+1}\setminus F_j$ misses
$\cl_M(F_j)$. Starting at the flat $E$ and descending shows that
the product is one precisely when every $F_j$ is flat. Multiply by
the prescribed rank tests. In the expansion the intermediate sets
are nested between consecutive members of a single chain, so every
term is linear by Lemma~\ref{lem:coords}. For a complete flag the rank-zero flat $F_0$ is the loop set.
We can therefore treat the loopless case first and then take
a direct sum over the possible loop sets.

\begin{proposition}\label{prop:weighted-chain}
Let $\mathcal S$ range over a finite family of chains in $E$.
Assign to each chain a rank profile $\mathbf r(\mathcal S)$ and
an element $c_{\mathcal S}$ of an abelian group $A$. Then
\[
 M\longmapsto\sum_{\mathcal S}
       c_{\mathcal S}\,\delta_{\mathcal S,\mathbf r(\mathcal S)}(M)
\]
is a matroid valuation.
\end{proposition}
\begin{proof}
For each $\mathcal S$, compose the integer-valued valuation
\eqref{eq:flat-chain-indicator} with the homomorphism
$\Z\to A$ sending $1$ to $c_{\mathcal S}$, then sum over the chains.
In particular $A$ can be the additive group of a rational-function
field in fixed rate parameters.
\end{proof}

We now work with real-valued functions on loopless matroids.
A valuation on this class extends by zero to matroids with loops.
Indeed, every interior cell of a subdivision of a loopless matroid
is loopless, since $x_e=0$ supports a proper face or misses the polytope.
Conversely, a loop of the parent persists throughout its subdivision.
We can therefore apply the indicator description of Derksen and
Fink~\cite{DF} on this class. To study nonnegative representations
we pass to the complete flat flags used in Hampe's intersection
ring~\cite{Hampe}.

For any ordered partition $A_1,\ldots,A_r$ of $E$ into nonempty
blocks the successive unions give a \emph{candidate flag}
$\mathcal F=(\varnothing=F_0\subsetneq\cdots\subsetneq F_r=E)$.
Such a flag is a complete flat flag of $M$ if every $F_j$ is a
flat of rank $j$.

For a matroid $M$ of rank $r$ on $E$, define
\[
 I_{\mathcal F}(M)=
 \begin{cases}
 1,&F_j\text{ is a flat of }M\text{ and }\rk_M(F_j)=j
       \text{ for }0\le j\le r,\\
 0,&\text{otherwise.}
 \end{cases}
\]
The bottom and top conditions are included. In particular, if $M$ has
loops, then $I_{\mathcal F}(M)=0$ because $\varnothing$ is not a flat.

Let $\allfl$ be this set of candidate flags. Write
$\mathscr F(M)$ for the subset of actual flags and put
$\vf_M=(I_{\mathcal F}(M))_{\mathcal F\in\allfl}$.
For matroids with loops, we will explicitly indicate when the larger
coordinate set allowing $F_0\ne\varnothing$ is in use.

\subsection{Recovering ranks from greedy flags}
For a permutation $\pi$ and a candidate $\mathcal F$, put
$b_j=\min_\pi(E\setminus F_{j-1})$ and call the flag greedy for
$\pi$ if $b_j\in A_j$ for every $j$. When it holds, set
$B_\pi(\mathcal F)=\{b_1,\ldots,b_r\}$. In any loopless matroid exactly
one complete flat flag is greedy for $\pi$. Take the closure after
each new independent element. Conversely, the flat of rank $j$ containing
$F_{j-1}$ and $b_j$ must be this closure.

For a prescribed prefix-rank word, sum $I_{\mathcal F}$ over the
greedy candidates for which $B_\pi(\mathcal F)$ has the prescribed
intersection sizes with all prefixes. Since the greedy basis attains
all prefix ranks simultaneously, the sum is the indicator of that word.

\begin{theorem}[Complete flag coordinates]\label{thm:inverse}
On loopless matroids the base-polytope indicators, the complete
flat-flag vectors and every fixed strictly positive diagonal rescaling
of these vectors have the same linear relations.
\end{theorem}

\begin{proof}
By Lemma~\ref{lem:coords}, the vectors $\mathbf p_M$ and $v(M)$
determine each other linearly. The greedy rule expresses each rank-word
indicator as a sum of flag indicators. By the fixed-chain theorem the
latter are linear functionals of the base-polytope indicator. Invertible
diagonal transformations preserve all linear relations.
\end{proof}

For loopless matroids we can express $\mathbf p_M$ directly in terms
of complete flags. For each chain $\mathcal S$ in~\eqref{eq:inverse}
choose a refining order $\pi$, using any fixed order for the empty
chain. For a candidate flag $\mathcal F$ let
$b_j=\min_\pi(E\setminus F_{j-1})$. Retain the term of $\mathcal S$
only if $b_j\in F_j\setminus F_{j-1}$ for every $j$, and replace
each $\rho_M(X)$ in it by $|\{b_1,\ldots,b_r\}\cap X|$. Denote the
sum of retained terms by $K_{\mathcal F}(x)$ on $x(E)=r$, extended
by zero elsewhere. Then
\[
 \mathbf p_M(x)=\sum_{\mathcal F\text{ a complete flat flag of }M}
 K_{\mathcal F}(x).
\]
Indeed, each chain selects the greedy flag of its chosen order,
and the selected basis attains every prefix rank. The function
$K_{\mathcal F}$ depends only on the flag and the chosen orders.

\subsection{A flag determines single-element extensions of a prefix}
A greedy flag also records what would happen if we extended a
prefix by a different label.
For a permutation $\pi$ write $\mathscr G_\pi\subseteq\allfl$ for the
flags greedy for $\pi$ and set
\[
 \Lfl=\Span_{\R}\{\vf_M:M\text{ loopless of rank }r\text{ on }E\}.
\]
For $z\in\Lfl$, the quantity
$\epsilon(z)=\sum_{\mathcal F\in\mathscr G_\pi}z_{\mathcal F}$
is independent of $\pi$, since it is one on each spanning vector.

Write $\rho_z(X)$ for the linear extension to $\Lfl$ of the
rank of $X$ on the columns $\vf_M$.

\begin{lemma}\label{lem:prefix}
Let $z\in\Lfl$ be nonnegative with $\epsilon(z)=1$.
For each order $\pi$, the masses $z_{\mathcal F}$ on $\mathscr G_\pi$
form a probability distribution. For a prefix $S$ the sampled flag
gives a rank and a closure for $S$, together with ranks for all
$S\cup\{a\}$. Their joint law depends only on $S$, and the
rank assigned to each such set $X$ has mean $\rho_z(X)$.
\end{lemma}
\begin{proof}
Read $\pi$ from left to right, starting at $F_0$. At $F_j$, advance
one step if the next element lies outside $F_j$. Greediness places
that element in the next block. On reaching $S$, record $j$ and $F_j$,
and assign $S\cup\{a\}$ the rank $j+\ind\{a\notin F_j\}$.
For $z=\vf_M$, closing after each increase selects the unique
greedy flag of $M$, so these are the actual ranks and closure.
For fixed $\pi$, the mass of each outcome is a sum of coordinates
of $z$. Two orders beginning with the same set $S$ give the same
mass on every $\vf_M$, hence on $\Lfl$. Likewise the rank assigned
to $S\cup\{a\}$ has the same distribution as the rank read from
an order beginning with that larger set. Taking expectations gives
the claimed means.
\end{proof}

The argument also applies to the enlarged flag set if the procedure
starts at the loop set $F_0$. For fixed $F_0$, removing $F_0$ from
each flat gives exactly the flags of the loopless matroid $M\setminus F_0$.

\subsection{Nonnegative flag weights and their integer hull}\label{sec:hull}

In the notation of Lemma~\ref{lem:prefix}, define
\[
 \FP=\{z\in\Lfl:z\ge0,\ \epsilon(z)=1\},
 \qquad \MP=\conv\{\vf_M:M\text{ loopless, rank }r\}.
\]
The equation $\epsilon=1$ cuts out the affine hull of the spanning
vectors, giving \eqref{eq:intro-inclusion}. By Theorem~\ref{thm:inverse}
the second polytope is linearly equivalent to the loopless face of
$\lab$. Indeed the presence of a loop is detected by the vanishing
of a singleton rank, and the sum of the singleton ranks is maximized
exactly on loopless matroids.

For a subspace $L$ of a coordinate space write $L_{\ge0}$ for its
intersection with the nonnegative orthant. Let $\mathcal C\subseteq
\Lfl^*$ be the cone generated by the coordinate functionals.
We say that a valuation \emph{has a nonnegative flag representation}
if its linear extension belongs to $\mathcal C$.

\begin{lemma}\label{c-lem:affine}
Let $Q$ be a nonempty polyhedron in a finite-dimensional affine space $A$, given by
$g_i\ge0$ for $1\le i\le s$ with each $g_i$ affine on $A$.
Every affine $f$ nonnegative on $Q$ is, on $A$, a nonnegative combination of
$1,g_1,\ldots,g_s$.
\end{lemma}
\begin{proof}
The cone $C$ generated by these functions in the vector space of affine functions
is closed. Indeed any nonnegative combination can be reduced to one on an
independent subfamily. If its positive support is dependent, subtract a multiple
of a dependence with at least one positive entry until the first coefficient vanishes.
Thus $C$ is a finite union of closed cones on independent generators.

If $f\notin C$, choose an inner product and a point $p$ of $C$ closest to $f$.
Minimizing on segments from $p$ gives
$\langle p-f,h-p\rangle\ge0$ for $h\in C$. Taking $h=0,2p$ gives
$\langle p-f,p\rangle=0$. Hence the linear functional $\ell(h)=\langle p-f,h\rangle$
is nonnegative on $C$ and negative on $f$. If $\ell(1)=0$, add a sufficiently
small positive multiple of evaluation at a point of $Q$. We may now normalize
$\ell(1)=1$. In affine coordinates this makes $\ell$ evaluation at the point whose
coordinates are the values of $\ell$ on the coordinate functions. That point
satisfies every $g_i\ge0$ but has $f<0$, a contradiction.
\end{proof}

\begin{theorem}\label{thm:flag-hull}
The following statements hold for every $1\le r\le n$.
\begin{enumerate}
\item The polytope $\FP$ lies in the unit cube. Its integer points
are exactly the vectors $\vf_M$. Each of them is a vertex, and
$\MP$ is the integer hull of $\FP$.
\item\label{item:flagpositive} For a matroid valuation $f$, denote its linear extension to
$\Lfl$ by $\widehat f$. Then
\[
  f\in\mathcal C\quad\Longleftrightarrow\quad
       \widehat f(z)\ge0\ \text{for all }z\in\FP .
\]
Testing $f$ on all loopless matroids amounts to testing
$\widehat f$ on $\MP$.
\end{enumerate}
\end{theorem}
\begin{proof}
Every candidate flag is greedy for an order listing its successive
blocks. Hence each coordinate of $z\in\Lfl$ with $z\ge0$ lies
between $0$ and $\epsilon(z)$. This gives the unit-cube bound on
$\FP$ and shows that $\epsilon(z)>0$ whenever $z\ne0$ in this cone.

Let $z$ be integral in $\FP$. For every order the distribution of
Lemma~\ref{lem:prefix} is concentrated on a single flag. Hence every
rank $\rho_z(S)$ is integral. The end ranks are $0,r$, each singleton
has rank one, and each single-element increment is zero or one. To
check submodularity, fix $A$ and distinct $a,b\notin A$, and begin
an order with $A,a,b$. The four ranks on the elementary diamond
\[
 A,\quad A\cup\{a\},\quad A\cup\{b\},\quad A\cup\{a,b\}
\]
can all be read from the selected flag. For $A\cup\{b\}$ use the
extension test at $A$, and for the other three sets use the prefix
ranks. Each reading equals its mean since the flag is deterministic.
The same flag is greedy for the direct sum of the rank-one uniform
matroids on its blocks. The four ranks therefore satisfy the diamond
inequality. Telescoping gives submodularity, so $\rho_z$ is the rank
function of a loopless matroid $M$.

Take a flag with $z_{\mathcal F}=1$ and read the blocks in order.
Each $F_j$ has rank $j$, and every one-element extension outside
$F_j$ has rank $j+1$. Thus $\mathcal F$ is a complete flag of $M$.
Conversely, take any complete flag of $M$ and choose an order for
which it is greedy. The preceding argument shows that the flag
selected by $z$ is also a complete flag of $M$, so uniqueness forces
the two flags to coincide. Hence $z=\vf_M$. A zero-one vector
cannot be a nontrivial convex combination of other points of the
unit cube, proving extremality.

For the second part, the dual in $\Lfl^*$ of $(\Lfl)_{\ge0}$ is
generated by the restrictions of the coordinate functionals, by
Lemma~\ref{c-lem:affine} applied to the homogeneous inequalities
(the constant term is zero at the origin). Normalizing by $\epsilon$ leaves
the sign test unchanged. The last assertion of part~\eqref{item:flagpositive} follows by
convexity.

\end{proof}

We record the balancing equation used below. Fix a flag with one
interior rank missing between $A$ and $B$ and denote by
$\mathcal F(S)$ its refinement at $A\subsetneq S\subsetneq B$. Then
\begin{equation}\label{eq:balance}
 \sum_{\substack{A\subsetneq S\subsetneq B\\ a\in S}}
 z_{\mathcal F(S)}
 =
 \sum_{\substack{A\subsetneq S\subsetneq B\\ b\in S}}
 z_{\mathcal F(S)}
 \qquad(a,b\in B\setminus A).
\end{equation}
This also follows directly on $\vf_M$. If the partial flag occurs,
the differences $S\setminus A$ for the intermediate flats partition
$B\setminus A$ by closure. Otherwise both sums vanish. Extend by
linearity.

\subsubsection*{Extreme rays on the labeled ground set}
In terms of matroids, membership in $\mathcal C$ means that
\begin{equation}\label{eq:local-positive}
 f(M)=\sum_{\mathcal F} c_{\mathcal F}I_{\mathcal F}(M),
 \qquad c_{\mathcal F}\ge0 .
\end{equation}
The coefficients may depend on the labels and any fixed parameters,
but are independent of $M$.

Allowing partial flags of flats of prescribed ranks leaves this cone
unchanged. To see this, complete each interval by
greedily adjoining the first element of the upper endpoint outside
the current flat in a fixed order and closing. For each actual partial
flag the completion is unique, and the tests on candidate completions
involve only block membership. Thus its indicator is a sum of complete
flag indicators. One can append the two endpoints before completing.

\begin{theorem}\label{thm:rays}
Every $I_{\mathcal F}$ generates an extreme ray of $\mathcal C$.
Two such rays coincide exactly when their ordered block lists differ
only by permutations within consecutive runs of singleton blocks.
\end{theorem}
\begin{proof}
For an unordered partition $\mathcal A$ into $r$ blocks let $P_\mathcal A$
denote the direct sum of the rank-one uniform matroids on its blocks.
Its complete flags are exactly the orderings of $\mathcal A$. If
$I_{\mathcal F}$ is expressed as a nonnegative combination of generators,
testing on all $P_\mathcal A$ forces every positive term to have the
same unordered blocks as $\mathcal F$, and their coefficients to sum
to one. A convex combination of zero-one functions can equal a zero-one
function only if every positive term agrees everywhere. The same
partition test rules out nontrivial proportionality.

In an interval consisting of consecutive singleton steps, the associated
restriction after contraction is free, so one can permute these steps.
Conversely, if two orders of the same blocks differ beyond such
permutations, some reversed pair involves a nonsingleton block $B$.
Name the other block $A$ and choose the order in which $A$ precedes $B$.
On $A\cup B$ take a rank-two matroid with parallel classes $A$ and
the individual singletons of $B$. On the remaining blocks take the
rank-one direct summands. The chosen order is a flat flag. The reversed
order includes all of $B$ before $A$, which fails since $B$ spans
$A\cup B$ in this summand.
\end{proof}

\begin{corollary}\label{cor:obstruction}
A valuation in $\mathcal C$ that vanishes on every $P_\mathcal A$
is zero. For $2\le r<n$ there are valuations nonnegative on every
loopless matroid that do not belong to $\mathcal C$.
\end{corollary}
\begin{proof}
Every candidate flag occurs on its partition matroid. For strictness
take Crapo's beta invariant $[x]T_M(x,0)$, which is nonnegative by
basis activities. Each of the $r$ rank-one summands of $P_\mathcal A$
contributes a factor $x$ to $T_{P_\mathcal A}(x,0)$, so this coefficient
vanishes for $r\ge2$. On $U_{r,n}$ it is $\binom{n-2}{r-1}>0$.
The subset expansion gives the alternating rank formula in the
introduction, so the coefficient is valuative by Lemma~\ref{lem:coords}.
\end{proof}

\subsubsection*{Greedy flags and the invariant cone}

Let $M$ be a loopless matroid of
rank $r$ on $E$, and let
\[
 \mathcal F:\quad \varnothing=F_0\subsetneq F_1\subsetneq\cdots
       \subsetneq F_r=E
\]
be a complete flag of flats. Put $A_j=F_j\setminus F_{j-1}$ and
assign positive rates to all elements of $E$. Write
$\lambda(S)=\sum_{e\in S}\lambda_e$. Define
\begin{equation}\label{eq:greedy-flag-weight}
 \omega_\lambda(\mathcal F)
   =\prod_{j=1}^{r}
       \frac{\lambda(A_j)}{\lambda(E\setminus F_{j-1})}.
\end{equation}
Give each label an independent exponential clock of rate $\lambda_e$.
Starting at $\varnothing$, adjoin the first label to ring outside
the current flat and take closure. Given the flag through $F_{j-1}$,
the remaining clocks have independent exponential waiting times by
memorylessness. The next flat is $F_j$ exactly when the first such
label lies in $A_j$, an event of probability
$\lambda(A_j)/\lambda(E\setminus F_{j-1})$. Multiplication gives
\eqref{eq:greedy-flag-weight}. On the fixed set of candidate flags,
the probability at $\mathcal F$ is $\omega_\lambda(\mathcal F)
I_{\mathcal F}(M)$, a valuation by Proposition~\ref{prop:weighted-chain}.

At unit rates, in terms of the successive block sizes $a_j=|A_j|$,
the greedy probability becomes
\[
 \omega_1(\mathcal F)
  =\prod_{j=1}^{r}
     \frac{a_j}{a_j+a_{j+1}+\cdots+a_r}.
\]
Consequently, the block-size distribution of a greedy flag under
a uniform random order is a weighted specialization of the catenary
data, hence of $\mathcal G$~\cite{BK,DF}.

We now pass to isomorphism-invariant functions. For a positive composition
$a=(a_1,\ldots,a_r)$ of $n$ put $s_i=a_1+\cdots+a_i$, $s_0=0$, and
write $c_M(a)$ for the number of complete flat flags of type $a$. Set
\[
 g(a)=\prod_{i=1}^r\frac{a_i}{n-s_{i-1}},\qquad
 p_M(a)=g(a)c_M(a).
\]
By~\eqref{eq:greedy-flag-weight}, $p_M$ is a probability vector.

\begin{lemma}\label{lem:unique}
Every invariant valuation on loopless matroids has a unique expansion
$f(M)=\sum_a p_M(a)f_a$. It belongs to $\mathcal C$ if and only
if all $f_a\ge0$. In particular the invariant part of $\mathcal C$
is simplicial of dimension $\binom{n-1}{r-1}$.
\end{lemma}
\begin{proof}
Average a labeled representation from Theorem~\ref{thm:inverse}
over permutations of $E$. The coefficients now depend only on the
block sizes. Grouping by type gives a linear combination of the
$c_M(a)$, hence of the $p_M(a)$ since $g(a)>0$. Averaging and
rescaling preserve nonnegativity, and each $p_M(a)$ belongs to
$\mathcal C$.

For independence, fix $a$ and a chain $\varnothing=S_0\subsetneq
S_1\subsetneq\cdots\subsetneq S_r=E$ with $|S_i|=s_i$.
Declare $I$ independent if $|I\cap S_i|\le i$ for all $i$.
If no element of a larger independent set $J$ augments $I$, then
$J\setminus I$ lies in the largest prefix $S_h$ tight for $I$.
Since $|J\cap S_h|\le h=|I\cap S_h|$, this contradicts $|J|>|I|$.
These constraints thus define a matroid. Choosing one element per
block gives a basis. Its first $i$ elements remain independent on
adjoining any element outside $S_i$, so $S_i$ is a flat of rank $i$.
For an independent $i$-set $I$, let $S_h$ be the largest prefix
with $|I\cap S_h|=h$. A label outside $I$ fails to augment $I$
exactly when it belongs to $S_h$. Thus $\cl(I)=I\cup S_h$, of size
$i-h+s_h\le s_i$. Every flag of this matroid therefore has prefix
sizes bounded by the $s_i$, and the chosen
flag attains all bounds. Ordering types by a linear extension of
componentwise order on the prefix sizes gives a triangular matrix
of type probabilities with positive diagonal.
\end{proof}

\begin{corollary}\label{cor:types}
Averaging over label permutations maps $\FP$ onto the full probability
simplex on positive compositions of $n$ of length $r$, in the
coordinates $p(a)=g(a)\sum_{\mathcal F\text{ of type }a}z_{\mathcal F}$.
The corresponding image of $\MP$ is the convex hull of the actual
greedy type distributions.
\end{corollary}
\begin{proof}
The coordinates are nonnegative. Averaging $\epsilon(z)=1$ over
all orders gives $\sum_a p(a)=1$. If $z$ is invariant, all entries
of type $a$ are equal. With $N_a$ candidate flags of that type,
the common entry is $p(a)/(g(a)N_a)$. Thus the coordinate map is
injective on invariant vectors.

By Lemma~\ref{lem:unique} the type distributions of matroids span
the entire coordinate space. Hence each standard unit vector is
the image of an invariant vector in $\Lfl$.
The formula for its entries gives nonnegativity and the sum of the
type coordinates gives $\epsilon=1$. Finally, the image of $\MP$
is the convex hull of the images of its generating columns.
\end{proof}

\section{Two integral bases and their geometric interpretation}\label{sec:ordered}
A complete flag of a loopless matroid partitions the labels into
successive increments. A local relation between two consecutive
increments gives our first integral basis. The second uses chains
of cyclic flats. Marking one flat in such a chain separates the
contributions of restriction and contraction.

Fix a total order on $E$ and let $1\le r\le n=|E|$. We work with
loopless matroids unless stated otherwise. A word $[A_1|\cdots|A_r]$
is an ordered partition of $E$ into nonempty blocks. It evaluates
to one on $M$ if the successive unions are flats of ranks
$1,\ldots,r$, and to zero otherwise. We start with integer
coefficients and later pass to real coefficients.

\subsection{Relations, multiplication and normal forms}

In any two consecutive positions with prescribed union $S$ impose
the relation
\begin{equation}\label{eq:gapword}
 \sum_{\substack{A\sqcup B=S\\ e\in A,\ f\in B}}
       \bigl([A|B]-[B|A]\bigr)=0,\qquad e,f\in S,\quad e\ne f.
\end{equation}
The blocks before and after the displayed pair are fixed.
If the surrounding chain occurs, contract the flat preceding the
gap and restrict to $S$. The resulting loopless rank-two matroid
has parallel classes equal to the possible first increments.
When $e,f$ lie in distinct classes, the positive terms select the
class of $e$ and the negative terms the class of $f$. Otherwise
neither class is selected. If the surrounding chain fails, all
terms vanish. For instance, on three labels with $e=1$, $f=2$,
the relation reads
\[
                [1|23]+[13|2]=[23|1]+[2|13],
\]
where $13$ denotes $\{1,3\}$. It expresses the ascending word $[1|23]$
in terms of the three words having a descent.

Let $\mathcal W_{r,E}$ be the quotient of the free abelian group
on words by these relations. Concatenating words on disjoint sets
$S,T$ respects the relations, since the new blocks lie outside the
chosen gap. The resulting bilinear operation on valuations is
\begin{equation}\label{eq:orderedproduct}
 (u\star v)(M)=
 \begin{cases}
 u(M|S)v(M/S),& S\text{ is a flat of rank }i,\\
 0,&\text{otherwise},
 \end{cases}
 \quad u\in\mathcal W_{i,S},\quad v\in\mathcal W_{j,T},
\end{equation}
where $M$ has rank $i+j$ on $S\sqcup T$. This follows by cutting a flag
at $S$. The two smaller flags recover the original one by adjoining $S$
to every member of the second. Thus the product is associative on
disjoint supports and preserves nonnegative representations. The
restriction and contraction mechanism is related to the valuative
convolution formalism of Ardila and Sanchez~\cite{AShopf}.
The rank and flat tests in~\eqref{eq:orderedproduct} are essential.

\begin{theorem}[Integral presentation]\label{thm:wordbasis}
Evaluation identifies $\mathcal W_{r,E}$ with the group of integer-valued
valuations on loopless matroids. Relabelings commute with evaluation and
the products in~\eqref{eq:orderedproduct}. A basis is obtained by writing
each block in increasing order and retaining precisely those words
having a descent at every bar. It has size
$A(n,r-1)$, the number of permutations with $r-1$ descents.
A second, dual description uses a unimodular set of tests on rational
nested matroids.
\end{theorem}

The nested basis and the Eulerian count are due to
Hampe~\cite[Corollary~3.13 and Theorem~4.5]{Hampe}.
For the Schubert description see Derksen and Fink~\cite{DF}.
Here we obtain an integral presentation by straightening adjacent
blocks.

\begin{proof}
At an ascent between $A$ and $B$, take $e=\max A$ and $f=\min B$
in~\eqref{eq:gapword}. In the increasing list of $A\cup B$ these
labels are consecutive. Only the original split can separate them
while keeping the concatenation increasing, and its coefficient
is one. Solving for this term replaces it by words whose concatenated
permutations are strictly larger in lexicographic order. The procedure
terminates because there are finitely many permutations. In each
surviving word the blocks are the maximal increasing runs of a
permutation with $r-1$ descents.

For the lower bound choose disjoint nonempty ordered blocks
$C_1,\ldots,C_k$ of sizes $a_i\ge2$ and a remaining set of $b$ labels.
Choose integers $1\le d_i<a_i$ with $\sum_i d_i+b=r$. Put
$Z_j=C_1\cup\cdots\cup C_j$, $s_j=\sum_{i\le j}d_i$,
$Z_0=\varnothing$ and $s_0=0$. Use the nested matroid $N$ specified by
\begin{equation}\label{eq:nestedrank}
 \rho_N(X)=\min_{0\le j\le k}\bigl(s_j+|X\setminus Z_j|\bigr).
\end{equation}
For $k=0$ this is the free matroid. To realize $N$, take generic
columns for the labels of $C_j$ in the span of the first $s_j$
coordinate vectors. Use the last $b$ coordinate vectors for the
remaining labels, one per label. A set of columns is independent
exactly when its counts in $Z_j$ are at most $s_j$ for all $j$.
Indeed, for a set satisfying the bounds, process its columns in
block order and assign each an unused allowed coordinate. This
specialization makes a suitable minor nonzero. The product of
the finitely many resulting minor polynomials is nonzero, so one
rational choice works for all sets. For $X\subseteq E$, let $u_j$
be the maximum size of an independent subset of $X\cap Z_j$.
Then $u_0=0$ and
\[
 u_j=\min\{s_j,u_{j-1}+|X\cap C_j|\}.
\]
Unrolling the recursion and adding $|X\setminus Z_k|$ gives
\eqref{eq:nestedrank}.

The nonempty cyclic flats of $N$ are exactly the $Z_j$ for $j>0$.
Removal of one element from $Z_j$ does not reduce its rank, since
$a_i>d_i$ at each increment. Adding an outside element increases its
rank by one. Conversely, for a cyclic flat $X$ take a minimizing index
$j$ in~\eqref{eq:nestedrank}. An element of $X\setminus Z_j$ would be
a coloop of the restriction. If $X\subsetneq Z_j$, adding any missing
element of $Z_j$ would preserve its rank, contrary to flatness.
Thus the construction has no repetitions.

To count the tests, use an exponential generating function in
the number of labels and mark rank by $u$. The $b$ coloops form
an unordered set and the blocks $C_j$ form a sequence, giving
\[
 \frac{\exp(ux)}
 {1-\sum_{a\ge2}(u+\cdots+u^{a-1})x^a/a!}
 =\frac{1-u}{1-u\exp((1-u)x)} .
\]
For $n>0$ its coefficient of $x^n/n!$ is
$(1-u)^{n+1}\sum_{m\ge1}m^nu^m$. Sort a map from $E$ to $[m]$
by its values, breaking ties by the given label order. For a fixed
permutation with $j$ descents the values form a weakly increasing
sequence with a strict increase at each descent. There are
$\binom{m+n-1-j}{n}$ such sequences. Summation over $m$ shows
that the displayed coefficient is $\sum_\pi u^{1+\operatorname{des}(\pi)}$.

Finally put
\[
  h_N(M)=\ind\{\rho_M(Z_j)\le s_j\text{ for all }j\}
         =\ind\{\cB(M)\subseteq\cB(N)\}.
\]
Choose an order listing $C_1,\ldots,C_k$ consecutively, followed by
the remaining labels. Its greedy flag reads every rank $\rho_M(Z_j)$
at the corresponding prefix. Thus $h_N$
is a sum of words with coefficients zero or one. On the nested
tests, ordering both indices by a linear extension of basis
inclusion makes $(h_N(K))_{N,K}$ triangular with unit diagonal.

The count above gives as many tests as straightened words.
Expressing the $h_N$ in these words factors the evaluation matrix
into two square integer matrices, the coefficient matrix and the
evaluation matrix of the straightened words. Their determinants
multiply to one, so each is unimodular. This proves independence
and uniqueness of the normal form. Theorem~\ref{thm:inverse}
gives spanning over $\R$, and the integral inverse of the second
matrix gives integral coordinates for every valuation taking
integer values on the tests.
\end{proof}

\begin{corollary}\label{cor:balancedpresentation}
The space $\Lfl$ is the space of real Minkowski weights of dimension
$r-1$ on the permutohedral fan. In particular, the cone before the
normalization in Theorem~\ref{thm:flag-hull} consists of its
nonnegative weights.
\end{corollary}
\begin{proof}
Work in $\R^E/\R\one$. A cone of dimension $r-1$ of the braid fan
is generated by the indicator vectors of a chain of $r-1$ proper
nonempty subsets. Adjoining the two endpoints identifies the chain
with a candidate flag. At a face missing one rank, write $A,B$ for
the sets on either side of the gap. A Minkowski weight is an assignment
of real numbers to the cones such that the weighted sum of primitive
extension rays is zero modulo the span of each such face.

For the refinements in this gap the new ray is the indicator of
$S\setminus A$ on $B\setminus A$, modulo constants on that block.
It is primitive because the difference of a coordinate inside this
proper nonempty subset and one outside takes the value one.
The weighted sum vanishes exactly when its coordinates on that
block are all equal. These are the equations~\eqref{eq:balance}.
After cancellation of the terms containing both labels, they are
precisely the annihilation of~\eqref{eq:gapword}. Theorem~\ref{thm:wordbasis}
says that these relations generate the full kernel of evaluation.
Their annihilator is therefore the span of the evaluation columns
$\vf_M$, namely $\Lfl$. For $r=1$ there is a single zero cone
and no balancing condition.
\end{proof}

For the intersection ring interpretation of this description by
local relations, see Hampe~\cite[Corollary~3.13 and Proposition~5.13]{Hampe}.

\begin{remark}\label{rem:nef}
The equation $\epsilon=1$ normalizes the nef cone in the dimension
convention of Huh~\cite[\S5]{HuhTrop}. For the geometry of integral
tropical varieties of degree one see Fink~\cite[Theorem~6.5]{FinkTrop}.
Section~\ref{sec:proof} studies the minimal face of this normalized
polytope containing two matroid points.
\end{remark}

\subsection{A second integral basis from cyclic flats}\label{sec:cycinc}

For a matroid without loops or coloops, Hampe's expansion by
cyclic chains~\cite{Hampe} has an indicator form due to
Ferroni~\cite[Theorem~5.2]{FerroniChains}. Ferroni and
Fink~\cite[Theorem~2.13]{FF} allow both loops and coloops.
Panzer~\cite[Proposition~3.6]{Panzer} factors the M\"obius
coefficient of a chain into factors from the intervening lattice
intervals. Eberhardt~\cite[Theorem~3.2]{Eberhardt} groups these
contributions using a condensed configuration of cyclic flats.

Fink and Olarte~\cite[Lemma~5.3]{FO} proved that the indicator
of a prescribed chain of cyclic flats with prescribed ranks is
valuative. We recall the argument and show how these indicators
give integral coordinates. A pointwise identity, valid also on
the walls of the subdivision, recovers the coefficients by
inversion on subchains.

In this subsection we allow loops as well as coloops. Write
$\nu(X)=|X|-\rho(X)$, $q=n-r$ and
$\mathcal Z^\circ(M)=\mathcal Z(M)\setminus\{\varnothing,E\}$, where
$\mathcal Z(M)$ is the family of cyclic flats. A \emph{ranked chain}
$\Gamma$ is a strict chain of proper nonempty subsets $F$ with
specified types $(s_F,b_F)$, $s_F+b_F=|F|$. The type records rank and
nullity in that order. Both coordinates increase strictly along the
chain. We require $0\le s_F<r$ and $0<b_F\le q$. If loops and
coloops are excluded both coordinates lie strictly between the
corresponding end values. In this section the empty chain is allowed.
Write $\Gamma\preceq M$ if every member is cyclic and flat with its
specified rank. Let $Z_\Gamma(M)=\ind\{\Gamma\preceq M\}$.
For a chain $D$ of numerical types write
\[
       z_D(M)=\sum_{\operatorname{type}(\Gamma)=D} Z_\Gamma(M).
\]
Thus $z_\varnothing=1$. The chain index distinguishes these coordinates
from the extremal numbers $z_{n,r}$.

We use the cyclic flat axioms of Bonin and de Mier~\cite[Theorem~3.2]{BdM}.
Here is the argument when both end flats are present. Let $\mathcal Y$
be a family of subsets containing $\varnothing,E$ and forming a
lattice under inclusion. Assign each $X\in\mathcal Y$ an integer
$s_X$ and put $b_X=|X|-s_X$. Assume that $s_\varnothing=0$, $s_E=r$,
both coordinates increase strictly under proper inclusion, and
every incomparable pair $X,Y$ satisfies
\begin{equation}\label{eq:cycleaxiom}
  s_X+s_Y\ge s_{X\wedge Y}+s_{X\vee Y}
             +|(X\cap Y)\setminus(X\wedge Y)|.
\end{equation}
Then $\mathcal Y$ is exactly the family of cyclic flats of the
matroid with rank function
\begin{equation}\label{eq:cycrank26}
             R(S)=\min_{X\in\mathcal Y}(s_X+|S\setminus X|).
\end{equation}
Conversely these conditions hold for every loopless coloopless matroid.

The minimum defining $R$ vanishes at $\varnothing$, is monotone
and increases by at most one on adjoining a label. To see that
$R(X)=s_X$ on $\mathcal Y$, compare the term indexed by $X$
with each term indexed by $Y\ne X$. If $X,Y$ are incomparable,
\eqref{eq:cycleaxiom} gives
\[
 s_Y+|X\setminus Y|-s_X
 \ge (s_{X\vee Y}-s_X)+ (b_X-b_{X\wedge Y})
 \ge 2.
\]
For comparable $X,Y$ the difference is at least one by strict
increase of rank or nullity. For submodularity, choose minimizers
$X,Y$ for $S,T$ and use $X\wedge Y,X\vee Y$ as candidates for
$S\cap T,S\cup T$. The only labels that can contribute more to
the two new outside cardinalities than to the old ones belong to
$(X\cap Y)\setminus(X\wedge Y)$. Each costs at most one extra,
covered by~\eqref{eq:cycleaxiom}. This proves submodularity.
The strict comparison at $X$ also shows that deleting one of
its elements preserves rank and adjoining any outside label
increases rank. Thus $X$ is a cyclic flat. If $S$ is a cyclic
flat and $X$
minimizes~\eqref{eq:cycrank26}, any element of $S\setminus X$ would be
a coloop on $S$ and any missing element of $X$ would lie in the closure
of $S$. Hence $S=X$.

Conversely the join is the closure of the union, and the meet removes
the coloops from the intersection. A union of circuits remains cyclic
on taking its closure, since every added element lies in a circuit
there. Deleting a coloop of a flat leaves a flat. This proves the
lattice assertions and submodularity gives~\eqref{eq:cycleaxiom}.
A larger cyclic flat contains a circuit meeting the difference, giving
a strict increase of nullity. Finally the cyclic part of $\cl_M S$
realizes the minimum in~\eqref{eq:cycrank26}, since its discarded
coloops all belong to $S$. This rank formula works also with loops
or coloops, using the actual end cyclic flats.

Set $N_\varnothing=U_{r,n}$. For a nonempty ranked chain $\Gamma$
define $N_\Gamma$ by taking the minimum in~\eqref{eq:cycrank26} over $\Gamma$ together with
the uniform terms $|S|,r$. To see that this gives a matroid, let
$L$ be the first set if its rank is zero and $\varnothing$ otherwise.
Let $C$ be the complement of the last set if its nullity is $q$
and $\varnothing$ otherwise. On $E\setminus(L\cup C)$ the endpoint
ranks are $0,r-|C|$. Remove $L$ from every set, subtract $|L|$
from the nullities, and include both endpoints, adjoining them
if necessary and discarding repetitions.
The chain now has strict increments in both coordinates, so the
preceding argument applies. An empty residual ground set gives the
empty matroid. Adding $L$ as loops and $C$ as coloops gives the
specified rank formula and exactly $\Gamma$ as the proper nonempty
cyclic flats. We write $N_D$ for its isomorphism type when the
type list is $D$.

\begin{theorem}[Cyclic chain coordinates]\label{thm:cycinc}
The $Z_\Gamma$ are an integral basis of the labeled valuations in
fixed rank and size. The $z_D$ are an integral basis of the invariant
valuations. For either basis the coefficient of a chain in the
expansion of $f$ is
\begin{equation}\label{eq:cycinc}
           \sum_{\Lambda\subseteq\Gamma}
                (-1)^{|\Gamma|-|\Lambda|} f(N_\Lambda),
\end{equation}
with numerical chains in the invariant case. For $1\le r<n$, the same
conclusions hold for matroids without loops or coloops if we omit
chains containing forbidden types.
\end{theorem}
\begin{proof}
Append $\varnothing,E$ to the prescribed chain and first test
the ranks of its members. For each consecutive pair $X\subsetneq Y$, require
that $(M|Y)/X$ be loopless if $X\in\Gamma$ and coloopless if
$Y\in\Gamma$. These conditions are necessary by the contraction
rank formula. For sufficiency, proceed down the chain from $E$.
If $Y$ is flat, the closure of $X$ lies in $Y$, and the loop test
excludes every label in $Y\setminus X$ from that closure. For
cyclicity proceed up from $\varnothing$. The labels in $X$ already
lie in circuits there, and deleting any label of $Y\setminus X$
from $Y$ preserves rank by the coloop test.

Apply inclusion--exclusion in each interval $X\subsetneq Y$.
Choose disjoint sets $L,C\subseteq Y\setminus X$ of prospective
loops and coloops, respectively, taking the corresponding set
empty for any test not required. An overlap would be impossible.
The joint test reads
\[
     \rho(X\cup L)=\rho(X),\qquad
     \rho(Y\setminus C)=\rho(Y)-|C|.
\]
The intermediate sets occur in this order. The equality for $C$
holds exactly when all of $C$ are coloops in the minor, by summing
unit drops in any deletion order. Expanding with sign
$(-1)^{|L|+|C|}$ in all intervals now uses only nested rank tests,
so Lemma~\ref{lem:coords} applies. This proves valuativity.

To prove spanning let $\Delta=\{x\in[0,1]^E:x(E)=r\}$.
At every $x\in\Delta$ we have the pointwise identity
\begin{equation}\label{eq:strictchain}
 \ind_{P(M)}(x)=
   \sum_{\Gamma\preceq M}(-1)^{|\Gamma|}
                \prod_{F\in\Gamma}\ind\{x(F)>s_F\}.
\end{equation}
Indeed the cyclic inequalities suffice by~\eqref{eq:cycrank26}
and the coordinate box. If any inequality fails, choose a cyclic
flat $H$ maximizing $d_X=x(X)-\rho(X)$ over all subsets. Such a
maximizer exists by the same rank formula. In the poset of violated
cyclic flats the map $F\mapsto F\vee H$ is increasing, extensive
and idempotent. Its image lies in this poset, since
\[
 d_{F\vee H}\ge d_{F\cup H}\ge d_F+d_H-d_{F\cap H}\ge d_F>0.
\]
To cancel the signed chains, remove a maximal nonfixed element
at a time. On chains through that element toggle its image, which
lies below all remaining strictly larger elements. The surviving
poset has a least element $H$, which can also be toggled, including
on the empty chain. If no inequality fails, just the empty chain
contributes. In particular~\eqref{eq:strictchain} includes points
on all subdivision walls.

Expand each strict test as one minus the corresponding weak test.
For $\Lambda\subseteq\Gamma$, the product of the weak tests on
$\Lambda$ is $\ind_{P(N_\Lambda)}$ on $\Delta$. Its sign in the
term for $\Gamma$ is $(-1)^{|\Gamma|+|\Lambda|}$. Extending by
zero outside $\Delta$ and applying $f$ gives~\eqref{eq:cycinc}.
The evaluation matrix has entries
$Z_\Gamma(N_\Lambda)=\ind\{\Gamma\subseteq\Lambda\}$, so ordering
the chains by length gives a triangular matrix with unit diagonal.
Relabeling permutes the basis vectors. An invariant valuation
therefore has constant coefficients on each orbit, and the orbit
sums are the $z_D$. The same inversion works after excluding ranks
zero or nullities $q$, since every subchain still avoids the
excluded types.
\end{proof}

\begin{corollary}\label{cor:inciso}
The vector $(z_D(M))_D$ identifies the unlabeled polytope with
the convex hull of these incidence vectors. The corresponding
statement for $Z_\Gamma$ holds before averaging. For loopless
matroids the change between the labeled integral bases of
Theorems~\ref{thm:wordbasis} and~\ref{thm:cycinc} is unimodular.
\end{corollary}
\begin{proof}
All three coordinate systems contain the constant function in
their linear spans and separate exactly the same linear combinations
by Theorems~\ref{thm:inverse}, \ref{thm:wordbasis} and~\ref{thm:cycinc}.
The changes in integral bases have integral inverses.
\end{proof}

A length-one coordinate counts cyclic flats of a given type.
Longer lists record which types occur together in a chain.
Section~\ref{sec:incschur} uses these coordinates to evaluate
Schubert coefficients, and Section~\ref{sec:branch} uses them
to test for faces. Although the coordinates are nonnegative,
the inversion~\eqref{eq:cycinc} has alternating signs.

\subsection{Cutting a cyclic chain at one flat}\label{sec:rooted26}
In this subsection assume that $M$ has neither
loops nor coloops. Its type lists lie strictly between $(0,0)$
and $(r,q)$. For each intermediate type $t=(s,b)$ let
\begin{equation}\label{eq:tensor26}
 \mathcal I_t(M)=
 \sum_{\substack{F\in\mathcal Z^\circ(M)\\
                  (\rho(F),\nu(F))=t}}
              z(M|F)\otimes z(M/F).
\end{equation}
Here $z=(z_D)_D$ includes the empty coordinate. The two factors
have bidegrees $t$ and $(r,q)-t$, respectively. Neither minor
has loops or coloops. For instance, a coloop of the contraction
would already be a coloop of $M$ by the rank formula.

\begin{theorem}\label{thm:cut26}
The constant one and the arrays $\mathcal I_t$ determine every
invariant valuation on this face. For all admissible lists $A,B$,
\begin{equation}\label{eq:cut26}
       (\mathcal I_t)_{A,B}
        =z_{\,A\,\cdot\, t\,\cdot\,(t+B)},
 \qquad t+B=(t+u:u\in B).
\end{equation}
Identifying entries for different cuts of the same list gives
all linear relations among the array entries.
\end{theorem}
\begin{proof}
Below a cyclic flat $F$ the cyclic flats are precisely those
of $M|F$. Above $F$ they are obtained from the cyclic flats
of $M/F$ by adjoining $F$. Flatness follows from the usual
interval correspondence. For cyclicity, deletion of any label
of $F$ keeps the rank of every set containing $F$, and deletion
of an outside label can be tested in the contraction.
Thus a chain marked at $F$ is precisely an independent choice
of a chain on either side. Ranks and nullities above $F$ both
increase by the corresponding minor coordinates. This proves
\eqref{eq:cut26}, including either empty choice.

A list of length $j>0$ occurs at its $j$ possible cuts.
Choose the first cut of each list. These entries and the constant
are independent by Theorem~\ref{thm:cycinc}. Every other entry
duplicates a chosen one, proving the claim.
\end{proof}

The change of coordinates preserves faces, since the maps in
both directions are linear on the spans. To obtain a formula for
an invariant valuation $f$, assign each nonconstant coefficient
to its first cut. Collecting the terms at the same type gives
bilinear forms $K_t$ with
\begin{equation}\label{eq:bilinear26}
       f(M)=f(U_{r,n})+\sum_{F\in\mathcal Z^\circ(M)}
            K_{t(F)}\bigl(z(M|F),z(M/F)\bigr).
\end{equation}
This choice preserves integrality. Any two choices differ only
by moving coefficients between cuts of the same list, since the
sum assigned to each list is fixed.

For example, the entries indexed by two empty lists sum to
$|\mathcal Z(M)|-2$. Fixing $t$ and allowing just one more member
counts comparable pairs of given types. Section~\ref{sec:branch}
uses refinements of these counts to decide faces. In
Section~\ref{sec:positivecuts} we show that if $f$ is additive and
nonnegative, the forms $K_t$ in~\eqref{eq:bilinear26} can be chosen
so that every summand is nonpositive. The labeled identity retains
the actual sets in both factors of~\eqref{eq:cut26}.

\subsection{Restriction to classes closed under adding bases}
Order matroids by basis inclusion, writing $M\le N$ when
$\cB(M)\subseteq\cB(N)$. A class $\mathcal U$ is upward closed
if $M\in\mathcal U$ and $M\le N$ imply $N\in\mathcal U$, with
rank and ground set fixed.

\begin{theorem}\label{thm:upward}
The evaluations on the nested members of $\mathcal U$ determine
the restriction of every valuation to $\mathcal U$. Arbitrary integer
values on these nested members extend to a valuation with integer
values. In the basis $h_N$ the kernel of restriction has precisely
the generators $h_N$ with $N\notin\mathcal U$.
\end{theorem}
\begin{proof}
The evaluation matrix in the proof of Theorem~\ref{thm:wordbasis}
shows that the $h_N$ form an integral basis. If $N\notin\mathcal U$,
then $h_N$ vanishes on $\mathcal U$ by upward closure. Restricting
the other rows to the nested members of $\mathcal U$ leaves a
triangular matrix with unit diagonal, giving both assertions about
evaluation and the stated kernel.
\end{proof}

\begin{corollary}\label{cor:shortwords}
Let $1\le k<r$. On restricting to matroids for which every set
of size at most $k+1$ is independent, the kernel is spanned over
$\Z$ by words having a nonsingleton block among the first $k$.
For $k=1$, the words vanishing on all simple matroids are exactly
those with a nonsingleton first block.
\end{corollary}
\begin{proof}
The condition is upward closed. For $1\le i\le k$, every flat of
rank $i$ has size $i$, since any $i+1$ labels are independent.
Thus the stated words vanish. Conversely, a nested matroid outside
the class has a first nonempty cyclic flat $Z_1$ of rank $d_1\le k$.
Indeed, by~\eqref{eq:nestedrank}, a dependent set of size at most
$k+1$ exceeds some prefix capacity $s_j$, so $d_1\le s_j\le k$.
Read $Z_1$ first in the greedy expansion of $h_N$. All $|Z_1|>d_1$
labels are read before the rank exceeds $d_1$. They lie in the
first $d_1$ blocks, at least one of which is therefore nonsingleton.
Apply Theorem~\ref{thm:upward}. For $k=1$, a word with singleton
first block occurs on the simple matroid constructed from its
chain of prefixes in the proof of Lemma~\ref{lem:unique}.
\end{proof}

\subsection{Orthogonal projections and flag coordinates}\label{sec:projections}

We now realize nonnegative word combinations by successive
orthogonal projections onto chamber facets. The order on words
is the one induced by the nonnegative orthant modulo the
rank-two relations.

Fix nonzero rational normals $a_e$ spanning $\Q^r$ and their
central hyperplanes $H_e$ in $\R^r$. An intersection $X$ is labeled
by the flat $F(X)=\{e:X\subseteq H_e\}$ of the normal matroid.
For a distinct wall $Y$ of the restriction to $X$ the new labels
are $B_X(Y)=F(Y)\setminus F(X)$. Coincident traces give one
wall with its full block of labels.

Choose a point whose orthogonal projection to each intersection
flat lies in no strictly smaller intersection flat. The excluded
points form a finite union of proper subspaces. Start at this
point, project onto the closed chambers, and retain a chamber
when the image lies in the relative interior of a facet.
Repeat in the supporting flat of that facet, using the image as
the next input.

\begin{lemma}\label{lem:projectionstep}
At every step each distinct wall is selected exactly once.
\end{lemma}
\begin{proof}
Orthogonal projection to nested subspaces agrees with direct
projection to the smallest one. Hence the successive inputs
are regular in their respective restrictions. In the current
space let $x$ be the input and let $y$ be its projection to
a wall $Y$. The point $y$ lies on no other wall, so it is in
the relative interior of the common facet of precisely two
chambers. For the chamber on the far side from $x$, the vector
$x-y$ is an outward normal and $y$ is the metric projection.
For the chamber on the near side a small step from $y$ toward
$x$ decreases the distance. Any chamber projecting to the
interior of a facet on $Y$ must project to $y$ by orthogonality
along that facet. This proves uniqueness.
\end{proof}

Assign a real weight $b(B)$ to each possible nonempty block.
The sum at a single step is
\begin{equation}\label{eq:singlecharge}
                       \sum_Y b(B_X(Y)).
\end{equation}
With the blocks fixed, assign this sum to the complement of
the chosen walls in $X$, and assign zero to the empty set.
This is a valuation. Indeed, for wall lists $I,J$ the intersection
of their complements uses $I\cup J$. If the union is also a
subarrangement complement, its list is $I\cap J$, since a real
hyperplane cannot be covered by finitely many proper subspaces.
Inclusion--exclusion now follows by counting the contribution
of each wall.

At step $i$ use the weights $b_i(B)$ in~\eqref{eq:singlecharge}. Sum
$\prod_{i=1}^r b_i(A_i)$ over all projection paths with successive
blocks $A_1,\ldots,A_r$. We identify two such sums if they agree
on every labeled realization.

\begin{theorem}\label{thm:operational}
For fixed $r,E$ the following real vector spaces are canonically
isomorphic, with corresponding nonnegative cones.
\begin{enumerate}
\item Words modulo~\eqref{eq:gapword}, with the image of the nonnegative orthant.
\item The real span of these path sums on rational central
arrangements, with the cone generated by path sums with nonnegative
block weights.
\item Real valuations on loopless matroids, with the cone $\mathcal C$
of nonnegative flag representations.
\end{enumerate}
The isomorphisms respect concatenation with the flat test
in~\eqref{eq:orderedproduct}.
\end{theorem}

\begin{proof}
Inclusion of the supporting subspaces reverses inclusion of the
corresponding flats. By Lemma~\ref{lem:projectionstep}, each
complete flag of flats determines a unique projection path.
The choice $b_i(B)=\ind\{B=A_i\}$ gives the word $[A_1|\cdots|A_r]$.
For arbitrary weights the coefficient of this word in the sum
is $\prod_i b_i(A_i)$. Thus the relations among words hold
for the corresponding path sums. Conversely, it suffices to
evaluate on the rational nested arrangements of
Theorem~\ref{thm:wordbasis}, whose evaluation matrix is unimodular.

Splitting each path at the prescribed flat gives the product
in~\eqref{eq:orderedproduct}. Nonnegative weights give nonnegative
coefficients, and indicator weights realize each word. Hence the
isomorphisms identify the three cones.
\end{proof}

If walls must be distinct and $r\ge2$, take the additional
quotient of Corollary~\ref{cor:shortwords} with $k=1$.
Theorem~\ref{thm:upward} identifies its kernel already on
rational samples. The positive cone maps to its image in this
quotient.

\section{Additive valuations and the geometry of splits}\label{sec:split}

\subsection{Forbidding chain types}

Let $\mathcal D_{r,n}$ consist of all feasible numerical lists
from Section~\ref{sec:cycinc}, including the empty list.
Call a family $\mathcal J\subseteq\mathcal D_{r,n}$ hereditary
if it contains every sublist of each of its members.
For a nonempty hereditary family put
\[
 F_{\mathcal J}=\{z\in\unlab:z_D=0\text{ for }D\notin\mathcal J\}.
\]
We use the affine identification in Corollary~\ref{cor:inciso}.

\begin{proposition}\label{prop:hereditary}
The set $F_{\mathcal J}$ is a face of dimension $|\mathcal J|-1$.
The nested points $z(N_D)$ for $D\in\mathcal J$ form an affine
basis of this face. Imposing just the minimal forbidden lists
defines the same face.
\end{proposition}
\begin{proof}
All entries of $z$ are nonnegative. The sum of the entries
on minimal forbidden lists vanishes on an actual matroid exactly
when none of those lists occurs. Every longer forbidden list
would contain such a list. Passing to convex combinations preserves
the assertion, since a positive summand on any list cannot be
canceled. The face contains the uniform point. Its affine dimension
is at most $|\mathcal J|-1$ because the empty coordinate is one.
The sublist matrix on the nested points is triangular with
diagonal one. This gives the reverse inequality.
\end{proof}

The next example shows that the nested points in this affine basis
need not all be vertices.

\begin{example}\label{ex:fourpoints}
In rank three on six elements retain just the sublists of
$((1,1),(2,2))$. Suppress the empty coordinate and write
$x,y$ for the singleton counts and $z$ for the two-member count.
The four nested points, indexed by the empty list, the two
singletons and the full list, are
\[
           (0,0,0),\quad(1,0,0),\quad(0,1,0),\quad(1,1,1).
\]
Now duplicate two different elements of $U_{3,4}$ as parallel
pairs. Both pairs are cyclic flats, and their union is the
only proper cyclic flat of rank two. This gives $(2,1,2)$.
Consequently
\[
                    2(1,1,1)=(2,1,2)+(0,1,0).
\]
The full list therefore gives a point in the affine basis that
is the midpoint of a nontrivial segment. Section~\ref{sec:branch}
extends this construction to two chains with a common subchain.
\end{example}

\subsection{The elementary split face}
The nonempty proper cyclic flats of an elementary split matroid
are pairwise incomparable. Hence the lists of length at most one
give the elementary split face of Ferroni and Fink~\cite[Proposition~5.15]{FF}
by Proposition~\ref{prop:hereditary}. We first describe this face
before averaging the labels.

Put $m=n-r$. Form a graph $\Gamma$ on the pairs $(Z,k)$ with
$\varnothing\ne Z\subsetneq E$, $0\le k<r$ and $1\le |Z|-k\le m$.
Join distinct $(Z,k),(W,l)$ if $|Z\cap W|>k+l-r$.
The stable sets $S$ of $\Gamma$ specify precisely the possible families of
nonempty proper cyclic flats with their ranks. This is the
hypergraph description of B\'erczi, Kir\'aly, Schwarcz, Yamaguchi
and Yokoi~\cite{BKS}. To check it directly, first assume both
end flats occur. For two distinct interior flats the meet must be
$\varnothing$ and the join $E$, so~\eqref{eq:cycleaxiom} becomes
the nonadjacency condition. Conversely two comparable sets cannot
satisfy that condition, and the lattice with just the two ends
and the prescribed incomparable sets satisfies all the axioms.
A vertex $(Z,0)$ is adjacent to every other vertex, since $l-r<0$.
If $|Z|-k=m$, then
$|Z\cap W|\ge |Z|+|W|-n>k+l-r$ as well.
Each such vertex can therefore occur only alone. The corresponding
nested matroid has loops or coloops. Conversely, if an elementary
split matroid has loops, its nonempty loop set is contained in every
cyclic flat, so it is the only nonempty proper one. The dual argument
handles coloops.

Write $M(S)$ for the resulting matroid. Its rank function is
\[
 \rho_{M(S)}(X)=\min\bigl(\{r,|X|\}\cup
                  \{k+|X\setminus Z|:(Z,k)\in S\}\bigr).
\]
In particular $M(\varnothing)=U$.

\begin{theorem}\label{thm:stable}
The labeled elementary split face is affinely isomorphic to
$\operatorname{STAB}(\Gamma)$, with the origin corresponding to $\mathbf p_U$.
After averaging, the face is affinely isomorphic to the convex
hull of the vectors with coordinates
\[
 h_{k,j}(S)=\#\{(Z,k)\in S: |Z|=k+j\},
 \qquad 0\le k<r,\quad 1\le j\le m .
\]
\end{theorem}
\begin{proof}
Write $d_v=\mathbf p_{M(\{v\})}-\mathbf p_U$. We claim
\begin{equation}\label{eq:stable}
 \mathbf p_{M(S)}=\mathbf p_U+\sum_{v\in S}d_v.
\end{equation}
Indeed the base polytope is exactly the hypersimplex cut by the
inequalities $x(Z)\le k$. This follows from the rank formula since
$x(X)\le x(Z)+|X\setminus Z|$ there. No point of the hypersimplex
violates two inequalities in $S$, as
\[
 x(Z)+x(W)\le r+|Z\cap W|\le k+l.
\]
This proves the indicator identity, including points on the cuts.

To prove independence of the $d_v$, evaluate the functions
$\ind\{\rho(Z)\le k\}$ indexed by vertices $(Z,k)$. These vanish
on $U$. On $M(\{(W,l)\})$ the value is one exactly when
$l+|Z\setminus W|\le k$. Thus either $l<k$, or $l=k$ and
$W\supseteq Z$. Ordering by increasing rank and then decreasing
cardinality gives a triangular matrix with unit diagonal.

The symmetric group permutes the $d_v$ with orbits indexed by
$(k,j)$. The averages over distinct orbits are independent, so
$h_{k,j}$ are affine coordinates on the unlabeled face.
\end{proof}

\begin{corollary}\label{cor:packing}
Exactly $r(n-r)$ neighbors of $q_U$ in $\unlab$ lie in the elementary
split face. For each pair $(k,j)$ above there is one. Its representatives
in that face have a maximum-size family of $(k+j)$-sets with pairwise
intersection at most $2k-r$, all carrying rank $k$, and no other
nonempty proper cyclic flats.
\end{corollary}
\begin{proof}
The convex hull of the count vectors lies in the nonnegative orthant and contains the
origin and every standard unit vector. The tangent cone at zero is
therefore the full orthant. Its extreme rays are the coordinate axes,
and the endpoint on each axis gives the stated maximum. Edges of a
face are edges of the whole polytope, and an edge with both endpoints
in the face lies in it.
\end{proof}

Equivalently, the maximum on the $(k,j)$-axis is the constant-weight
code size $A(n,2(r-k+j),k+j)$. Indeed, for two sets of size $k+j$,
the bound $|Z\cap W|\le 2k-r$ is equivalent to Hamming distance
at least $2(r-k+j)$ between their indicators. A singleton is allowed
even if no pair meets this bound. The case $(r-1,1)$ recovers the
sparse paving endpoint of~\cite[Theorem~5.11]{FF}. Since paving
matroids are elementary split, this describes all paving neighbors
of $q_U$.
For rank two a loopless matroid has only rank-one nonempty proper
cyclic flats. The loopless neighbors are therefore obtained, for
each $2\le s\le n-1$, by taking $\lfloor n/s\rfloor$ classes of size
$s$ and the remaining elements as singletons.

\begin{example}
Let $r=2,n=4$. For $A=12$ and $B=34$ let $M_A,M_B$ have the indicated
single parallel pair, and let $M_{AB}$ have both pairs. The identity
\[
 \mathbf p_U+\mathbf p_{M_{AB}}=\mathbf p_{M_A}+\mathbf p_{M_B}
\]
describes a square. In the unlabeled polytope $q_{M_A}=q_{M_B}$ is
the midpoint of an edge from $q_U$ to $q_{M_{AB}}$. The opposite
corners of the labeled square become adjacent.
\end{example}

\subsection{Additive valuations from volume and jumps}\label{sec:jumps}

Away from the integral subset-sum hyperplanes, an averaged
indicator is constant on each open region. Its integral gives the
volume. Across a wall its jump
compares two orders of taking minors. Together these observations
determine the indicator off the walls.

Over $\Q$, Derksen and Fink~\cite[Theorem~1.7]{DF} identify the
algebras of invariant valuations and additive invariants with the
completed free associative and free Lie algebras on two generators,
respectively. Here we work over $\R$ in fixed positive rank and
corank. Wall crossings give a recursion in the two degrees, with
normalized volume as the distinguished generator in each bidegree.

\subsubsection*{Evaluating away from the walls}

For $a=(r,q)$ with $r,q>0$, put $n=r+q$. Let $\mathcal A_a$
be the space of invariant additive valuations in bidegree $a$,
restricted to matroids without loops or coloops. Additivity means
vanishing on base polytopes of dimension below $n-1$. Thus the
restriction loses no information, since a loop or coloop fixes
a coordinate. All the spaces of valuations considered here are
finite dimensional.

Call $x\in\Delta=\{x\in[0,1]^E:x(E)=r\}$ regular if it belongs
to the open box and no nonempty proper subset sum is integral.
For such $x$ put
\[
        e_x(M)=q_M(x)=\frac{1}{n!}\sum_{\pi\in\mathfrak S_E}
                         \ind_{P(\pi M)}(x).
\]
These are invariant additive valuations. Indeed a regular point
of a base polytope satisfies every rank inequality for a nonempty
proper subset strictly, so it is interior relative to $x(E)=r$.

\begin{lemma}\label{lem:genericspan}
The $e_x$ for regular $x$ span $\mathcal A_a$.
\end{lemma}
\begin{proof}
Let a linear combination of averaged indicators vanish on all
regular points. We show it is a combination of lower-dimensional
matroid indicators. Choose a vector $v$ with $v(E)=0$ and
$v(S)\ne0$ for every proper nonempty $S$. On a single polytope
$P$ take the function
\[
       \ind_P^v(x)=\lim_{\epsilon\downarrow0}\ind_P(x+\epsilon v).
\]
For each $x$ in the total-sum hyperplane and all sufficiently
small $\epsilon>0$, the perturbed point is either regular or
outside $\Delta$. Off that hyperplane the indicators vanish
identically along the line. Thus the operation is linear and kills
the given combination as well as each lower-dimensional term.

For a full-dimensional $P$, the function $\ind_P-\ind_P^v$
indicates the union of those facets for which $v$ points outward.
This follows by inspecting all the inequalities tight at $x$.
Intersections of these facets are faces. To see that such a face
is matroidal, expose it by a weight vector and group elements by
decreasing weight. The maximizing bases meet each prefix of groups
in its full rank. Equivalently they choose bases independently in
the successive restriction-contraction minors on the groups,
as is seen by extending a basis of each prefix to the next one.
These are the bases of a direct sum. Inclusion--exclusion therefore
expresses $\ind_P-\ind_P^v$ by lower-dimensional matroid indicators.
Summing over the labeled terms and averaging again expresses the
original invariant combination as a linear combination of averaged
lower-dimensional indicators.

Thus the common kernel of the regular evaluations on the span of
the $q_M$ is exactly the lower-dimensional span. Its annihilator
is both $\mathcal A_a$ and the span of the $e_x$, proving the lemma.
\end{proof}

\subsubsection*{The jump across one cut}

Let $M$ have neither loops nor coloops. For $t=(s,b)$ with
$0<s<r$ and $0<b<q$, put $\bar t=a-t$. Given invariant valuations
$f,g$ of bidegrees $t,\bar t$, respectively, define
\begin{equation}\label{eq:cycprod}
 (f*g)(M)=\sum_{\substack{F\in\mathcal Z^\circ(M)\\ t(F)=t}}
                         f(M|F)\,g(M/F),
 \qquad [f,g]=f*g-g*f .
\end{equation}
The second product sums over flats of type $\bar t$.
Theorem~\ref{thm:cut26} makes the product valuative. For three
factors, either parenthesization sums over the same pairs of
marked cyclic flats $F\subsetneq G$, with factors evaluated on
$M|F$, $(M|G)/F$ and $M/G$. This proves associativity.
If $f$ and $g$ are additive, this product agrees with ordinary
restriction--contraction convolution. For a set of the prescribed
rank and size that is not cyclic, the restriction has a coloop.
For a nonflat the contraction has a loop. In either case the
summand vanishes.

\begin{lemma}[Jump formula]\label{lem:jump}
Let $S\subset E$ have size $s+b$. On the wall $x(S)=s$ take
$x=(y,z)$ in the product of the relative interiors of the two hypersimplices on
$S,E\setminus S$. Avoid every other integral subset wall except
the complementary one. Let $x^-,x^+\in\Delta$ lie sufficiently
close to $x$ on the sides $x(S)<s$ and $x(S)>s$, respectively. Then
\[
               \binom{n}{s+b}(e_{x^-}-e_{x^+})
                         =[e_y,e_z].
\]
\end{lemma}
\begin{proof}
For a single labeling the indicator can change only when
$P(M)$ meets $x$ and one of the two complementary inequalities
is tight. If $\rho(S)=s$, the face on $x(S)=s$ is
$P(M|S)\times P(M/S)$ by the prefix argument above. Thus its
contribution to the decrease is the product of the two minor
indicators at $y,z$. If $\rho(E\setminus S)=r-s$, subtract the
analogous product with the roles reversed. If both inequalities are
tight, the two products agree, since they test membership in the
same face. For every other nonempty proper subset the sign of
the rank inequality is constant near $x$.

Averaging sends each prescribed set of size $s+b$ to $S$ with
probability $1/\binom{n}{s+b}$. Conditional on that event the
two internal permutations are independent and uniform. Since
the two points are regular in their own hypersimplices, only
cyclic flats contribute. This gives the formula.
\end{proof}

\begin{theorem}[Volume and commutators]\label{thm:jumps}
Let $V_a$ be normalized $(n-1)$-volume in bidegree $a=(r,q)$.
Then
\begin{equation}\label{eq:jumpgeneration}
        \mathcal A_a=\R V_a\ \oplus\
                   \sum_{0<t<a}[\mathcal A_t,\mathcal A_{a-t}].
\end{equation}
The sum on the right denotes a linear span. The strict inequalities
on bidegrees are coordinatewise. Thus two valuation points agree
on all invariant additive valuations exactly when their volumes
and all the indicated alternating minor products agree.
\end{theorem}
\begin{proof}
Each commutator in the sum belongs to $\mathcal A_a$. By
Lemma~\ref{lem:genericspan} it suffices to take $e_y,e_z$.
Within their respective open regions, perturb $y,z$ without
changing either evaluation so that no extra wall passes through
$(y,z)$. This is possible because the only subset sums constant on
the product slice are those for $\varnothing,S,E\setminus S,E$.
Apply Lemma~\ref{lem:jump}.

Conversely, all the open regions in the hypersimplex are
connected by single wall crossings. For instance join two regular
points by a polygonal path in the open box, perturbing an
intermediate point to miss all intersections of distinct walls
of codimension at least two in the total-sum hyperplane.
Every interior wall has type $0<t<a$. It follows that all
$e_x$ have the same image modulo the displayed sum.
The volume $V_a$ is the sum of the evaluations, one per region,
weighted by the normalized volumes of the regions. The weights sum
to $V_a(U)$ because the walls have measure zero. Thus $V_a/V_a(U)$
represents the common image. Every commutator vanishes on $U$
because $U$ has no nonempty proper cyclic flat, whereas $V_a(U)>0$.
This proves directness and the theorem, including the case
of no interior walls.
\end{proof}

\begin{corollary}\label{cor:volgen}
On matroids without loops or coloops, the products
$V_{a_1}*\cdots*V_{a_k}$ over ordered decompositions
$a=a_1+\cdots+a_k$ into pairs of positive integers form a basis
of all real invariant valuations of bidegree $a$. The iterated
commutators of the volume generators, including single generators,
span the additive ones.
\end{corollary}
\begin{proof}
With $1_b$ the constant valuation in bidegree $b$, the product
$1_{a_1}*\cdots*1_{a_k}$ counts the chains with successive
rank and nullity increments $a_i$, including the two end steps.
These are exactly the basis vectors in Theorem~\ref{thm:cycinc}
on this class. The one-factor term in the expansion of $V_b$
is $V_b(U_b)1_b$, since no nonempty list occurs on the uniform
matroid $U_b$ of bidegree $b$. Replacing each $1_{a_i}$ by
$V_{a_i}$ therefore gives a triangular change of basis by length,
with diagonal entry $\prod_i V_{a_i}(U_{a_i})\ne0$.
Induction on $r+q$ in~\eqref{eq:jumpgeneration} gives the assertion
about commutators.
\end{proof}

More generally one may replace the volume in each bidegree
by any additive invariant nonzero on the uniform matroid of
that bidegree. The argument proves both assertions unchanged.
In particular one may use the beta invariant by
Lemma~\ref{lem:betafacts}.

\subsection{The common kernel on an elementary split face}\label{sec:splitker}

On the elementary split face without loops or coloops, marking
a nonempty proper cyclic flat leaves no other intermediate cyclic flat
on either side of the chain. The jump formula therefore reduces
to a comparison of opposite types. Write
\[
 \mathcal D=\{(s,b):1\le s<r,\ 1\le b<q\},\qquad
 \bar t=(r-s,q-b)\quad\text{for }t=(s,b).
\]
For $T\subseteq\mathcal D$ let $\mathcal E_T$ be the subface in
which only types in $T$ can occur. Its coordinates are $m_t=z_{(t)}$
for $t\in T$. It contains the origin (the uniform point) and each
unit vector (a single cyclic flat). Regard all differences
$\delta$ of points as vectors on $\mathcal D$, extended by zero
outside $T$.

\begin{theorem}[Opposite types]\label{thm:splitker}
Two points of $\mathcal E_T$ agree on all invariant additive
valuations if and only if their coordinate difference satisfies
\begin{equation}\label{eq:balancedkernel}
           \delta_t=\delta_{\bar t}\quad(t\in\mathcal D),
                    \qquad \sum_{t\in\mathcal D}\delta_t=0 .
\end{equation}
In particular the joint kernel on the direction space has dimension
$\max(0,p-1)$, where $p$ is the number of orbits of $t\mapsto\bar t$
entirely contained in $T$. An orbit of size one is counted once.
\end{theorem}
\begin{proof}
Let $N_t$ have one proper nonempty cyclic flat of type $t$.
For each matroid defining $\mathcal E_T$, the nonempty proper
cyclic flats are incomparable. For any such flat $F$, neither
$M|F$ nor $M/F$ has a nonempty proper cyclic flat. Hence both
are uniform by~\eqref{eq:cycrank26}. Writing $U_t$ for the uniform
matroid of bidegree $t$, we obtain
\[
     [f,g](M)=f(U_t)g(U_{\bar t})(m_t-m_{\bar t}).
\]
This formula also holds when $t=\bar t$, in which case it
vanishes. Taking the two volume functions detects the difference
for every nonfixed pair. Thus the commutator part of
Theorem~\ref{thm:jumps} vanishes on $\delta$ exactly when
$\delta_t=\delta_{\bar t}$ for every $t$.

The two closed halves of the split at $x(S)=s$, $|S|=s+b$,
are base polytopes of labelings of $N_t$ and $N_{\bar t}$.
Their intersection is lower dimensional. In particular
$V(N_t)+V(N_{\bar t})=V(U)$. By~\eqref{eq:stable}, on a
difference with equal opposite entries the volume difference is
\[
    \sum_t\delta_t(V(N_t)-V(U))
          =-\tfrac12 V(U)\sum_t\delta_t .
\]
This proves~\eqref{eq:balancedkernel}. The difference vectors span
the whole coordinate space on $T$ because the face contains the
origin and every unit vector. On that space, the symmetry equations
leave one free scalar per complete orbit and force zero on the
others. The sum imposes one more independent equation if at least
one complete orbit occurs.
\end{proof}

For example, take $r=q=3$. The midpoints of the two pairs
\[
  (N_{(1,1)},N_{(2,2)}),\qquad (N_{(1,2)},N_{(2,1)})
\]
have disjoint nonzero cyclic types. Nevertheless every invariant
additive valuation takes value $f(U)/2$ at both midpoints.
Thus even the whole Schubert vector can lose affine information
outside the paving face.

\majorpart{Volume and Schubert coefficients}{sec:volbeta}{sec:cost26}{%
For a connected
matroid we compare the volume of the base polytope with the beta
invariant. The difference, after normalization, is a weighted sum of
Schubert coefficients. We first determine its extrema and then ask
which of the individual coefficients suffice to recover a point of
the paving face.}

\section{The volume lower bound and its equality cases}\label{sec:volbeta}

Take a vertex of $P(M)$ as the apex of pyramids over the coordinate
facets that miss it. The bases of these pyramids are polytopes of
deletions and contractions. The key choice is the apex. A greedy
basis for the weights $\beta(M\setminus e)$ gives the lower bound
by induction and restricts the possible equality cases.

Throughout Sections~\ref{sec:volbeta}--\ref{sec:cost26}, $M$ has rank $1\le r<n$ on $n$ elements and
$q=n-r$. We take normalized volume $V(M)$ in the affine lattice
$x(E)=r$, with a unimodular simplex of volume one. Thus
$V(M)=0$ if $\dim P(M)<n-1$. Recall Crapo's beta
invariant~\cite{Crapo} and write
\[
 \beta(M)=(-1)^r\sum_{X\subseteq E}(-1)^{|X|}\rho_M(X),
 \qquad C_{r,n}=\binom{n-2}{r-1},\qquad
 \mathfrak d(M)=V(M)-C_{r,n}\beta(M).
\]
Integration of indicators gives the valuativity of $V$, and
Lemma~\ref{lem:coords} gives that of $\beta$. Ardila, Benedetti
and Doker~\cite{ABD} express volume using beta invariants of minors.
Ashraf~\cite[Theorem~1.1]{Ashraf} gives a volume formula in terms
of cyclic chains. Chavez et al.~\cite{EhrBeta} obtain $\beta$ from
a shifted Ehrhart polynomial. Our comparison bounds $V(M)$ below
in terms of $\beta(M)$ alone.

\subsection{The coordinate facets}
A nontrivial separation $E=A\sqcup B$ with
$\rho(A)+\rho(B)=r$ gives a direct sum. Indeed submodularity, first
with $A$ and then with $B$, gives additivity of rank across the two
parts on all subsets. The absence of such a separation is connectedness.
We record the elementary consequences used in the induction.

\begin{lemma}\label{lem:betafacts}
The dimension of $P(M)$ is $n-1$ precisely for connected $M$.
With at least two elements, $\beta$ is zero on disconnected matroids
and positive on connected matroids. It is invariant under duality.
For a nonloop, noncoloop $e$,
\[
              \beta(M)=\beta(M\setminus e)+\beta(M/e).
\]
\end{lemma}
\begin{proof}
A separation gives an additional equation on $P(M)$.
Conversely join $i,j$ if two bases are related by exchanging them.
The basis graph is connected by exchanges toward a target basis.
Thus a component of the label graph meets every basis in the same
number of elements, which is its rank by basis extension. Two or more
components give a separation. If this graph is connected its edge
differences span the sum-zero subspace, proving the dimension claim.

For a direct sum, summing either rank contribution over subsets of
the other part gives zero. The dual rank formula gives invariance,
since constant and singleton terms have alternating sum zero when
$n\ge2$. Splitting the subset sum according to membership of $e$
gives the recursion. On one element the values are one for a coloop
and zero for a loop.

For the positivity assertion it suffices to show that if $M$ is
connected and $M\setminus e$ is disconnected then $M/e$ is connected.
Separate the deletion into its connected summands $D_i$.
The element $e$ belongs to the closure of no union of a proper
subcollection of the $D_i$, since that union together with $e$
would give a separation of $M$. Hence contraction preserves the
restriction to each such union. Any separation of the contraction must
respect the connected $D_i$. But the sum of the ranks of its two
parts would then be $r$, whereas the contraction has rank $r-1$.
Induction, starting with $U_{1,2}$, proves positivity.
\end{proof}

For $r,q\ge2$ put
\[
       A=\binom{n-3}{r-1},\qquad B=\binom{n-3}{r-2},
       \qquad A+B=C_{r,n}.
\]
For brevity write $\beta_e^-=\beta(M\setminus e)$ and
$\beta_e^+=\beta(M/e)$.

\begin{lemma}\label{lem:betapyramids}
For connected $M$ with $r,q\ge2$ and each basis $I$,
\begin{equation}\label{eq:pyramid}
 V(M)\ \ge\
 \sum_{e\in I}V(M\setminus e)+\sum_{e\notin I} V(M/e).
\end{equation}
\end{lemma}
\begin{proof}
Take the vertex $\ind_I$ as apex. The convex hulls of this vertex
with the facets missing it have disjoint interiors. Indeed, the ray
from the vertex through an interior point has a unique last point
of the polytope, and for an interior point of a pyramid that point
lies in the relative interior of its base.
For $e\in I$ keep the coordinate face $x_e=0$, and for $e\notin I$
keep $x_e=1$. These are the base polytopes of the indicated minors
after omitting the fixed coordinate. The full-dimensional ones in
their coordinate hyperplanes are distinct facets, since the restrictions
of two different coordinate functionals to the sum-zero space are
not proportional for $n\ge3$. Each pyramid has lattice height one.
In fact the height coordinate takes value one on a difference of
two standard unit vectors, and the kernel lattice is the lattice of
the facet hyperplane. In these coordinates the usual pyramid volume
formula, multiplied by $(n-1)!$, gives exactly the normalized facet
volume. The other coordinate faces contribute zero.
\end{proof}

\begin{lemma}\label{lem:betagreedy}
Let $M$ be connected with $r,q\ge2$. There is a basis $I$ such that
\begin{equation}\label{eq:betagreedy}
 A\sum_{e\in I}\beta_e^-+B\sum_{e\notin I}\beta_e^+
               \ \ge\ (A+B)\beta(M).
\end{equation}
If $r,q\ge3$ and $M\not\cong T_{r,n}$, the right side can be
increased by $\min(A,B)\beta(M)$.
\end{lemma}
\begin{proof}
Set $p_e=\beta_e^-/\beta(M)$. By Lemma~\ref{lem:betafacts},
$1-p_e=\beta_e^+/\beta(M)$ and $0\le p_e\le1$. Choose a basis
$I$ greedily in decreasing order of $p_e$.
For each $0<t<1$ put $S_t=\{e:p_e\ge t\}$. This is a prefix even
when some weights coincide. Hence
\[
 |I\cap S_t|=\rho(S_t),\qquad
 |(E\setminus I)\cap(E\setminus S_t)|=q-|S_t|+\rho(S_t)
 =\rho^*(E\setminus S_t)
\]
by the dual rank formula.

On integrating over $0<t<1$, an element of $I$ contributes for an
interval of length $p_e$, and an element of $E\setminus I$ for an
interval of length $1-p_e$. Thus the left side of~\eqref{eq:betagreedy}
divided by $\beta(M)$ is
\begin{equation}\label{eq:beta-layer}
       \int_0^1\bigl(A\rho(S_t)+B\rho^*(E\setminus S_t)\bigr)\,dt.
\end{equation}
For a nonempty proper set both ranks are at least one.
At the empty and full sets the excesses over $A+B$ are, respectively,
\[
                (q-1)B-A=(r-2)A,\qquad
                (r-1)A-B=(q-2)B .
\]
These quantities are nonnegative, proving~\eqref{eq:betagreedy}.

We next determine when both ranks can be one.
For a nonempty proper $S$, the pair
$(\rho(S),\rho^*(E\setminus S))=(1,1)$ forces $|S|=q$ by duality.
The elements of $S$ are parallel.
If the parallel class were larger, simplification would leave at
most $r$ elements. A matroid of rank $r$ on at most $r$ elements
is free and, for $r\ge2$, disconnected. This contradicts
connectedness of $M$, since a separation of the simplification
lifts to $M$ by placing each parallel class with its representative.

Replacing $S$ by a single element therefore gives a connected
rank-$r$ matroid on $r+1$ elements. Its unique circuit must contain
every element, so it is $U_{r,r+1}$. Restoring $S$ gives $T_{r,n}$.
If $M\not\cong T_{r,n}$, at least one of the two positive
ranks is at least two for every proper nonempty $S_t$. This adds
at least $\min(A,B)$ to $A+B$. When $r,q\ge3$ the two end
cases above give the same improvement.
\end{proof}

\begin{theorem}[The volume--beta inequality and its gap]\label{thm:beta-full}
For every connected rank-$r$ matroid $M$ on $n\ge2$ elements,
\[
 V(M)\ge C_{r,n}\beta(M).
\]
Equality holds exactly for $T_{r,n}$ and $U_{2,4}$, up to isomorphism.
For $r,q\ge3$ outside the minimal isomorphism class,
\[
         \mathfrak d(M)\ \ge\ \min(A,B)\,\beta(M).
\]
\end{theorem}
\begin{proof}
We induct on $n$. If $r=1$ or $q=1$, connectedness forces
$M=U_{r,n}\cong T_{r,n}$. Its polytope is a unimodular simplex
and its beta invariant is one. Now let $r,q\ge2$. For the basis
$I$ of Lemma~\ref{lem:betagreedy}, apply~\eqref{eq:pyramid}.
Each deletion has rank $r$ on $n-1$ elements and each contraction
has rank $r-1$. Induction gives the lower bounds $A\beta_e^-$
and $B\beta_e^+$, respectively. For a disconnected minor both
sides vanish by Lemma~\ref{lem:betafacts}. Summing and applying
\eqref{eq:betagreedy} gives the inequality and the stated gap.

If $r=2$ and $q>2$, only the empty set among the two end sets in
\eqref{eq:beta-layer} can give equality. At least one $p_e$ is positive.
Indeed a connected rank-two matroid has at least three parallel classes.
If a class is repeated, deleting one of its elements preserves connectivity.
Otherwise $M=U_{2,n}$ and $n>4$. Thus $S_t$ is nonempty on an
interval of positive length. Equality in the volume bound requires
equality in the integral estimate, whose integrand is everywhere
at least $A+B$. On that interval, equality almost everywhere forces
a proper set with ranks $(1,1)$, hence $M\cong T_{2,n}$. Duality
treats $q=2<r$, since $x\mapsto\one-x$ preserves lattice volume
and the dual of $T_{r,n}$ is $T_{q,n}$.
For $r=q=2$ the only connected possibilities are $T_{2,4}$ and
$U_{2,4}$. The latter has beta invariant two and normalized volume four,
as follows by cutting its octahedron into the two height-one pyramids
over the square $x_1+x_2=1$.

Finally, for $T_{r,n}$ with $r,q\ge2$, deleting parallel copies
preserves beta since the corresponding contractions have a loop.
Thus $\beta(T_{r,n})=\beta(U_{r,r+1})=1$.
For the parallel class $S$ the base polytope has one vertex with
$x(S)=0$. Its other vertices form a product of unimodular simplices
of dimensions $r-1,q-1$ at $x(S)=1$. The normalized volume of the
product is $\binom{n-2}{r-1}$ by the factorial normalization,
and its pyramid has height one. This proves equality.
\end{proof}

This proves Conjecture~6.5 of Hamre, Schr\"oter, Vecchi and
Verkama~\cite{HSVV} for $n\ge2$. For example, the connected uniform
$U_{3,6}$ has beta invariant six and normalized volume $66$.
The lower threshold is $36$ and the gap estimate contributes at least
$18$ more. The uniform values follow by the alternating subset sum
and by the descent count in Lemma~\ref{lem:chow}.

\begin{corollary}\label{cor:volnonlocal}
For $r,q\ge2$ and $n>4$, $\mathfrak d$ is nonnegative on all matroids,
but it has no common nonnegative flag formula even on connected rational
realizations of this rank and size.
\end{corollary}
\begin{proof}
Disconnected matroids have both terms zero. Any complete flag of $U_{r,n}$
has singleton increases through rank $r-1$. Choose those $r-1$ elements
among the $r$ singleton classes of a labeling of $T_{r,n}$. The flag
occurs in that labeling. A nonnegative formula vanishing on all these
minimal matroids must therefore vanish at the uniform matroid, where
the inequality is strict. Both families are rationally representable.
\end{proof}

\subsection{The upper bound from the corank subdivision}\label{sec:schop}

In the corank subdivision of Joswig and Schr\"oter~\cite{JSsplit},
each nonempty proper cyclic flat contributes a cell outside
$P(M)$. Applying Theorem~\ref{thm:beta-full} to these cells will
give the opposite inequality for $M$.

Write $\Delta=\{x\in[0,1]^E:x(E)=r\}$, and let $M$ be loopless and
coloopless. For $F\subseteq E$ define
\[
    d_F(x)=x(F)-\rho(F),\qquad g(x)=\max_{F\subseteq E}d_F(x).
\]
The zero region is $P(M)$ by the rank inequalities.
Write $\mathcal Z(M)$ for the cyclic flats and
$\mathcal Z^\circ(M)=\mathcal Z(M)\setminus\{\varnothing,E\}$.
For $F\in\mathcal Z^\circ(M)$ put $G=E\setminus F$,
$s=\rho(F)$, $a=r-s$, $b=|F|-s$ and
$Q_F=\{x\in\Delta:g(x)=d_F(x)\}$.

\begin{lemma}\label{lem:outside}
The full-dimensional cells are the $Q_F$ and, for connected $M$,
$P(M)$. Each $Q_F$ is the base polytope of the connected matroid $N_F$
with bases
\begin{equation}\label{eq:outsidebases}
   |B|=r,\qquad B\cap F\text{ spans }M|F,\qquad
                        B\cap G\text{ is independent in }M/F .
\end{equation}
Moreover $N_F$ is minimal if and only if $F$ is a circuit-hyperplane.
\end{lemma}
\begin{proof}
If a maximizing set $F$ is not flat, adding an element of
$\cl(F)\setminus F$ increases $d_F(x)$ by $x_e$, forcing $x_e=0$.
If $e$ is a coloop of $M|F$, removing $e$ increases the value by
$1-x_e$, forcing $x_e=1$. Neither condition holds on an open set
in $\Delta$. The empty set and $E$ give the zero function, with
common region $P(M)$.
To test a specified $F$ it suffices to compare with its subsets
and supersets. For any $Y$, supermodularity gives
$d_Y+d_F\le d_{Y\cap F}+d_{Y\cup F}$, so these comparisons imply
$d_Y\le d_F$. Writing $I(K)$ for the independent-set polytope
of $K$, we obtain
\begin{equation}\label{eq:cellminors}
      \one_F-x_F\in I((M|F)^*),\qquad x_G\in I(M/F),\qquad
      x(E)=r .
\end{equation}
Here $x_F$ is the restriction of $x$ to $F$. Comparing with
$F\cup Y$ gives $x(Y)\le\rho_{M/F}(Y)$ for $Y\subseteq G$.
Comparing with $F\setminus S$ gives
$|S|-x(S)\le |S|-\rho(F)+\rho(F\setminus S)$ for $S\subseteq F$,
the dual rank bound on the first block. Both minors
in~\eqref{eq:cellminors} are loopless and $a,b>0$.

We check integrality because the two blocks share the total-sum
constraint. At fixed total $h$ between zero and the rank, run
the greedy algorithm in decreasing weight order and interpolate
between the two greedy independent sets of sizes $\lfloor h\rfloor$
and $\lceil h\rceil$. On every prefix $X$ the interpolation attains
$\min(h,\rho(X))$. Telescoping the weights proves optimality
even for signed objectives, since the total is fixed.

For $\delta=d_F(x)$ the two totals in~\eqref{eq:cellminors} are
$b-\delta$ and $a-\delta$, with $0\le\delta\le\min(a,b)$.
The optimal value for a linear objective is affine between
consecutive integer values of $\delta$, by the preceding interpolation
in each block. It therefore attains its maximum at an integer
$\delta$, where both greedy optimizers are integral. Exposing each
vertex by a linear objective proves that every vertex is integral.
Its support satisfies~\eqref{eq:outsidebases}.

Conversely, every set in~\eqref{eq:outsidebases} gives a feasible
zero--one point, hence a vertex. For basis exchange let $B,B'$ be
two such sets and remove $e\in B\setminus B'$. If $B\cap F$ loses
spanning, some element of $B'\cap F$ restores it, since $B'\cap F$
spans. Otherwise any new element of $B'\cap F$ works. If none is
available, the remaining $F$-block contains $B'\cap F$, so the
remaining $G$-block is smaller than $B'\cap G$ and augmentation
in $M/F$ applies.
To see full dimension choose $0<\delta<1$ and in each minor scale
the average of its basis vectors down to the prescribed total.
Every coordinate is positive and all nonempty rank bounds are strict.
This gives relative interior in the sum hyperplane and proves
connectedness. The regions are distinct, since the strict bounds
give a unique maximizing set. On a connected parent the zero cell
also has interior. Intersections of distinct full cells are common
proper faces by equality of the corresponding affine functions.

The face $\delta=0$ of $Q_F$ is $P(M|F)\times P(M/F)$.
It meets the open coordinate box because neither minor has loops
or coloops. In a minimal matroid of rank and corank at least two,
the only proper face meeting this box is the facet $x(S)=1$ for
its parallel class $S$. Indeed the box, the total and $x(S)\le1$
describe the pyramid in Theorem~\ref{thm:beta-full}.
If $N_F$ is minimal, the face $\delta=0$ must be this facet.
The two inward normals agree up to positive scaling modulo $\R\one$,
so $\ind_F=-c\ind_S+d\one$ for $c>0$. As $F$ and $S$ are nonempty
and proper, this forces $F=E\setminus S$, $c=d=1$ and
$s=r-1$. Thus $|F|=r$ and $F$ is cyclic of nullity one, so it is a
circuit-hyperplane. Conversely if $F$ is a circuit-hyperplane,
\eqref{eq:outsidebases} allows exactly $F$ and the results of one
exchange from $F$, giving the minimal matroid. A proper nonempty
cyclic flat here implies $r,q\ge2$.
\end{proof}

\begin{proposition}[The corank subdivision and the beta invariant]\label{prop:sumdef}
Let $M$ be loopless and coloopless with $r,q\ge2$, and put
$U=U_{r,n}$. Then
\begin{align}
 \beta(U)-\beta(M)&=\sum_{F\in\mathcal Z^\circ(M)}\beta(N_F),
 \label{eq:betasum}\\
 \mathfrak d(U)-\mathfrak d(M)
       &=\sum_{F\in\mathcal Z^\circ(M)}\mathfrak d(N_F),
 \label{eq:dsum}
\end{align}
where $N_F$ is specified by~\eqref{eq:outsidebases}.
In particular
\[
       |\mathcal Z(M)|-2\le\beta(U)-\beta(M),\qquad
 0\le\mathfrak d(M)\le\mathfrak d(U).
\]
Equality in the upper bound for $\mathfrak d(M)$ holds exactly for
sparse paving matroids. For $r,q\ge3$, $\mathfrak d(U)-\mathfrak d(M)$
is at least $\min(A,B)$
times the number of nonempty proper cyclic flats which are not
circuit-hyperplanes.
\end{proposition}

\begin{proof}
Full cells cover $\Delta$ by closedness and density of their interiors
in the subdivision. Every nonempty intersection of two or more distinct
full cells is a lower-dimensional matroid polytope. To see this directly,
maximize a linear functional exposing the common face on one cell.
Consecutive weight levels give a chain of prefixes. The maximizing
bases attain all prefix ranks, so they are obtained by independent basis
choices in the successive restriction-contraction minors. Their direct
sum is the face matroid. Both valuations vanish on these
intersections by Lemma~\ref{lem:betafacts}. If $M$ is disconnected
then $P(M)$ is itself lower dimensional and contributes zero.
Inclusion--exclusion thus gives both identities in either case.

Each $N_F$ is connected, so its beta invariant is a positive
integer. It cannot be $U_{2,4}$ since $Q_F$ is a proper cell of
$\Delta$. By Theorem~\ref{thm:beta-full} and Lemma~\ref{lem:outside},
$\mathfrak d(N_F)$ vanishes exactly for a circuit-hyperplane $F$.
Every other summand is at least $\min(A,B)$ when $r,q\ge3$.

For the last equivalence, if both $M$ and its dual are paving, a
nonempty proper cyclic flat and its complement in the dual have sizes
at least $r$ and $q$. They must have these exact sizes and are circuits,
so the flat is a circuit-hyperplane. Conversely the closure of any
circuit of size less than $r$ is a nonempty proper cyclic flat of
rank at most $r-2$. The dual argument gives the same conclusion
for small cocircuits by complementation. This proves the equivalence.
\end{proof}

Together with Theorem~\ref{thm:beta-full}, this proves
Theorem~\ref{main:volume}. In rank or corank one the unique connected
matroid is uniform and both bounds are equalities.

\begin{example}\label{ex:sixsplit}
In rank three on six elements put $D_t=N_{(t)}$ for a
single nonempty proper cyclic type $t$. Complementation of cuts
pairs the four possible types in two ways. The volume and beta calculations give
\begin{center}
\begin{tabular}{@{}lrrrr@{}}
\toprule
Matroid & $\beta$ & $V$ & $\mathfrak d$ & $|\mathcal Z^\circ|$\\
\midrule
$U_{3,6}$ & 6 & 66 & 30 & 0\\
$D_{(1,2)}$ & 1 & 6 & 0 & 1\\
$D_{(2,1)}$ & 5 & 60 & 30 & 1\\
$D_{(1,1)}$ & 3 & 33 & 15 & 1\\
$D_{(2,2)}$ & 3 & 33 & 15 & 1\\
\bottomrule
\end{tabular}
\end{center}
For an elementary verification of the uniform volume use the first
five coordinates and eliminate the sixth. The resulting region in
the unit cube satisfies $2\le\sum_{i=1}^5 x_i\le3$.
Inclusion--exclusion on the five upper bounds gives normalized
volume $(3^5-5\cdot2^5+10)-(2^5-5)=66$.
The first cut of the introduction separates $T_{3,6}$ from the
matroid missing a single basis. For the second cut the two sides
are dual, so both the volume and beta contributions split equally.

Each pair of opposite types has midpoint value $f(U)/2$ for
every invariant additive valuation $f$. In the first pair the
individual values of $\mathfrak d$ are $0$ and $30$, whereas
in the second both values are $15$.
\end{example}

\section{Schubert coefficients and the volume excess}\label{sec:schubert}

\subsection{Schubert indices and descent sets}\label{sec:schubert-test}
Let $\eta$ be a partition of $n-1$ in the $r$ by $q$ rectangle.
Write $\eta^c$ for the rotated complement, $h=(q,1^{r-1})$ for
the hook, and $f^\eta$ for the number of standard Young tableaux of
shape $\eta$. In $d_{\eta^c}(M)$ the subscript is the index of a
Schubert class. The tableaux we count have shape $\eta$.
We always take the component of dimension $n-1$ of the matroid
Chow class. For disconnected $M$ this component is zero, even
though the class in its intrinsic dimension need not vanish.

The valuative construction of Fink and Speyer~\cite{FSpeyer}
and the tableau rule of Hamre, Schr\"oter, Vecchi and
Verkama~\cite[Theorems~2.17, 4.11, 4.18 and Corollary~4.19]{HSVV}
give the following computation on nested matroids.
Order the elements so that the cyclic flats are prefixes. The
constraints on a nested base polytope then bound prefix sums from
above. Cut the polytope by the hyperplanes on which a prefix sum
is an integer. For each
full-dimensional strip record
\[
 c_i=\lfloor x_1+\cdots+x_i\rfloor\quad(1\le i<n)
 \quad\text{in its interior},\qquad
 D=\{i\le n-2:c_{i+1}=c_i+1\}.
\]
Sum over strips the number of standard tableaux of shape $\eta$ with
descent set $D$, where $i$ is a descent when $i+1$ occurs in a lower
row. Summing over the strips gives $d_{\eta^c}(M)$.
For the triangulation of the hypersimplex see Lam and
Postnikov~\cite{LamPostnikov}. For the decomposition into snakes
see the longer version of Benedetti, Knauer and Valencia
Porras~\cite{BKV}.

Indeed $c_1=0$ and $c_{n-1}=r-1$. The strips are the snakes
whose upper and lower bounds differ by one at every internal
prefix. The jumps of $c_i$ specify the turns of the snake.
If $Z_i$ is a nonempty proper cyclic flat of rank $s_i$, its
inequality selects exactly the strips with $c_{|Z_i|}<s_i$.
Since $c_j=|D\cap\{1,\ldots,j-1\}|$, this is the condition
on descents in~\cite[Corollary~4.19]{HSVV}. The nested basis
therefore also gives a purely numerical definition of the
coefficients by linear extension.

\begin{lemma}\label{lem:chow}
For loopless matroids, in the preceding convention,
\[
        d_{h^c}(M)=\beta(M),\qquad
        \sum_{\eta\vdash n-1,\ \eta\subseteq q^r}
                    f^\eta d_{\eta^c}(M)=V(M).
\]
In particular $\mathfrak d(M)=\sum_{\eta\ne h} f^\eta d_{\eta^c}(M)$,
with the same range of partitions.
\end{lemma}
\begin{proof}
Speyer~\cite{SpeyerBeta} proved the hook identity and
Hamre~\cite{Hamre} the degree identity. We verify both on the
nested basis by computing the contribution from each full strip.

In the prefix coordinates $y_i=x_1+\cdots+x_i-c_i$, a full strip
is the subset of the
unit cube on $n-1$ coordinates with $y_i\ge y_{i+1}$ for $i\in D$
and $y_i\le y_{i+1}$ otherwise. The coordinate change is unimodular.
The total ordering simplices have normalized volume one, so the volume
is the number of permutations of $[n-1]$ with descent set $D$.

By the Robinson--Schensted correspondence~\cite[Chapter~7]{StanleyEC2},
this number is
\[
  \sum_\eta f^\eta
    |\{T\in\operatorname{SYT}(\eta):\operatorname{Des}T=D\}|.
\]
Indeed, under row insertion the recording tableau has descent set
$D$, and the insertion tableau can be any standard tableau of the
same shape. A tableau with $r-1$ descents has at most $r$ rows,
since the first entry in each new row follows a descent. Its first
row has at most $q$ boxes, since the $r-1$ entries following the
descents lie below it. Hence the sum ranges over shapes in the
$r$ by $q$ rectangle. Summing over the strips proves the degree
identity.

For the beta identity we first check that the strips and their
nonempty intersections are matroid polytopes. Integral prefix
bounds have integral vertices. Indeed, in prefix coordinates all inequalities
are integral bounds on differences. At a vertex each component of
the tight differences must be joined to a fixed coordinate, otherwise
it can be perturbed. For two feasible bases and an outgoing label $i$,
take the last upper-tight prefix before $i$ and the first lower-tight
prefix at or after $i$, using the empty and full prefixes if necessary.
Write $a,b$ for these prefix lengths and $B,B'$ for the two
bases, with $i\in B\setminus B'$. The bound at $a$ is tight
from above for $B$, and that at $b$ from below. Thus $B'$
contains at least as many elements of $(a,b]$ as $B$ does.
Since $i$ is missing from $B'$, some $j\in B'\setminus B$ lies
in this interval. Exchanging $i$ for $j$ respects every prefix
bound by the choice of $a,b$.

Each full strip has beta invariant one. For $n>2$, if $1\notin D$
the first two labels are parallel.
Deleting the first leaves the shorter strip and contraction has a loop.
If $1\in D$ the first two labels are in series. Contracting the first
leaves the shorter strip and deletion has a coloop. In the $y$ coordinates
these operations set $y_1$ to zero or one, respectively, freeing the
remaining coordinates. The recursion stops at $U_{1,2}$.
Lower-dimensional overlaps have beta zero. The hook tableau with the
given descent set is unique, since its first column consists of $1$
and the successors of the descents. Thus the hook counts the same
strips. A nested matroid whose base polytope has dimension below $n-1$ contributes zero on both sides.
Linearity and Theorem~\ref{thm:wordbasis} give the identities on all
loopless matroids. Finally $f^h=\binom{n-2}{r-1}$ by the same
first-column description.
\end{proof}

\begin{theorem}[Recognition by the non-hook coefficients]\label{thm:schubert}
Let $M$ be connected. The following are equivalent.
\begin{enumerate}
\item\label{cond:sparse} $M$ is sparse paving.
\item\label{cond:nonhook} $d_{\eta^c}(M)=d_{\eta^c}(U)$ for every
$\eta\ne h$ in the range of Lemma~\ref{lem:chow}.
\item\label{cond:excess} $\mathfrak d(M)=\mathfrak d(U)$.
\end{enumerate}
\end{theorem}
\begin{proof}
Lemma~\ref{lem:chow} gives \eqref{cond:nonhook} $\Rightarrow$
\eqref{cond:excess}. For $r,q\ge2$, Proposition~\ref{prop:sumdef}
gives \eqref{cond:excess} $\Rightarrow$ \eqref{cond:sparse}. For rank or corank
one the only connected matroid is uniform, so all three statements
hold.

The implication \eqref{cond:sparse} $\Rightarrow$ \eqref{cond:nonhook}
is Hamre's
theorem~\cite[Theorem~1.1]{Hamre}. Here is a proof using strips.
Take $r,q\ge2$ and put a prescribed $r$-set $F$ first in the
ordering. Impose the bound $x(F)\le r-1$ on the uniform polytope.
The closure of the removed cap is a minimal matroid polytope with
one full strip. Indeed,
the first $r$ coordinates have total at least $r-1$, forcing
$D=\{1,\ldots,r-1\}$. The first $r$ entries of a tableau with
these descents form a column. All subsequent entries must be
in the first row, so only the hook contributes.

For a sparse paving matroid the deleted
open caps are disjoint. Indeed two circuit-hyperplanes meet in at most
$r-2$ elements and $x(F)+x(F')\le r+|F\cap F'|$. Every missing basis is a circuit-hyperplane.
The box, total and these bounds suffice, since any other subset of
size at least $r$ spans and all smaller subsets are independent. Hence the indicator
difference is the sum of the single-cap differences.
Apply linearity.
\end{proof}

Thus \eqref{cond:nonhook} $\Rightarrow$ \eqref{cond:sparse} settles Hamre's
Conjecture~1.3~\cite[also Conjecture~5.8]{Hamre}. The argument
uses the weighted sum in Lemma~\ref{lem:chow} and the equality
case of the volume bound. It requires no sign information about
individual Schubert coefficients.

\subsection{Individual coefficients in cyclic chain coordinates}\label{sec:incschur}
The corank subdivision also bounds each Schubert coefficient
separately. Here we need the following positivity result.

\begin{theorem}[Larson--Stapledon {\cite[Corollary~1.10]{LS26}}]\label{thm:LS26}
All Schur coefficients of every matroid are nonnegative.
In our indexing, for $\eta\vdash n-1$ in $q^r$ this gives
$d_{\eta^c}(M)\ge0$.
\end{theorem}
This settles the nonnegativity conjecture of Berget and
Fink~\cite[Conjecture~9.13]{BergetFink}. For connected $M$, the
coefficient $a_\eta$ of Larson and Stapledon pairs the class
with the Schur class of shape $\eta$. This picks out the index
$\eta^c$ in our notation. For an extension to filtered bundles
and flag matroids see Li~\cite{LiFilt26}.

\begin{corollary}\label{cor:schurupper}
Suppose $M$ has neither loops nor coloops, $1\le r<n$. For every
$\eta\vdash n-1$ in $q^r$,
\begin{equation}\label{eq:schursum26}
 0\le d_{\eta^c}(M)
   =d_{\eta^c}(U_{r,n})-
       \sum_{F\in\mathcal Z^\circ(M)}d_{\eta^c}(N_F)
   \le d_{\eta^c}(U_{r,n}).
\end{equation}
For any list of shapes the upper equalities hold together precisely
when every complementary cell has coefficient zero at every shape
on the list. In particular for connected $M$, taking all non-hook
shapes gives the sparse paving criterion of Theorem~\ref{thm:schubert}.
\end{corollary}
\begin{proof}
Apply the component of the valuative Chow class of dimension $n-1$
to the subdivision of Lemma~\ref{lem:outside}. The lower-dimensional
intersections vanish, including the zero region if $M$ is disconnected.
The upper bound and its equality criterion follow from
Theorem~\ref{thm:LS26} on the individual full cells.
\end{proof}

For a standard tableau $T$ let
\[
 e_T(m)=|\operatorname{Des}(T)\cap\{1,\ldots,m-1\}|.
\]
Write $\mathcal T_\eta$ for the standard tableaux of shape $\eta$
with exactly $r-1$ descents. For each list $D$ of cyclic types set
\[
 K_\eta(D)=
 |\{T\in\mathcal T_\eta:e_T(s+b)\ge s
                       \text{ for all }(s,b)\in D\}|.
\]
The empty list imposes no constraint.

\begin{proposition}\label{prop:descent26}
For the dimension convention above,
\begin{equation}\label{eq:cyclicdescent}
          d_{\eta^c}(M)=\sum_D(-1)^{|D|}z_D(M)K_\eta(D).
\end{equation}
In the same formula replacing $K_\eta(D)$ by
$\sum_\eta f^\eta K_\eta(D)$ gives $V(M)$, and replacing it by
$K_h(D)$ for the hook $h=(q,1^{r-1})$ gives $\beta(M)$.
\end{proposition}
\begin{proof}
For a nested matroid $N_A$, the strip rule counts precisely those
$T\in\mathcal T_\eta$ for which $e_T(s+b)<s$ at every entry
of $A$. The rule extends to a loop block or a terminal coloop
block with both sides zero. Indeed, the inequality at $s=0$
is impossible. At $b=q$, at most $r-s-1$ descents can occur
at positions $s+q$ and later, so the inequality again fails.
Apply inclusion--exclusion to the violations of the inequalities.
Each sublist $D$ of $A$ occurs once and all other $z_D$ vanish.
Theorem~\ref{thm:cycinc} extends the identity to all matroids.
The last two assertions follow from Lemma~\ref{lem:chow}, also
when the dimension drops.
\end{proof}

The alternating signs in~\eqref{eq:cyclicdescent} can give
negative contributions even for a single descent set.
For instance, remove two disjoint triples from the bases of
$U_{3,6}$. Both become circuit-hyperplanes. A hook tableau with
descent set $\{1,2\}$ contributes $1-2=-1$, since it violates the
inequality at both triples and they form no chain. Positivity of the
sum over a shape therefore cannot be checked one descent set
at a time.

\subsection{Shapes with a full first row}\label{sec:row26}
Hamre, Schr\"oter, Vecchi and Verkama~\cite[Theorem~5.11]{HSVV}
proved strict positivity for connected paving matroids at shapes
$(q,m+1,1^{r-m-2})$ in their stated range. Their Problem~6.2
asks for nonnegativity for every shape with a full first row.
Theorem~\ref{thm:LS26} gives this sign. Counting tableaux gives
a quantitative comparison with the hook, including strictness
for connected nonuniform matroids at non-hook shapes.

For a partition $\mu$ let $\ell(\mu)$ be its number of positive
parts and let $S_\mu(k)$ count semistandard Young
tableaux of shape $\mu$ on $\{1,\ldots,k\}$, weak along rows and
strict down columns. Put $S_\mu(k)=0$ for $k<\ell(\mu)$.
Write $\mathcal H(M)$ for the hyperplanes of size at least $r$.

\begin{theorem}\label{thm:fullrow26}
Let $2\le r<n$, let $M$ be a paving matroid and let
$\eta=(q,\lambda)$ be a partition of $n-1$ fitting in $q^r$.
Set $\mu=\lambda^{\mathsf t}$, so $|\mu|=r-1$. Then
\begin{equation}\label{eq:pavingrow26}
 d_{\eta^c}(M)=S_\mu(q)-
          \sum_{H\in\mathcal H(M)}S_\mu(|H|-r+1).
\end{equation}
In particular,
\begin{equation}\label{eq:normalizedrow26}
   \frac{\beta(M)}{\binom{n-2}{r-1}}
   \ \le\
   \frac{d_{\eta^c}(M)}{d_{\eta^c}(U_{r,n})}
   \ \le\ 1 .
\end{equation}
The left inequality is strict for a connected nonuniform paving
matroid and a non-hook shape. The right equality holds exactly
when every hyperplane has size at most $r+\ell(\mu)-2$.
All these coefficients are strictly positive when $M$ is connected.
\end{theorem}

\begin{proof}
The nonempty proper cyclic flats of $M$ are precisely the members
of $\mathcal H(M)$. Indeed a cyclic flat of positive rank contains
a circuit of size at least $r$, and a hyperplane of size at least
$r$ restricts to a uniform matroid of rank $r-1$. These flats are
incomparable. Thus only chains of length one contribute to the difference
from the uniform coefficient in~\eqref{eq:cyclicdescent}. A hyperplane
of size $h$ contributes the number of tableaux for which all $r-1$
descents occur before position $h$.

Transpose the tableau. Its descent set is the complement in
$[n-2]$, since for consecutive entries precisely one of moving to
a lower row and moving to a later column occurs. The transpose
therefore has $q-1$ descents. Split the entries into runs at those
descents and replace each run by its index. Within a run the
columns strictly increase, so this gives a semistandard tableau
with $q$ symbols. Its first column has height $q$ and must contain
$1,\ldots,q$ in order. Conversely standardize equal symbols from
left to right. Each boundary between successive symbols is a
descent, since the last occurrence of $i$ is in a row at most $i$
and the first occurrence of $i+1$ lies in row $i+1$.
Deleting the forced first column leaves shape $\mu$ and imposes
no new constraint, since entries in row $i$ are at least $i$.
This proves $|\mathcal T_\eta|=S_\mu(q)>0$.

A tableau contributes to the term for $H$ precisely when every position
$h,\ldots,n-2$ is a descent of the transpose. Its last $n-1-h$
runs are then singletons, and conversely. These are precisely the
symbols that may occur only in the forced first column. The
remaining shape therefore uses just the first
$q-(n-1-h)=h-r+1$ symbols. This proves~\eqref{eq:pavingrow26}.

For the normalization we use the dimension formula for Schur
polynomials~\cite[Chapter~7]{StanleyEC2}. With zeros appended to
$\mu$ and $k\ge\ell(\mu)$, it reads
\begin{equation}\label{eq:weyl26}
       S_\mu(k)=\prod_{1\le i<j\le k}
                      \frac{\mu_i-\mu_j+j-i}{j-i}.
\end{equation}
Indeed put $x_i=\mu_i+k-i$. The determinant with rows indexed by
$i$ and columns $\binom{x_i}{k-j}$, $1\le j\le k$, is the product
on the right by the Vandermonde determinant. On deleting the boxes
labeled $k$ the remaining shape $\alpha$ satisfies
$\mu_i\ge\alpha_i\ge\mu_{i+1}$ for $i<k$, and all such shapes
occur. Thus $y_i=\alpha_i+k-1-i$ runs independently over the
integers $x_{i+1}\le y_i<x_i$. Summing the determinants of order
$k-1$ row by row gives the differences
$\binom{x_i}{k-j}-\binom{x_{i+1}}{k-j}$ for $j<k$.
Subtracting successive rows of the original determinant and
expanding its last column gives exactly this determinant of
differences. Induction from $k=1$ proves~\eqref{eq:weyl26}.

For $1\le k<q$, division in~\eqref{eq:weyl26} gives
\[
 \frac{S_\mu(k)}{S_\mu(q)}
 =\prod_{(i,j)\in\mu}\frac{k+j-i}{q+j-i}
 \ \le\ \frac{S_{(r-1)}(k)}{S_{(r-1)}(q)}
 =\frac{\binom{k+r-2}{r-1}}{\binom{q+r-2}{r-1}} .
\]
For the product identity when $k\ge\ell(\mu)$ cancel the common
pairs and telescope the remaining factors in each row.
If $k<\ell(\mu)$ the product has a zero in cell $(k+1,1)$
and the inequality is strict. Otherwise each factor is positive
and increases with the content $j-i$. The $a$th box in row order
has content at most $a-1$, strictly smaller below the first row.
Hence the single row maximizes the ratio strictly unless $\mu$
is that row. For $k=q$ both ratios are one.

Divide~\eqref{eq:pavingrow26} by $S_\mu(q)$ and apply the ratio
bound to each summand at $k=|H|-r+1$. The one-row partition
$\mu=(r-1)$ corresponds to the hook, so the normalized coefficient
in this case is $\beta(M)/\binom{n-2}{r-1}$ by Lemma~\ref{lem:chow}.
This proves the lower bound. A nonuniform paving matroid has a
dependent $r$-set, whose closure is a large hyperplane. For
connected $M$ its size is at most $n-2$, since the complement
of a hyperplane of size $n-1$ is a coloop. Thus at least one
summand gives a strict comparison for a non-hook shape.
Equality in the upper bound holds precisely when each
$S_\mu(|H|-r+1)$ in~\eqref{eq:pavingrow26} vanishes,
or equivalently when $|H|-r+1<\ell(\mu)$ for every large hyperplane
$H$. For connected $M$, positivity follows from
Lemma~\ref{lem:betafacts} and the lower bound.
\end{proof}

\begin{corollary}\label{cor:recover26}
Suppose $2\le q\le r$. On coloopless paving matroids, the
$q-1$ shapes $(q,\mu_j^{\mathsf t})$ with
$\mu_j=(r-j,1^{j-1})$, $1\le j\le q-1$, determine the entire
unlabeled valuation point.
\end{corollary}
\begin{proof}
The possible sizes of large hyperplanes are $r,\ldots,n-2$.
Let $b_k$ count those of size $k+r-1$, $1\le k\le q-1$.
For $\mu_j$ the difference between the uniform coefficient and
the coefficient of $M$ in~\eqref{eq:pavingrow26} is
$\sum_k S_{\mu_j}(k)b_k$. The matrix vanishes for $k<j$
and has positive diagonal. Back substitution recovers the
$b_k$, which give all nonconstant cyclic chain coordinates on
this face. Apply Corollary~\ref{cor:inciso}.
\end{proof}

For example, with $r=q=4$ the three shapes below the forced
column give the matrix
\[
     \big(S_{\mu_j}(k)\big)_{j,k=1}^3=
       \begin{pmatrix}1&4&10\\0&2&8\\0&0&1\end{pmatrix}.
\]
Thus the third difference counts the six-element hyperplanes.
Subtracting their contribution from the second difference
recovers twice the number of five-element hyperplanes.

Duality gives the corresponding formula for shapes with a full first column on
matroids whose dual is paving. Indeed the orthogonal-complement
map on the Grassmannian sends the torus orbit closure of a realization
to that of a dual realization and transposes the Schubert index.
It acts on the torus by inversion. Applying this to the rational
nested matroids and extending by Theorem~\ref{thm:cycinc} gives the
duality assertion.

The condition $q\le r$ is necessary for recovery by full first
rows on the convex hull. When $q>r$, each polynomial $S_\mu(k)$
has degree $r-1$ and vanishes at zero. The coefficient differences
therefore lie in the span of the $r-1$ functions $\sum_k k^i b_k$ for
$1\le i\le r-1$. The vectors $(b_1,\ldots,b_{q-1})$ span an
affine space of dimension $q-1$. Indeed the uniform matroid
gives zero and a single flat of size $k+r-1$, $1\le k<q$, gives
each unit vector by~\eqref{eq:cycrank26}. Hence the coefficient map
has a nonzero kernel on the direction space of the affine hull.
A segment through a relative interior point in any such direction
gives distinct convex combinations with the same coefficients.
Its endpoints need not be individual matroid points.

\section{Recovering the paving face from Schubert coefficients}\label{sec:column}
A shape with a full first column converts the position of the
last descent into the multiplicity of one letter. We use this
statistic to recover the hyperplane counts in every corank
$q\ge2$ when $r\ge3$. The key step is to choose shapes whose
coefficient matrix reduces to a path.

\subsection{Hyperplane counts and the number of coefficients required}

In this section $n=r+q$, $Q=q-1$ and $r\ge2$, $q\ge2$.
Let $\mathcal P_{r,n}$ denote the face of $\unlab$ given by
coloopless paving matroids. It is exposed by maximizing the sum
of the ranks of all $(r-1)$-sets together with the sum of the
dual singleton ranks. Both attain their upper bounds at $U_{r,n}$.
For $1\le j\le Q$ set
\[
             m_j(M)=|\{H\in\mathcal H(M): |H|=n-1-j\}|.
\]
This orders sizes in decreasing order, so $m_j=b_{q-j}$ in
the notation of Corollary~\ref{cor:recover26}. In particular,
$m_1$ counts hyperplanes of size $n-2$ and $m_Q$ counts
circuit-hyperplanes. Since no hyperplane has size $n-1$, these
are all the nonconstant cyclic chain coordinates. As in Section~\ref{sec:row26}, the uniform
matroid and the single-flat examples give zero and the $Q$
unit vectors. Thus these counts are independent affine coordinates.

For a partition $\lambda$ of $Q$ of length at most $r$, append
zeros to reach length $r$ and write $\eta(\lambda)=\lambda+(1^r)$.
Its diagram has $n-1$ boxes in $q^r$ and its first column is full.
Use the convention
\[
       D_\lambda(M)
          =d_{\eta(\lambda)^c}(U_{r,n})-d_{\eta(\lambda)^c}(M).
\]
Omitting zero parts, define
\begin{equation}\label{eq:smallfamily}
 \begin{split}
    \mathcal L_Q={}&\{(Q-i,i):0\le i\le\lfloor Q/2\rfloor\}\\
       &{}\cup\{(Q-1-i,i,1):1\le i\le\lfloor(Q-1)/2\rfloor\}.
 \end{split}
\end{equation}
There are $Q$ of them. The second set is empty for $Q=1,2$.

\begin{theorem}[Full-column reconstruction]\label{thm:colrec}
For $r\ge3$, the map
\[
       \mathcal P_{r,n}\longrightarrow\R^Q,\qquad
             p\longmapsto (D_\lambda(p))_{\lambda\in\mathcal L_Q}
\]
is an affine isomorphism onto its image. No smaller number of
real-valued affine functions can give an injective map on the face.
\end{theorem}

The selected coefficients recover every real invariant valuation
at every point of the face. They need not recover the matroid.
In rank three on eight labels, prescribe two three-point lines
meeting at one point, or two disjoint three-point lines. Take
every other line to have size two. These matroids exist by
\eqref{eq:cycleaxiom}. Their line incidences differ, but their
hyperplane counts agree.

\subsection{The last run of a tableau}

Let $c_{\lambda,a}$ count semistandard tableaux of shape $\lambda$
with entries in $[r]$ in which the letter $r$ occurs $a$ times.
Put
\[
     P_\lambda(x)=\sum_{a=0}^Q c_{\lambda,a}x^a,\qquad
     H_{\lambda j}=\sum_{a=j}^Q c_{\lambda,a}.
\]
Thus $H_{\lambda j}$ counts tableaux in which the symbol $r$
occurs at least $j$ times.

\begin{lemma}\label{lem:coltail}
On $\mathcal P_{r,n}$ we have
\begin{equation}\label{eq:coltail}
                 D_\lambda=\sum_{j=1}^Q H_{\lambda j}\,m_j .
\end{equation}
\end{lemma}
\begin{proof}
A standard tableau of shape $\eta(\lambda)$ with $r-1$ descents
has exactly $r$ runs, obtained by cutting just after each descent.
Replace each run by its index. Rows are weakly increasing. Within a run the column numbers
increase strictly, so no symbol occurs twice in a column. The first column is forced to be
$1,\ldots,r$. Conversely, in a semistandard tableau of this shape
on $[r]$, standardize equal entries from left to right. The last
$i$ is in a row at most $i$ and the first $i+1$ is in row $i+1$.
Thus each run boundary is a descent. Deleting the first column
leaves an arbitrary semistandard tableau of shape $\lambda$, and
prepending that column to any such tableau is allowed.

The last run has length $1+a$. Its preceding descent is at position
$n-2-a$. In~\eqref{eq:cyclicdescent}, a hyperplane of size $n-1-j$
removes precisely the tableaux with all descents before this size.
This means $n-2-a<n-1-j$, or $a\ge j$. The hyperplanes are
incomparable, so there are no longer chains to add back.
\end{proof}

The content statistic here is a specialization of the
Kostka-number description for shapes with a full column
in~\cite[Corollary~4.10]{HSVV}. What we need is linear
independence for a particular list of shapes. We prove it by
retaining only high powers of the last variable.

\subsection{An alternant with two surviving terms}

For a partition $\lambda$ padded to length $r$ write
$k_i=\lambda_i+r-i$. Let $\mu^{(i)}$ be the partition obtained by
deleting $\lambda_i$ and adding one to each of the earlier parts.
The specialization we need is
\begin{equation}\label{eq:letterpoly}
 (x-1)^{r-1}P_\lambda(x)
       =\sum_{i=1}^r(-1)^{i+1} S_{\mu^{(i)}}(r-1)x^{k_i}.
\end{equation}

The bialternant formula~\cite[Chapter~7]{StanleyEC2} expresses the
generating polynomial of semistandard tableaux of shape $\lambda$ as
\[
 s_\lambda(x_1,\ldots,x_r)=
 \frac{\det(x_i^{k_j})_{i,j=1}^r}{\prod_{i<j}(x_i-x_j)}.
\]
To see how the exponents enter, set $x_r=t$. In increasing order
$j=1,\ldots,r-1$, subtract $t^{k_j-k_{j+1}}$ times column $j+1$
from column $j$. Expand along the last row and cancel $x_i-t$
in each remaining row. The new entries are
\[
     \frac{x_i^{k_j}-t^{k_j-k_{j+1}}x_i^{k_{j+1}}}{x_i-t}
         =\sum_{b=k_{j+1}}^{k_j-1} x_i^b\,t^{k_j-1-b}.
\]
By multilinearity, each term selects exponents
$b_j=\alpha_j+r-1-j$ with $\lambda_j\ge\alpha_j\ge\lambda_{j+1}$.
Including $t^{k_r}$, the power of $t$ is $|\lambda|-|\alpha|$.
This gives the recursion obtained by deleting the boxes labeled $r$.
The one-variable case starts the induction, and the resulting
polynomial identity remains valid at coincident variables.

Since $s_\lambda$ is symmetric, $P_\lambda(x)=s_\lambda(x,1,\ldots,1)$.
Expand the numerator along the first row before specializing the
remaining variables to one. Canceling their Vandermonde gives
$S_{\mu^{(i)}}(r-1)$ for the minor omitting column $i$, since its
earlier exponents correspond to adding one box to each of the
preceding rows. The cofactor sign is $(-1)^{i+1}$ and the remaining
denominator is $(x-1)^{r-1}$. This proves~\eqref{eq:letterpoly}.

\begin{proof}[Proof of Theorem~\ref{thm:colrec}]
For $\lambda\in\mathcal L_Q$ replace the columns of $H$ first by
successive differences $H_{\lambda j}-H_{\lambda,j+1}$ with
$H_{\lambda,Q+1}=0$. This gives $c_{\lambda,j}$, $1\le j\le Q$.
Next form the matrix
\[
 B_{\lambda t}=[x^{r-1+t}](x-1)^{r-1}P_\lambda(x)
       =\sum_{i=0}^{r-1}(-1)^i\binom{r-1}{i}c_{\lambda,t+i},
                      \qquad 1\le t\le Q,
\]
where $c_{\lambda,a}=0$ for $a>Q$. Both changes are triangular
with diagonal one. In particular the unknown constant coefficient
of $P_\lambda$ is never needed.

For these shapes $\lambda_3\le1$, so terms $i\ge3$ in
\eqref{eq:letterpoly} have exponent at most $r-2$. Temporarily
include the index $t=0$ on the alternant side only.
For $\lambda=(Q)$ the only term is at $Q$, with coefficient one.
For every other row the two indices and their weights are
\[
  \begin{array}{c|cc}
    t&\lambda_1&\lambda_2-1\\ \hline
    B_{\lambda t}& S_{\mu^{(1)}}(r-1)&-S_{\mu^{(2)}}(r-1).
  \end{array}
\]
Both weights are nonzero. Regard the indices as endpoints of an
edge on $0,\ldots,Q-1$. The two-part shapes give all distinct
pairs with sum $Q-1$, and the three-part shapes give all distinct
pairs with sum $Q-2$. These edges form the single path
\[
           Q-1,\ 0,\ Q-2,\ 1,\ Q-3,\ 2,\ \ldots
\]
truncated after $Q$ terms. Starting at position zero, the terms at
positions $2a$ and $2a+1$ are $Q-1-a$ and $a$, respectively.
They exhaust the upper and lower halves of the vertex set without
repetition. Consecutive sums alternate between $Q-1$ and $Q-2$,
so the path uses all $Q-1$ edges. For $Q=1$ only the row $(1)$
is needed.

The actual matrix omits column $0$. If $By=0$, set $y_0=0$.
The row $(Q)$ gives $y_Q=0$. Each edge has two nonzero weights,
so a zero at one endpoint forces a zero at the other. Following
the path in both directions from $0$ gives $y=0$. Thus $B$ and
$H$ are invertible. By~\eqref{eq:coltail}, $H^{-1}$ recovers the
hyperplane counts. Since the affine hull of $\mathcal P_{r,n}$
has dimension $Q$, a map to fewer than $Q$ scalars has a nonzero
kernel on its direction space. A short segment in that direction
through a relative interior point has constant image.
\end{proof}

The proof gives the determinant as well. Root the path at $0$.
For an edge corresponding to $\lambda$, let $i(\lambda)$ be
$1$ or $2$ according as its endpoint farther from the root is
$\lambda_1$ or $\lambda_2-1$. Successive expansion along leaves
gives
\begin{equation}\label{eq:coldet}
        |\det H|=\prod_{\lambda\ne(Q)}
                    S_{\mu^{(i(\lambda))}}(r-1).
\end{equation}
In particular, inversion is rational and need not be integral.

\begin{figure}[htbp]
\centering
\begin{tikzpicture}[x=2.35cm,y=1cm,
   vertex/.style={circle,draw=Ink,fill=white,minimum size=6.7mm,
   inner sep=1pt,thick},every node/.style={font=\small}]
  \draw[thick,Ink] (0,0)--(1,0)--(2,0)--(3,0);
  \node[vertex] at (0,0) {$3$};
  \node[vertex,draw=Teal,fill=Teal!12] at (1,0) {$0$};
  \node[vertex] at (2,0) {$2$};
  \node[vertex] at (3,0) {$1$};
  \node[vertex] at (4.27,0) {$4$};
  \node[above=4pt] at (.5,0) {$(3,1)$};
  \node[above=4pt] at (1.5,0) {$(2,1,1)$};
  \node[above=4pt] at (2.5,0) {$(2,2)$};
  \node[above=12pt] at (4.27,0) {$(4)$};
  \node[below=13pt,text=Teal] at (1,0) {deleted column};
  \node[below=13pt] at (4.27,0) {single entry};
\end{tikzpicture}
\caption{The four transformed rows for $Q=4$. The index at a node
is the exponent minus $r-1$. After deleting column zero, the
rows $(3,1)$ and $(2,1,1)$ determine the entries at $3$ and $2$,
respectively. The row $(2,2)$ then determines the entry at $1$.}
\label{fig:colpath}
\end{figure}
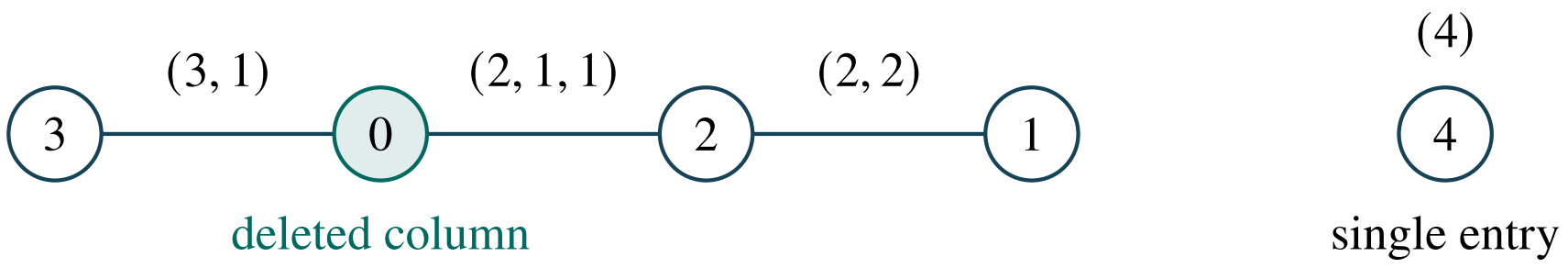

\begin{example}\label{ex:recovery35}
For $r=3$ and $q=5$ the matrix in~\eqref{eq:coltail}, with rows
$(4),(3,1),(2,2),(2,1,1)$ and columns in \emph{increasing}
hyperplane size $3,4,5,6$, is
\[
                 \begin{pmatrix}
                   1&3&6&10\\
                   0&2&6&12\\
                   0&0&3&5\\
                   0&0&1&3
                 \end{pmatrix}.
\]
The determinant has absolute value eight. Take an arrangement
of points of rank three with a five-point line and a four-point
line meeting in a single point and no other large lines. The two
line sizes define an elementary split matroid by~\eqref{eq:cycleaxiom}.
The four differences $D_\lambda$ are $(9,8,3,1)$. The last two entries
recover the counts of five- and six-point lines as $1,0$.
The two remaining equations then give one four-point line and
no three-point line. The coefficients for shapes with a full
first row have rank at most two in this example.
\end{example}

We record a consequence for uniform neighbors. For $r\ge3$
and $q\ge2$ let $v_j$ be the column of $H$ indexed by a
hyperplane of size $n-1-j$. In the selected
Schubert coordinates the image of the coloopless paving face
has exactly $q-1$ edges at the uniform point. In the coordinates $D_\lambda$
their other endpoints are
\begin{equation}\label{eq:colneighbors}
   D_{r-1}(n,n-1-j)\,v_j,\qquad 1\le j\le q-1,
\end{equation}
where $D_{r-1}(n,s)$ is the largest number of $s$-sets with
no repeated $(r-1)$-subset. Indeed all hyperplane counts are
nonnegative, and the unit vectors occur. Thus the tangent cone
at the origin is the nonnegative orthant. On the $j$th axis
the largest possible count is the packing number above, by
the cyclic flat axioms~\eqref{eq:cycleaxiom} (see also
Corollary~\ref{cor:packing}). Applying $H$ proves~\eqref{eq:colneighbors}
within the image of this face.

\begin{theorem}[Cyclic flats of rank one or corank one]\label{thm:boundary}
Suppose $r\ge3$ and $q\ge2$. Put
\[
 T_*=\{(s,b)\in\mathcal D:s=1\ \text{or}\ s=r-1\}.
\]
On $\mathcal E_{T_*}$ the $q-1$ coefficients in
Theorem~\ref{thm:colrec}, together with the coefficient for the
shape $(q,2,1^{r-3})$, have exactly the kernel
\eqref{eq:balancedkernel}. In particular their affine rank is $q$.
For $r=3$ this covers the entire coloopless, loopless elementary
split face.
\end{theorem}
\begin{proof}
Let $u$ be the vector of the $q$ selected coefficients on $U$.
For $1\le j\le Q$ let $v_j$ be $u$ minus the coefficient vector
of the matroid with a single nonempty proper cyclic flat, a
hyperplane of size $n-1-j$. The corresponding difference for
the complementary type is $u-v_j$, since the two matroids
form a split of $U$ and all selected coefficients are additive.
By Theorem~\ref{thm:colrec} the $v_j$ are independent.
It remains to show that $u$ is outside their span.

On the first $Q$ coordinates the unique expression for $u$ is
$\frac rQ\sum_{j=1}^Q v_j$. Indeed for each selected $\lambda$,
\[
 \sum_{j=1}^Q H_{\lambda j}
       =\sum_a a c_{\lambda,a}
       =\frac Qr P_\lambda(1).
\]
The last step uses the symmetry of the tableau generating
polynomial established by the alternant calculation. The total
number of letters is $Q$ and each symbol has the same total
multiplicity over all tableaux. Also $P_\lambda(1)$ is the
uniform coefficient.

For the extra shape, the ratio of the last entry of $v_j$ to the
last entry of $u$ is strictly less than the corresponding ratio
for the hook by Theorem~\ref{thm:fullrow26}. Each of these
single-hyperplane matroids is connected. Indeed its base polytope
is cut out by just one additional inequality, strict at some point
of the open box by taking the total on the hyperplane slightly
below $r-1$. The extra shape is a non-hook and the hook occurs
among the first $Q$ coordinates at $\lambda=(Q)$.
The weighted sum $\frac rQ\sum_j v_j$ therefore falls strictly
short of $u$ in the last coordinate. Hence $u$ lies outside the
span of the $v_j$.

The $2Q$ vectors $v_j,u-v_j$ therefore span a space of dimension
$Q+1=q$.
The common kernel of all additive valuations is contained in
the kernel of these coefficients. By Theorem~\ref{thm:splitker}
the former has dimension $Q-1$, since there are $Q$ opposite
pairs. The latter has dimension $2Q-(Q+1)=Q-1$, proving equality.
\end{proof}

\subsection{Rank two and convex combinations}\label{sec:ranktwochow}

In rank two, large hyperplanes in a coloopless matroid have
sizes $2,\ldots,n-2$. Opposite types correspond to sizes $h,n-h$.
Every partition of $n-1$ in the $2$ by $q$ rectangle has two rows.
Write $\lambda=(Q-b,b)$, $0\le b\le\lfloor Q/2\rfloor$.
Directly from the two-symbol tableaux,
\[
                   P_\lambda(x)= x^b+x^{b+1}+\cdots+x^{Q-b}.
\]
Each column of height two is forced, and the remaining row can
contain any allowable number of twos. Successive differences of
these polynomials isolate the pairs of monomials at $b,Q-b$
(with just one term at the center). Their coefficient vectors stay
independent after dropping the constant term since $Q\ge1$ and
they are symmetric under reversal. Taking tails is invertible on
the positive exponents. Thus~\eqref{eq:coltail} has rank
$1+\lfloor Q/2\rfloor$, the largest possible by
Theorem~\ref{thm:splitker} for $Q$ sizes in opposite pairs.

For an individual connected rank-two matroid, write $a_h$ for the
number of classes of size $h$. Equality of the coefficient vectors
fixes all differences $a_h-a_{n-h}$ and the sum of the $a_h$
over $2\le h\le n-2$. Classes of complementary sizes cannot
both occur for $h\ne n-h$, since they would exhaust the labels
and disconnect the matroid. Thus the differences determine those
counts separately, the sum determines the middle count if needed,
and the remaining labels are singletons. This recovers the
rank-two pointwise injectivity result of Elizondo, Fink and
Garay L\'opez~\cite[Theorem~5.6 and Corollary~5.9]{EFG25}
in the connected case. On the convex hull a kernel already
appears at $n=6$, for instance at the two disconnected types
$(2,4)$ and $(3,3)$, whose ambient-dimensional coefficients all
vanish.

\subsection{The rank of the Schubert map on the entire polytope}\label{sec:schurrank}

We now determine the rank of the Schubert map on the full
polytope and compare it with the dimension of the space of
additive invariants. Put $N=n-1$ and denote by
$\mathcal Y_{r,q}$ the partitions of $N$ in the $r$ by $q$
rectangle. Write
$\mathbf d(M)=(d_{\eta^c}(M))_{\eta\in\mathcal Y_{r,q}}$.

\begin{theorem}\label{thm:schurrank}
The vectors $\mathbf d(M)$ on nested matroids without loops or
coloops span $\Z^{\mathcal Y_{r,q}}$ over $\Z$.
For $r,q\ge2$, the Schubert image of the face without loops or
coloops has affine dimension $|\mathcal Y_{r,q}|$.
\end{theorem}

The integral assertion requires control of the index of the
lattice spanned by the coefficient vectors. We establish it
using the ribbon coefficients of~\cite[Theorem~4.11]{HSVV}.
Consider the free associative algebra over $\Z$ on $H_i$, $i\ge1$,
of weight $i$. For a composition $\alpha$ of $N$ let $H_\alpha$
be the corresponding product and let $B(\alpha)\subseteq[N-1]$
be its proper partial sums. Define
\[
 R_\alpha=\sum_{B(\gamma)\subseteq B(\alpha)}
           (-1)^{\ell(\alpha)-\ell(\gamma)} H_\gamma .
\]
These words form an integral basis by inversion on subsets of
$[N-1]$, since positive compositions and their partial-sum
sets correspond bijectively.
Let $\pi$ be the linear map from weight $N$ into the free
abelian group on all shapes of size $N$ which sends $H_\alpha$
to the vector of semistandard tableau counts with content
$\alpha$. Here content specifies the multiplicities of the
letters $1,\ldots,\ell(\alpha)$.

The alternant proof of~\eqref{eq:letterpoly} gives symmetry in the
letters, so the image of $H_\alpha$ depends only on the decreasing
rearrangement of $\alpha$. For partition contents, the count
matrix is unitriangular in dominance order. Indeed entries at
most $i$ lie in the first $i$ rows, which gives dominance, and
equality at all prefixes forces row $i$ to be filled by $i$.
Consequently the kernel of $\pi$ is generated over $\Z$ by
differences permuting the parts.

Standardizing equal entries from left to right gives a standard
tableau with descent set contained in $B(\alpha)$. Conversely,
the absence of descents inside each prescribed block implies
that its entries occupy strictly increasing columns, so they
can be made equal. Inclusion--exclusion gives
\begin{equation}\label{eq:ribbondes}
       \pi(R_\alpha)_\eta
          =|\{T\in\operatorname{SYT}(\eta):
                              \operatorname{Des}T=B(\alpha)\}|.
\end{equation}

\begin{lemma}\label{lem:ribbonspan}
The images of the $R_\alpha$ of length exactly $r$ span the
coordinate sublattice on $\mathcal Y_{r,N+1-r}$.
\end{lemma}
\begin{proof}
Call the span of the basis elements $R_\alpha$ of length $j$
the $j$th layer. Products of two such words obey
\[
 R_\alpha R_\gamma=
 R_{\alpha\cdot\gamma}+R_{\alpha\odot\gamma},
\]
where the first composition concatenates and the second merges
the last part of $\alpha$ with the first part of $\gamma$.
For the corresponding classical ribbon identity see
Billera, Thomas and van Willigenburg~\cite[Eq.~(2.2)]{BTW}.
Expanding the two sums verifies the identity, since the terms
that delete the middle bar cancel. Thus the commutator of two
words lies in two consecutive layers.

We claim that $\ker\pi$ is generated by elements supported on
at most two consecutive layers. It suffices to interchange two
adjacent parts. With $U,W$ arbitrary words and
$C=H_iH_j-H_jH_i=R_{(i,j)}-R_{(j,i)}$, write
\[
                UCW=[U,CW]+CWU .
\]
Commutators here mean the ordinary difference of the two
products in the free algebra. Expand the two arguments of the
commutator separately in the $R$-basis. Each resulting commutator
is in the kernel and uses at most two consecutive layers.
Expanding $WU$ in the same basis, each $CR_\gamma$ is in the
kernel and lies in layers $\ell(\gamma)+1,\ell(\gamma)+2$.
If $WU$ is empty the term is just $C$ in layer two. This proves
the claim, with the first commutator zero when $U$ is the empty word.

The image of the layers up to $r$ is the coordinate sublattice
on shapes with at most $r$ rows. Indeed the corresponding
$H$-words span the same filtered group, and the unitriangular
matrix for contents of length at most $r$ restricts to these
shapes. By tableau transposition in~\eqref{eq:ribbondes},
the image of the layers from $r$ up is the coordinate sublattice
on shapes with at most $N+1-r$ columns. Transposition complements
the descent set.

Take an element in the intersection of the two image lattices,
and choose preimages $u$ in layers at most $r$ and $v$ in layers
at least $r$. The difference $u-v$ is in the kernel. By the
claim write $u-v=k_-+k_+$, with each summand in the kernel and
supported respectively on layers at most $r$ and at least $r$.
This assignment is possible because no consecutive pair of
layers straddles $r$ strictly. Then $u-k_-=v+k_+$ lies entirely
in layer $r$. The intersection consists exactly of the asserted
coordinate sublattice.
\end{proof}

\begin{proof}[Proof of Theorem~\ref{thm:schurrank}]
An $(r-1)$-element set $D=\{d_1<\cdots<d_{r-1}\}\subseteq[N-1]$
defines a nested matroid by the constraints
\[
                x(\{1,\ldots,d_i\})\le i .
\]
The integers $d_i-i$ are nondecreasing between $0$ and $q-1$.
Discard the zero values and keep only the first occurrence of
each positive value. A repeated value is redundant by the
coordinate upper bounds. The remaining rank--nullity pairs form
an admissible chain with strict end increments. The nested
tableau rule counts the tableaux with descent set
$D'=\{d'_1<\cdots<d'_{r-1}\}$ such that $d'_i\ge d_i$ for every
$i$. Indeed, the number of descents before $d_i$ must be
less than $i$, and the redundant constraints also follow from
strict increase of the $d'_i$.

For each $D$ the resulting vector is the sum of the exact
descent vectors in~\eqref{eq:ribbondes} over $D'\ge D$. In a
linear extension of this order the summation matrix is unitriangular.
Its integral inverse recovers every exact vector, so
Lemma~\ref{lem:ribbonspan} gives the span assertion.
For $r,q\ge2$, $U_{1,2}\oplus U_{r-1,n-2}$ has neither loops
nor coloops and gives the zero Schubert vector. Thus the affine
span of this image contains zero and equals its linear span.
\end{proof}

\begin{corollary}\label{cor:rankthreecompare}
For $r=3$ and $q\ge2$, the space of invariant additive valuations
and the span of the Schubert coefficients on matroids without
loops or coloops have dimensions, respectively,
\[
 q+\frac{\binom{q-1}{2}-\ind\{3\mid q\}}{3},
 \qquad
 \left\lfloor\frac{(q+5)^2+3}{12}\right\rfloor-2 .
\]
They agree for $q=2,3,4$. The first is strictly larger for every
$q\ge5$. At $q=5$ the two ranks are seven and six.
\end{corollary}
\begin{proof}
Write $X_i=V_{(1,i)}$ and $Y_i=V_{(2,i)}$.
By Corollary~\ref{cor:volgen} the products in the generators
are independent. The single volume and the $q-1$ brackets
$[X_i,Y_{q-i}]$, $1\le i<q$, account for the first $q$ dimensions.
The remaining brackets have three letters $X_i,X_j,X_k$ with
$i+j+k=q$. For three distinct indices there are two independent
brackets by expansion in the six words, and the Jacobi identity
expresses the third. For two equal indices the one nonzero
bracket up to sign spans, and for three equal indices all
brackets vanish. Each nonconstant multiset therefore contributes
one third of the number of its orderings. This gives the first
formula, in agreement with the free Lie algebra description
of~\cite{DF}.

For the second count, partitions of $q+2$ into at most three
parts number $\sum_{k=0}^{\lfloor(q+2)/3\rfloor}
 (1+\lfloor(q+2-3k)/2\rfloor)$, by subtracting the third part
from all three. Summing separately for the six residues of
$q+2$ modulo six gives $\lfloor((q+5)^2+3)/12\rfloor$.
Remove $(q+2)$ and $(q+1,1)$ and apply Theorem~\ref{thm:schurrank}.
For $q\ge5$ the difference is at least $(q^2-4q-4)/12>0$.
Substitution covers the three smaller cases.
\end{proof}

For rank three on eight elements, the Schubert vector determines
every additive invariant on the elementary split face without loops
or coloops. On the full face without loops or coloops, the Schubert
coefficients span a subspace of codimension one in the additive
invariants. The following example gives two distinct points in one
fiber of the Schubert map.

\begin{example}
\label{ex:witness}
In the first exceptional case $r=3,q=5$, write $A,\ldots,E'$
for the following nested points. The column headings are the
shapes $\eta$ written without commas, and the entries are
$d_{\eta^c}$. In the list column $ij$ denotes type $(i,j)$.
\[
\begin{array}{c|c|rrrrrr|r}
 &\text{list}&322&331&421&43&511&52&\Psi\\ \hline
 A&14       &0&0&0&0&1&0&0\\
 B&12       &1&3&6&2&6&3&0\\
 C&12,23    &1&2&5&2&5&3&0\\
 D&11,22    &3&5&11&6&9&6&1\\
 E'&13,24   &0&0&1&0&2&1&1
\end{array}
\]
Here $\Psi=[X_1,[X_1,X_3]]$. Since $X_j$ is one on the unique
rank-one type without loops or coloops, the last column is
\[
        \Psi=z_{(11,22)}-2z_{(11,24)}+z_{(13,24)}
\]
in this shorthand. The two convex combinations
\[
            \frac{A+4C}{5},\qquad
            \frac{B+D+3E'}{5}
\]
have common Schubert vector $(4,8,20,8,21,12)/5$, but their
$\Psi$ values are $0$ and $4/5$.

Here are explicit counts for checking all the entries. Sum over
$a,b,c>0$ with $a+b+c=7$, using the two descents $a,a+b$.
The restrictions in the five rows are respectively
\[
 a\ge5,\quad a\ge3,\quad
 (a\ge3,\ a+b\ge5),\quad (a\ge2,\ a+b\ge4),\quad
 (a\ge4,\ a+b\ge6).
\]
Pad $\eta$ to three rows and write $K_{\eta,\alpha}$ for the
number of semistandard tableaux of shape $\eta$ and content $\alpha$.
The contribution of a triple is
\[
 K_{\eta,(a,b,c)}-K_{\eta,(a+b,c)}-K_{\eta,(a,b+c)}
\]
by~\eqref{eq:ribbondes}, since no shape in the table is a single
row. The two-letter count $K_{\eta,(u,v)}$ is one if
$\eta_3=0$ and $\eta_2\le\min(u,v)$ and zero otherwise.
The three-letter count is the number of integers $k$ in
\[
 \max(\eta_2,a,b,a+b-\eta_2)\ \le k\le\
             \min(\eta_1,a+b-\eta_3).
\]
Indeed deleting the threes leaves the interlacing shape
$(k,a+b-k)$ with a unique two-letter filling.
For example the first row forces $(a,b,c)=(5,1,1)$ and hence
the hook. For row $E'$ the pairs of descents are $(4,6)$ and $(5,6)$.
For shape $(4,2,1)$ only the first contributes, giving the entry one.
\end{example}

\section{Tutte coefficients and additive valuations}\label{sec:cost26}

\subsection{The contribution of a cyclic flat}\label{sec:mixedcost}
We now compute each summand in~\eqref{eq:betasum}.
The convolution of Kook, Reiner and Stanton~\cite{KRS25}
separates the mixed Tutte coefficients by cyclic flat.
It is related to the basis decomposition of Etienne and
Las Vergnas~\cite{ELV25}. The same products of coefficients,
with binomial weights, give the beta invariant of a single cell.

Write $t_{ij}=[x^iy^j]T_M(x,y)$ and
$m(M)=\sum_{i,j\ge1}t_{ij}$. Thus
\[
 m(M)=|\cB(M)|-T_M(1,0)-T_M(0,1)
\]
since $T_M(0,0)=0$ on a nonempty ground set. For a proper nonempty
cyclic flat $F$ put $A_F=M|F$, $B_F=M/F$ and
\[
 u_{F,j}=[y^j]T_{A_F}(0,y),\qquad
 v_{F,i}=[x^i]T_{B_F}(x,0).
\]
Since $F$ is cyclic, $A_F$ is coloopless. Since $F$ is flat,
$B_F$ is loopless.

\begin{lemma}\label{lem:cellweight}
For $M$ without loops or coloops and $F\in\mathcal Z^\circ(M)$,
the cell $N_F$ of Lemma~\ref{lem:outside} satisfies the first
identity below. The second holds for every matroid $M$.
\begin{align}
 \beta(N_F)&=\sum_{i,j\ge1}\binom{i+j-2}{i-1}v_{F,i}u_{F,j},
      \label{eq:cellweight}\\
 t_{ij}&=\sum_{F'\in\mathcal Z^\circ(M)}v_{F',i}u_{F',j}
                                  \qquad (i,j\ge1).\label{eq:mixedcost}
\end{align}
An empty sum in~\eqref{eq:mixedcost} is zero.
\end{lemma}
\begin{proof}
For the second identity expand
\[
       T_M(x,y)=\sum_{F\subseteq E}T_{M|F}(0,y)\,T_{M/F}(x,0).
\]
Indeed, fix $S\subseteq F\subseteq X$ in the two subset expansions,
using $S$ in the restriction and $X\setminus F$ in the contraction.
The powers of $x-1$ and $y-1$ are $r-\rho(X)$ and $|S|-\rho(S)$.
The sign is $(-1)^{|X\setminus F|+\rho(X)-\rho(S)}$. Summation
over $F$ leaves only $S=X$, with positive sign. A coloop in the
restriction or a loop in the contraction kills the product.
Thus only cyclic flats contribute, and the two end flats have no
mixed terms.

To identify the individual cell, write $A=A_F$, $B=B_F$, $s=\rho(F)$
and $a=r-s$.
By~\eqref{eq:outsidebases} the matroid $N_F$ is the free product
of $B$ followed by $A$ in the convention of Crapo and Schmitt~\cite{Free25}.
For $S\subseteq F$ and $Y\subseteq E\setminus F$ put
$k=|S|-\rho_A(S)$ and $l=a-\rho_B(Y)$. Then
\begin{equation}\label{eq:freeproductrank}
 \rho_{N_F}(S\cup Y)=|S|+\rho_B(Y)-(k-l)_+ ,
 \qquad t_+=\max(t,0).
\end{equation}
Indeed an independent choice in the second block of~\eqref{eq:outsidebases}
uses at most $\rho_B(Y)$ elements of $Y$. To span $A$ one must
reserve at least $s-\rho_A(S)$ places outside $S\cup Y$. Hence the rank is at
most the smaller of $|S|+\rho_B(Y)$ and $\rho_A(S)+a$.
Their difference is $k-l$. To attain the minimum, extend bases
of $S$ and $Y$ to bases of $A$ and $B$, respectively. The union
contains $\rho_A(S)+\rho_B(Y)$ elements of $S\cup Y$. Exchange
$\min(k,l)$ of the $l$ added elements outside $Y$ in the second
extension for unused elements of $S$. The resulting set still
spans $A$ on $F$ and is independent in $B$ off $F$, so it is a
basis of $N_F$ attaining the bound.

Only the last term of~\eqref{eq:freeproductrank} survives the
alternating rank sum, since both blocks are nonempty. The signed
generating functions for $k$ and $l$ are
\[
 \sum_S(-1)^{s+|S|}z^k=T_A(0,1-z),\qquad
 \sum_Y(-1)^{a+|Y|}w^l=T_B(1-w,0).
\]
Expand in powers of $1-z$ and $1-w$. The factor multiplying
$u_{F,j}v_{F,i}$ in the alternating sum is
\[
 -\sum_{k,l\ge0}(-1)^{k+l}\binom jk\binom il(k-l)_+
   =\sum_{t\ge0}\binom{j-1}t\binom{i-1}t
   =\binom{i+j-2}{i-1}.
\]
For the first equality write $(k-l)_+=\sum_{t\ge0}\ind\{l\le t<k\}$
and use the alternating partial binomial sums in the two variables.
The last equality is Vandermonde's identity.
\end{proof}

\begin{theorem}[Equality in the mixed coefficient bounds]\label{thm:mixedcost}
For a connected matroid on at least two elements,
\begin{equation}\label{eq:twocost}
 |\mathcal Z(M)|-2\ \le\ m(M)\
 \le\ C_{r,n}-\beta(M)
 =\sum_{i,j\ge1}\binom{i+j-2}{i-1}t_{ij}.
\end{equation}
Equality on the left holds exactly for sparse paving matroids.
Equality on the right holds exactly when each nonempty proper
cyclic flat is a circuit or a hyperplane. Equivalently, $M$ is
$(2,2)$-uniform in the sense of Drummond~\cite{Drum25}.
\end{theorem}
\begin{proof}
First suppose $r,q\ge2$. Lemma~\ref{lem:cellweight} and
\eqref{eq:betasum} give the identity, since
$\beta(U_{r,n})=C_{r,n}$ by deletion and contraction.
There is also a direct proof for all $1\le r<n$ without any
connectivity hypothesis. Substituting $x=1/t$ and $y=1/(1-t)$
in the subset expansion gives
\[
 T_M(1/t,1/(1-t))=t^{-r}(1-t)^{-(n-r)}.
\]
On the right the coefficient of $t^{-1}$ is $C_{r,n}$.
On the left the unmixed terms contribute only $t_{10}=\beta(M)$,
as follows by expanding $[x]T_M(x,0)$. For $i,j\ge1$ the coefficient
of $t^{-1}$ in $t^{-i}(1-t)^{-j}$ is $\binom{i+j-2}{i-1}$.

Tutte coefficients are nonnegative by deletion and contraction,
with factors $x$ for a coloop and $y$ for a loop. The binomial
weight is greater than one exactly for $i,j\ge2$. For each $F$
the two polynomials in~\eqref{eq:mixedcost} are monic of degrees
$r-\rho(F)$ and $|F|-\rho(F)$, respectively. The leading terms
come only from the empty set in the loopless contraction and the
whole set in the coloopless restriction. Hence the upper equality
fails precisely when some cyclic flat has both corank and nullity
at least two. A cyclic set of nullity one is a circuit.
Equivalently, such a failure gives a minor $U_{2,2}\oplus U_{0,2}$.
To obtain it, contract a basis of the flat and retain two resulting loops and
two independent elements. Conversely, if the minor arises after
contracting $C$, its two loops lie in $\cl_M C$ and its two
independent elements give corank at least two there. Removing
the coloops of this flat preserves its nullity and leaves a cyclic
flat of at least the same corank. Removing a coloop of a flat
preserves flatness by the closure test.

For the lower equality consider the sum
\[
             m(M)=\sum_{F\in\mathcal Z^\circ(M)}
                        T_{A_F}(0,1)T_{B_F}(1,0).
\]
Its terms are positive integers by monicity and nonnegativity.
For a loopless matroid $K$, $T_K(1,0)=1$ exactly when $K$ is a
direct sum of rank-one parallel classes. Indeed, deleting one
element from a nonsingleton parallel class preserves the value,
since the contraction contains a loop. If the simplification
contains a circuit of size $s\ge3$, the restriction to that
circuit has value $s-1$. Deleting other elements cannot increase the
value by the
same recurrence. If there is no circuit the value is one.
By duality the first factor is one exactly for a direct sum of circuits.

Suppose every summand is one and choose an inclusion-minimal
nonempty proper cyclic flat $C$, if one exists. The restriction to
$C$ is a direct sum of circuits. Each circuit component is itself a
cyclic flat, so minimality forces $C$ to be a single circuit.

The condition $T_{M/C}(1,0)=1$ implies that $M/C$ is a direct sum
of rank-one parallel classes $X_1,\ldots,X_a$. If $a>1$, each
class has at least two elements because $M/C$ has no coloops.
Then $C\cup X_i$ is a proper flat for every $i$. Removing a label
of $C$ preserves rank by cyclicity, and removing a label of $X_i$
preserves rank because another member remains. Thus $C\cup X_i$
is cyclic. Its restriction is a direct sum of circuits with $C$
as one component. It follows that
$\rho_M(X_i)=\rho_M(C\cup X_i)-\rho_M(C)=1$.

Now $\rho_M(E\setminus C)\le a=r-\rho_M(C)$ contradicts
connectedness. Hence $a=1$ and $C$ is a circuit-hyperplane.
Every nonempty proper cyclic flat contains a minimal one, and
a hyperplane is maximal among proper flats. Thus all nonempty
proper cyclic flats are circuit-hyperplanes. Conversely, each such
flat contributes one, since the two minors are a circuit and a
rank-one parallel class. Proposition~\ref{prop:sumdef} gives the
claim for $r,q\ge2$. In rank or corank one the connected uniform
matroid has no nonempty proper cyclic flats and is sparse paving.
\end{proof}

\begin{example}
For $T_{3,6}$ the only nonempty proper cyclic flat is its parallel
class of size three. The two polynomials are $y+y^2$ and $x+x^2$.
Thus the three quantities in~\eqref{eq:twocost} are $1,4,5$.
On a connected sparse paving matroid each such flat
contributes the single monomial $xy$ and reduces the beta invariant by one.
By Theorem~\ref{thm:schubert} this is exactly the case detected
by agreement of the non-hook coefficients with the uniform matroid.
\end{example}

\begin{corollary}\label{cor:betaface}
For $2\le r\le n-2$ and every matroid of rank $r$ on $n$ labels,
\begin{equation}\label{eq:globalzbeta}
             |\mathcal Z(M)|+\beta(M)\le 2+C_{r,n}.
\end{equation}
Equality holds precisely for sparse paving matroids and the additional
isomorphism type $U_{1,2}^{\oplus3}$ at $(r,n)=(3,6)$.
The equality face in the averaged polytope is a segment, except at
$(3,6)$ where it is a triangle. In particular the uniform point
and the profile of $U_{1,2}^{\oplus3}$ are adjacent.
\end{corollary}
\begin{proof}
Neither the convolution~\eqref{eq:mixedcost} nor the coefficient
extraction at $t^{-1}$ requires connectedness. For each nonempty
proper cyclic flat the restriction is coloopless and the contraction
is loopless, so the monic leading terms contribute at least one. Thus
\[
 |\mathcal Z(M)|-2\le|\mathcal Z^\circ(M)|\le m(M)
 \le C_{r,n}-\beta(M).
\]
Equality forces both end flats to be cyclic, hence no loops or
coloops. The connected case is Theorem~\ref{thm:mixedcost}.
For a disconnected matroid attaining equality, take any connected
component $D$. Both $D$ and its complement are nonempty proper
cyclic flats. Applying the equality criterion in the proof of
Theorem~\ref{thm:mixedcost} at $D$ shows that $M|D$ is a circuit.
At the complement it shows that $M|D$ is a parallel class.
Thus every component is $U_{1,2}$. For $k$ such components the
Tutte polynomial is $(x+y)^k$. Each nonempty proper union of
components contributes one to $m(M)$, and the upper weight is
one throughout exactly for $k\le3$. Two pairs give a sparse paving
matroid and three pairs give the exception. Conversely a sparse
paving matroid in these ranks has both end flats and each intermediate
flat contributes just $xy$, whether or not the matroid is connected.

For the face assertion, the proper nonempty cyclic flats are
counted by the lists of length one in Theorem~\ref{thm:cycinc}.
The empty set is flat exactly in the absence of loops and $E$
is cyclic exactly in the absence of coloops. Each condition is
a linear test by inclusion--exclusion on the singleton loop
and coloop events, or by the two end tests in the same theorem.
Thus the total count is an invariant valuation on the full polytope.

In a sparse paving matroid all rank levels below $r-1$ have the
uniform flat sizes. Each circuit-hyperplane replaces its $r$ subsets
of size $r-1$ at that level. No two replacements overlap.
Consequently every type count is affine in the number of
circuit-hyperplanes. Both zero and one are possible, by taking the
uniform matroid and by removing one basis. The resulting profiles
therefore span a segment. At $(3,6)$ the additional profile lies
off the line since its first step has size two and that of every
sparse paving profile has size one. This proves the assertion.
\end{proof}

The inequality bounds the number of cyclic flats in terms of
$\beta(M)$. Sections~\ref{sec:cyclic} and~\ref{sec:fixed} maximize
their number with no
restriction on $\beta(M)$.

\subsection{Two formulas for additive valuations}\label{sec:positivecuts}
Return to the face without loops or coloops. For an invariant
additive valuation we can compute the difference $f(U)-f(M)$
either by chains or one flat at a time. The second formula has
nonnegative summands whenever $f$ is nonnegative.
For a type list $D$ write $D^\vee$ for the list obtained by reversing its order
and replacing
each $(s,b)$ by $(r-s,q-b)$. This operation uses complements of
subsets in the original rank.

Recall the arrays $\mathcal I_t$ of Theorem~\ref{thm:cut26}.
For matroids $A,B$ of bidegrees $t$ and $(r,q)-t$, respectively,
a basis of the free product $B\square A$ meets the ground set
of $B$ in an independent set and that of $A$ in a spanning set.
We write $\langle L,\mathcal I\rangle$ for evaluation of a
bilinear form on a tensor.

\begin{theorem}\label{thm:positivecuts}
Let $M$ have neither loops nor coloops and let $f$ be an invariant
additive valuation of the same rank and size. Then
\begin{align}
 f(M)&=\sum_D(-1)^{|D|}z_D(M)f(N_{D^\vee}),
                              \label{eq:oppchain26}\\
 f(U_{r,n})-f(M)
     &=\sum_t \langle L^f_t,\mathcal I_t(M)\rangle,
                              \label{eq:opploss26}\\
 L^f_t\bigl(z(A),z(B)\bigr)&=f(B\square A).
                              \label{eq:oppfree26}
\end{align}
If $f$ is nonnegative on matroids, every individual flat contributes
a nonnegative term to~\eqref{eq:opploss26}.
\end{theorem}
\begin{proof}
\emph{The signed formula.}
Fix a chain $\Gamma$ of type $D$. The strict inequalities
in~\eqref{eq:strictchain} and their weak versions differ only
on equality walls. We justify discarding these walls within the valuation domain.

Order the ground set with all members of $\Gamma$ as prefixes.
The weak inequalities $x(F)\ge s_F$ are the nested upper bounds
$x(E\setminus F)\le r-s_F$ for the complementary chain of type
$D^\vee$. To impose strictness remove each equality wall by
inclusion--exclusion. Every nonempty intersection with one or
more walls is a proper face of the complementary nested polytope.
Indeed that polytope has a point strict at all the walls. Start
with a vector of constant coordinates on each block, with block
totals equal to the successive rank increments. Transfer a small
positive amount of mass from the last block to the first.
All coordinates can stay strictly between zero and one, since all
rank and nullity increments are positive. The case of no walls
is immediate. These faces are matroid polytopes by the prefix
description of exposed bases used in Proposition~\ref{prop:sumdef}.
Additivity therefore evaluates the strict product at $f(N_{D^\vee})$.
Apply~\eqref{eq:strictchain} to obtain~\eqref{eq:oppchain26}.

\emph{The formula by flats.}
The corank subdivision expresses $f(U_{r,n})-f(M)$ as a sum over
individual cyclic flats. Each complementary cell has precisely the bases
in~\eqref{eq:outsidebases}, giving~\eqref{eq:oppfree26} on actual
matroids. To check bilinearity directly, prescribe the ranks of a
chain of sets in $B\square A$. Formula~\eqref{eq:freeproductrank}
reads each of them from the two ranks of the corresponding portions
of the chain. Summing over the allowable rank lists expresses
the indicator of the prescribed ranks as a sum of products of
chain indicators, one in each factor. These functions span by
Lemma~\ref{lem:coords}, since prefix ranks along permutations recover every rank
word. For an invariant $f$ average
the two label sets separately. This gives a bilinear form on
the invariant spaces, unique because actual points span.
For the free-product expansion in the nested basis see also
Bonin~\cite[Theorem~3.1]{BoninFP}.
Applying $f$ to the subdivision now proves~\eqref{eq:opploss26}.
All assertions about signs follow by evaluation on actual matroids.
\end{proof}

If $f$ is nonnegative and $f(U_{r,n})>0$, division
by $f(U_{r,n})$ gives weights $f(M)/f(U_{r,n})$ and
$f(N_F)/f(U_{r,n})$ on the cells. These weights sum to one.

For $f=d_{\eta^c}$, the value $f(N_{D^\vee})$
in~\eqref{eq:oppchain26} equals $K_\eta(D)$.
This follows also by comparing the coefficients of $z_D$ in
\eqref{eq:cyclicdescent} and~\eqref{eq:oppchain26}.
Theorem~\ref{thm:LS26} gives the sign needed for individual
Schubert coefficients. For volume, the beta invariant and
$\mathfrak d$, the corresponding signs follow from Section~\ref{sec:volbeta}.

\begin{corollary}\label{cor:weightedloss26}
Let $M$ have neither loops nor coloops, with $r,q\ge3$. Let
$\mathcal B_0$ consist of its nonempty proper cyclic flats other
than
circuit-hyperplanes. For $F$ in this family set
$a_F=r-\rho(F)$, $b_F=|F|-\rho(F)$. Put
$c=\min\{\binom{n-3}{r-1},\binom{n-3}{r-2}\}$ and $U=U_{r,n}$.
Then
\[
 \sum_{\eta\ne h} f^\eta
       \bigl(d_{\eta^c}(U)-d_{\eta^c}(M)\bigr)
   \ \ge\ c\sum_{F\in\mathcal B_0}
                    \binom{a_F+b_F-2}{a_F-1},
\]
with the partition range of Lemma~\ref{lem:chow}.
\end{corollary}
\begin{proof}
The left side is $\mathfrak d(U)-\mathfrak d(M)$. Use
\eqref{eq:opploss26} with $f=\mathfrak d$.
For each $F\in\mathcal B_0$, Lemma~\ref{lem:outside} excludes
minimality and Theorem~\ref{thm:beta-full} gives
$\mathfrak d(N_F)\ge c\beta(N_F)$. The two leading terms in
\eqref{eq:cellweight} have coefficient one and degrees $a_F,b_F$.
Retaining just their product proves the claim.
\end{proof}

The weighted bound uses the sign of the volume excess on each
cell. The individual equalities in Corollary~\ref{cor:schurupper}
require the stronger information that each Schubert coefficient
is nonnegative.

\majorpart{Vertices and faces of the matroid polytopes}{sec:proof}{sec:compare}{%
In the labeled polytope,
two vertices determine a cube, whereas three can determine a face
containing any prescribed stable set polytope as a subface.
After averaging the labels, we use chains of cyclic flats to decide
which collections of nested points span simplex faces.}

\section{Labeled cubes and the sparse paving retraction}\label{sec:proof}

On the sets where two matroids have different ranks, how freely can
we choose between their rank functions? We show that there is one
independent choice per connected component of a graph on these sets.
The choices give all vertices of the smallest face containing the
two matroids, even in the nonnegative flag relaxation.

Fix $0<r<n$ and $E=[n]$. Write $\ptM_M=\ind_{P(M)}$ and
$q_M$ for its label average as in Section~\ref{sec:local}.
The full labeled polytope $\lab$ includes loops. Its unlabeled
image is $\unlab$. Let $\face_Q(a,b)$ denote the smallest
face of $Q$ containing $a$ and $b$.

Hampe~\cite[\S6.2]{Hampe} proposed studying the convex hull of
loopless matroids in complete flag coordinates and the circuits
among these columns. Ferroni and Fink~\cite{FF} studied the labeled
and unlabeled polytopes of all matroids through universal valuations.
We use complete flags to identify faces in both models.

Ferroni and Fink~\cite[\S7.3]{FF} ask which vertices are adjacent,
with special attention to the uniform point (Question~7.4 and
Problem~7.5 in the 27-page arXiv version). We answer both labeled
questions. The distinction between the two polytopes matters even
for two disjoint parallel pairs in rank two.

\smallskip
For rank-$r$ matroids $M,N$ on $E$, set
\[
 \cD(M,N)=\{X\subseteq E:\rho_M(X)\ne\rho_N(X)\}.
\]
On this set form a graph $\GF$ by joining distinct $X,Y$ if
\begin{equation}\label{eq:edges}
 X\subset Y,\quad Y\subset X,\qquad\text{or}\qquad
 |X\setminus Y|=|Y\setminus X|=1 .
\end{equation}
Write $c=c(M,N)$ for the number of components. Call the last kind
of edge an exchange edge. For components $C_1,\ldots,C_c$
and $J\subseteq[c]$, let $\rho_J$ agree with $\rho_N$ on $\bigcup_{j\in J}C_j$
and with $\rho_M$ elsewhere.

Let $\mathscr F^*(M)$ be the set of complete flags of flats of $M$,
starting with its loop set. Write $\vf_M^*$ for the indicator vector
of this set in the enlarged coordinates of Section~\ref{sec:local}. Set
\[
 \mathscr B^*_{r,E}=\aff\{\vf_M^*:M\text{ of rank }r\}
                         \cap\R_{\ge0}^{\{\text{enlarged flags}\}}.
\]
Group the coordinates according to the initial flat. Each matroid
column lies in just one block, indexed by its loop set. To see that
$\mathscr B^*_{r,E}$ is the join of the normalized flag polytopes for
these blocks, write a point as an affine combination of matroid columns.
In each block the sum of the coefficients is the sum of the coordinates
on flags greedy for any fixed permutation, hence is nonnegative.
If this sum is zero, every coordinate in the block vanishes, since
every flag is greedy for some permutation. Otherwise, dividing the
block by this sum gives a point of its normalized flag polytope.
The block sums add to one. In particular, the block for the empty
loop set gives the face $\FP$.

\begin{theorem}[The smallest face containing two vertices]\label{thm:cube}
Every $\rho_J$ is a matroid rank function, say of $M_J$. The smallest
face of $\lab$ containing $\mathbf p_M,\mathbf p_N$ has exactly the vertices $\mathbf p_{M_J}$.
It is affinely isomorphic to $[0,1]^c$ by the map
\begin{equation}\label{eq:affine}
 t\longmapsto \mathbf p_M+\sum_{i=1}^c t_i(\mathbf p_{M_{\{i\}}}-\mathbf p_M).
\end{equation}

In the equivalent complete flag coordinates, this entire face
coincides with the face of $\mathscr B^*_{r,E}$ cut out by
\begin{equation}\label{eq:pair-zero}
  z_{\mathcal F}=0\qquad
   (\mathcal F\notin\mathscr F^*(M)\cup\mathscr F^*(N)).
\end{equation}
In particular the two vertices are adjacent, in either polytope,
exactly when $c=1$.
\end{theorem}

The two kinds of edges in~\eqref{eq:edges} serve different purposes.
Comparable sets occur as prefixes of one permutation. Exchange edges
link incomparable sets in a submodularity inequality. For example,
the rank-one matroids on $[2]$ with unique bases $\{1\}$ and $\{2\}$
disagree only on the two singletons. The exchange edge makes the
graph connected, as required for a segment.

\begin{proof}[Proof of Theorem~\ref{thm:cube}]
First consider a candidate $\rho_J$. Its values at $\varnothing,E$
are correct and each single-element increment is zero or one. Indeed
the two sets of a cover, if both changed between the endpoints, belong
to one component. For submodularity it suffices by telescoping to check
each elementary diamond
\[
 A,\qquad X=A\cup\{e\},\quad Y=A\cup\{f\},\qquad
 B=A\cup\{e,f\},\quad e\ne f,\quad e,f\notin A.
\]
The four sets form a clique under~\eqref{eq:edges} before restricting to
$\cD(M,N)$. The candidate on that diamond thus coincides with one
endpoint. This proves all rank axioms.

\smallskip
\noindent\emph{The binary vertices.}
All disagreement sets in a chain belong to one component. For each permutation
$\pi$, the rank word of $M_J$ is therefore constant or depends only on
whether a single index $i$ belongs to $J$. In the latter case the word
indicator changes by $v_\pi(M_{\{i\}})-v_\pi(M)$ when we include $i$.
Applying Lemma~\ref{lem:coords} to all permutations gives~\eqref{eq:affine}
at $t=\ind_J$. For $X\in C_i$, the rank at $X$ is a linear functional
that vanishes on every difference in that formula except the $i$th,
where it takes the nonzero value $\rho_N(X)-\rho_M(X)$. Thus the
directions are independent. In flag coordinates we have
\[
 \vf_{M_J}^*+\vf_{M_{[c]\setminus J}}^*=\vf_M^*+\vf_N^* .
\]
Every face containing the two original points contains their
midpoint, hence both vertices of each complementary pair.
In particular, every $M_J$ satisfies~\eqref{eq:pair-zero}.

\smallskip
\noindent\emph{The parameters of a fractional point.}
Let $z\in\mathscr B^*_{r,E}$ satisfy~\eqref{eq:pair-zero}.
For each permutation $\pi$, only the greedy flags of $M$ and $N$
for $\pi$ can have positive mass in the greedy distribution of $z$.
For each $X\in\cD(M,N)$ put
\[
   t_X=\frac{\rho_z(X)-\rho_M(X)}{\rho_N(X)-\rho_M(X)}.
\]
Take an order that allows us to read $\rho(X)$ from its greedy
flag, as in Lemma~\ref{lem:prefix}. Such an order exists since we
can start with $X$. The two endpoint flags must differ. If the
flag of $N$ has probability $p$, the mean rank is
$(1-p)\rho_M(X)+p\rho_N(X)=\rho_z(X)$. Hence $p=t_X$ and
$0\le t_X\le1$.

Comparable sets can be read as prefixes of a single order. For an
exchange pair $X=A\cup\{e\}$ and $Y=A\cup\{f\}$, choose an order
beginning with $A$. Both ranks are observed from the closure of $A$
in the \emph{same} greedy flag. Thus $t_X=t_Y$ along both kinds of
edges. Write $t_i$ for the common value on $C_i$.

\smallskip
\noindent\emph{Recovery of all coordinates.}
Choose $J$ by including each $i$ independently with probability
$t_i$ and put $z'=\mathbb E\vf_{M_J}^*$. Then $z'$ satisfies
\eqref{eq:pair-zero}. Its rank at any $X\in C_i$ agrees with
$\rho_z(X)$ by the formula for $t_X$. Outside $\cD(M,N)$ both
greedy distributions give the common endpoint rank.
Thus $\rho_{z'}=\rho_z$ on all subsets of $E$.
For a fixed order the two endpoint flags either agree or differ.
In the first case both distributions are concentrated on that flag. In the second case
some prefix has different rank or closure, since the successive
distinct prefix closures, including that of the empty prefix,
recover the flag. If the ranks agree but closures differ, adjoining
an element in their symmetric difference distinguishes the ranks.
In either case the mean of a single rank fixes the probabilities of
the two flags. Hence $z$ and $z'$ agree on the flags greedy for
every order. Every flag is greedy for some order, so $z=z'$.

The zero constraints in~\eqref{eq:pair-zero} define a face of
each polytope. Their common zero set in the larger polytope is
already the convex hull of the $\vf_{M_J}^*$, $J\subseteq[c]$.
The midpoint argument proves minimality in both polytopes.
\end{proof}

For loopless endpoints this proves
Theorem~\ref{thm:pairintro}. In the language of Minkowski weights,
the smallest cone face containing two Bergman rays is the cone over
this cube. In particular the rays span a two-dimensional face
precisely when their disagreement graph is connected.

\begin{corollary}\label{cor:two}
Two distinct vertices of $\lab$ are nonadjacent exactly when their
sum has a second decomposition into two vertices, up to order.
Every two-dimensional face is a triangle or a parallelogram.
\end{corollary}
\begin{proof}
The first assertion follows from complementary pairs and the face
property of an edge. In a polygon with at least four vertices take a
diagonal. Its endpoints span the whole polygon as a face, so the
theorem makes the polygon an affine square.
\end{proof}

\subsection{An exposing functional for the cube}
For any strictly positive coefficients $a_{\mathcal F}$, the
following functional exposes the face in both polytopes by minimization.
\[
    \ell(z)=\sum_{\mathcal F\notin
       \mathscr F^*(M)\cup\mathscr F^*(N)}a_{\mathcal F}z_{\mathcal F}.
\]
Exactly $2^c$ matroids have all their flags in this union.
For loopless matroids the individual summands are positive
multiples of the path sums in Theorem~\ref{thm:operational} with
indicator weights.

\subsection{The shortest circuits in Hampe's matroid}\label{sec:hampe}
Hampe~\cite[\S6.2]{Hampe} asks about the circuits of the vector
matroid on the complete flat-flag indicators of loopless labeled
matroids of fixed rank. Denote the column of $M$ by $\mathbf v_M$. Work
over $\mathbb Q$, or any field of characteristic zero.

\begin{theorem}\label{thm:four}
Every circuit has at least four columns. The four-column
circuits are parallelograms
\[
                  \mathbf v_M+\mathbf v_N=\mathbf v_K+\mathbf v_L .
\]
For a fixed diagonal $\{M,N\}$ with $M\ne N$, the other diagonals
are exactly the unordered pairs $\{M_J,M_{[c]\setminus J}\}$ with
$\varnothing\ne J\subsetneq[c]$. Their number is $2^{c(M,N)-1}-1$,
where $c(M,N)$ counts the
components of $G(M,N)$.
\end{theorem}
\begin{proof}

Theorem~\ref{thm:inverse} identifies the linear relations with
those among the base-polytope indicators. Since the functional
$\epsilon$ has value one on each column, linear dependence of a set
of columns is equivalent to affine dependence.

Distinct zero-one vectors are vertices of their convex hull, so
no three are collinear. Four affinely dependent distinct columns
must form a convex quadrilateral. At the intersection of its diagonals
write
$\alpha \mathbf v_M+(1-\alpha)\mathbf v_N=\beta \mathbf v_K+(1-\beta)\mathbf v_L$,
with $0<\alpha,\beta<1$. Any coordinate common to the first pair
is common to all four. In every other coordinate both pairs differ.
If $\alpha\ne1/2$, then $\{\alpha,1-\alpha\}=\{\beta,1-\beta\}$
by any coordinate where the two pairs vary. Rounding each coordinate
of the intersection point to the nearest integer therefore recovers
the endpoint with the larger coefficient on each side, contradicting
the distinctness of the four columns. Thus $\alpha=\beta=1/2$.

Every second diagonal with the same midpoint is in the minimal face
of $\mathbf p_M,\mathbf p_N$. In its cube coordinates the midpoint is the center,
so the possible diagonals are exactly complementary pairs. Conversely
each such pair gives the stated relation. Every $M_J$ remains loopless
since the two endpoints agree on singleton ranks. The $2^c$ cube
vertices form $2^{c-1}$ complementary pairs. Excluding the given
diagonal leaves $2^{c-1}-1$ choices.
\end{proof}

Counting both diagonals of every parallelogram gives
\[
    \frac12\sum_{\{M,N\}}\bigl(2^{c(M,N)-1}-1\bigr)
\]
four-column circuits, with the sum over unordered pairs of
distinct loopless matroids of rank $r$ on $E$.

Thus every nonedge of the loopless labeled polytope is witnessed by
a shortest circuit. This description does not classify larger circuits.
When $2\le r\le n-2$, deleting two nonadjacent $r$-sets from the
uniform bases realizes a square by Theorem~\ref{thm:cube}, so the
lower bound four is attained.

\subsection{Comparable ranks and the uniform point}\label{sec:weak}

\begin{proposition}\label{prop:johnson}
Suppose $\rho_M\ge\rho_N$ pointwise. Then the components of $\GF$
are in bijection with the components of the subgraph of the Johnson
graph $J(n,r)$ induced by $\cB(M)\setminus\cB(N)$. Here the vertices
of $J(n,r)$ are the $r$-subsets of $E$, with edges joining sets that
differ by a single exchange.
\end{proposition}
\begin{proof}
For $X\in\cD(M,N)$ let $\cB_X$ consist of the $M$-bases maximizing
$|B\cap X|$. All fail to be $N$-bases. They form a connected family
under exchanges, since they are the bases of $(M|X)\oplus(M/X)$.
Each such $B$ is connected to $X$ in $\GF$ via $B\cap X$, an
$M$-independent set of size $\rho_M(X)>\rho_N(X)$.
Comparable $X,Y$ admit a common maximizing basis by greediness.

Consider an exchange edge and let $A,B$ be the bottom and top of
its diamond. Suppose $M$ and $N$ agree at both $A$ and $B$, with
common ranks $a$ and $b$, respectively. If $b=a$ or $b=a+2$,
the two middle ranks are forced and cannot differ between the two
matroids. Hence $b=a+1$. At each middle set, strict rank dominance
forces rank $a$ in $N$ and $a+1$ in $M$. Submodularity in $N$ would
then give $2a\ge a+b$, a contradiction.

We can therefore replace each exchange edge by two comparabilities
through $A$ or $B$. Since the families $\cB_X$ for comparable sets
intersect, all families in one component of $\GF$ lie in a single
Johnson component. Conversely, every Johnson edge between the
differing bases is an edge of $\GF$, and $\cB_B=\{B\}$ for each
such basis $B$.
\end{proof}

\begin{theorem}\label{cor:uniform}
Let $U=U_{r,n}$ and $N\ne U$. The dimension of the smallest face
containing $\mathbf p_U,\mathbf p_N$ is the number of components of either of the
following graphs.
\begin{enumerate}
\item The subgraph of $J(n,r)$ induced by the nonbases of $N$.
\item The comparability graph on the nonempty proper cyclic flats of $N$.
\end{enumerate}
In particular either graph gives an adjacency test.
\end{theorem}

\begin{proof}[Proof of Theorem~\ref{cor:uniform}]
The first description is Proposition~\ref{prop:johnson}. A set $X$
is in $\cD(U,N)$ precisely when dependent and nonspanning in $N$.
For such a set take $F=\cl_N X$, and let $Z(X)$ be the union of all
circuits in $F$. This removes exactly the coloops of $N|F$. It leaves
a flat, since each removed coloop lies outside the closure of the
remainder and $F$ is closed. Hence $Z(X)$ is a nonempty proper cyclic
flat. The path $X\subseteq F\supseteq Z(X)$ stays in the disagreement
set, allowing equalities, so each component meets the cyclic flats.
Conversely, replace exchange edges in a path by comparabilities as
above and apply $X\mapsto Z(X)$ to each vertex. This map preserves
inclusions and fixes the nonempty proper cyclic flats. Deleting
consecutive repetitions therefore gives a walk between the same
cyclic endpoints in the comparability graph.
\end{proof}

\begin{theorem}\label{thm:max}
The largest dimension of a smallest face determined by two vertices
of $\lab$ equals the independence number of $J(n,r)$, equivalently
the maximum size $A(n,4,r)$ of a binary constant-weight code of length
$n$, weight $r$ and minimum distance at least four. The maximum occurs
with one endpoint uniform. This is also the largest dimension of any
cubical face of $\lab$.
\end{theorem}
\begin{proof}
For each component choose a set $X$ and the endpoint of greater rank
there. A basis of that endpoint maximizing its intersection with $X$
is a differing $r$-set in the component, by the path through the
intersection used above. Representatives of distinct components are
nonadjacent in $J(n,r)$.

Conversely, let $\mathcal H$ be a maximum stable set in $J(n,r)$
and remove its members from the bases of $U$. At least one basis
remains because $J(n,r)$ has an edge for $0<r<n$. For any two
remaining bases and a fixed outgoing element, the candidate exchanges
are pairwise adjacent, so at most one was removed. If there is only
one candidate, it is the target basis. This proves basis exchange.
The missing bases give $|\mathcal H|$ components by
Theorem~\ref{cor:uniform}. Finally, opposite vertices of any
combinatorial cube lie in no common proper face of the cube, so
the same upper bound applies to its dimension.
\end{proof}

\subsection{Retaining the circuit-hyperplanes}\label{sec:retract}

We relate the cubes $C(U,M)$ to the complementary cells of
Section~\ref{sec:volbeta}. Assume $r,q\ge2$. Let $\mathcal H_*(M)$
be the set of circuit-hyperplanes of $M$ and put
\[
 \mathcal R_*(M)=\mathcal Z^\circ(M)\setminus\mathcal H_*(M),
 \qquad h_*(M)=|\mathcal H_*(M)|.
\]
Define $M^\sharp$ by deleting just $\mathcal H_*(M)$ from the bases
of $U$. A pair of circuit-hyperplanes cannot share an $(r-1)$-set
because that set would span each of them. Thus $M^\sharp$ is sparse
paving, with exactly the indicated circuit-hyperplanes. Its rank
agrees with the uniform rank except on those sets. Indeed any
$(r-1)$-set extends to a remaining basis, and every $(r+1)$-set
contains one.

For brevity write $C(M,N)=\face_{\lab}(\ptM_M,\ptM_N)$.

\begin{theorem}[Retraction onto the sparse paving face]\label{thm:retract}
The assignment $\ptM_M\mapsto\ptM_{M^\sharp}$ is a relabeling-equivariant
affine retraction of $\lab$ onto its sparse paving face.
On $C(U,M)$ it is a coordinate projection onto $C(U,M^\sharp)$.
In the coordinates of Theorem~\ref{thm:cube} one has
\begin{equation}\label{eq:retractcube}
            C(U,M)\simeq C(U,M^\sharp)\times C(M^\sharp,M),
         \qquad \dim C(U,M^\sharp)=h_*(M).
\end{equation}
For $M$ without loops or coloops and every additive valuation $f$,
\begin{equation}\label{eq:retractloss}
            f(M^\sharp)-f(M)
                 =\sum_{F\in\mathcal R_*(M)}f(N_F).
\end{equation}
Here $N_F$ is the labeled cell matroid of Lemma~\ref{lem:outside}.
\end{theorem}
\begin{proof}
In the labeled cyclic coordinates of Theorem~\ref{thm:cycinc}
keep just the constant and the length-one entries of type
$(r-1,1)$. Set every other entry to zero. A cyclic flat of rank
$r-1$ and nullity one is a circuit-hyperplane, so the retained
nonconstant entries are exactly the indicators of circuit-hyperplanes.
The image of each matroid point is its prescribed sparse paving point.
All cyclic chain coordinates are nonnegative, so requiring the
discarded coordinates to vanish exposes a face.
Indeed, absence of all other interior types excludes loops and
coloops in this range. The characterization at the end of
Proposition~\ref{prop:sumdef} then gives sparse paving.
This also proves equivariance and the retraction property.

For the pair $(U,M)$, each circuit-hyperplane of $M$ is an
isolated vertex of $G(U,M)$. Its proper subsets are independent,
its strict supersets span, and every single exchange gives a basis.
Let $J_*$ index these isolated components. With $U$ as the first
endpoint, the matroid specified by $J_*$ in Theorem~\ref{thm:cube}
is $M^\sharp$.

For any $J\subseteq[c]$, each circuit-hyperplane indexed by
$J\cap J_*$ remains a circuit-hyperplane of the corresponding
matroid. Conversely, every dependent $r$-set of that matroid is
dependent in $M$. Every subset or superset on which $U$ and $M$
differ lies in the same component as the $r$-set. Thus all ranks
needed to test whether it is a circuit and a hyperplane agree with
those in $M$. This proves~\eqref{eq:retractcube} at the vertices
and hence throughout the cube.

Finally, apply the subdivision argument for~\eqref{eq:opploss26}
to $M$ and $M^\sharp$ without averaging labels. Only additivity
is needed to sum over the full-dimensional cells. At each retained
circuit-hyperplane $F$, the two restrictions are both $U_{r-1,F}$
and the two contractions are both $U_{1,E\setminus F}$. Hence
\eqref{eq:outsidebases} gives the same labeled cell in both
subdivisions. Subtracting the two sums cancels precisely these terms.
\end{proof}

For a nonnegative additive valuation,~\eqref{eq:retractloss} gives
$f(M)\le f(M^\sharp)\le f(U)$. In particular it compares all the
individual Schubert coefficients by Theorem~\ref{thm:LS26}.
For the volume excess the size of the complementary factor in
\eqref{eq:retractcube} admits a quantitative bound.

\begin{corollary}\label{cor:metricbound}
Suppose $r,q\ge3$ and $M$ has neither loops nor coloops.
Put $c=\min\{\binom{n-3}{r-1},\binom{n-3}{r-2}\}$ and
$\Delta_M=\mathfrak d(U)-\mathfrak d(M)$. Then
\begin{align}
 \dim C(M^\sharp,M)
   &\le |\mathcal R_*(M)|
      \le \beta(M^\sharp)-\beta(M)
      \le \frac{\Delta_M}{c}, \label{eq:dimstab}\\
 \Delta_M &\le V(M^\sharp)-V(M)
      \le \left(1+\frac{C_{r,n}}{c}\right)\Delta_M .
        \label{eq:volstab}
\end{align}
\end{corollary}
\begin{proof}
A circuit-hyperplane is isolated in the comparability graph of
nonempty proper cyclic flats. Its proper subsets are independent and
its strict supersets span. By Theorem~\ref{cor:uniform}, the remaining
components correspond to the discarded cube coordinates. This gives
the first inequality. By~\eqref{eq:retractloss} the
beta difference is the sum of the positive integers $\beta(N_F)$
over these flats. None of these $N_F$ is minimal by
Lemma~\ref{lem:outside}, so Theorem~\ref{thm:beta-full} gives
$\mathfrak d(N_F)\ge c\beta(N_F)$ for each of them.
Since $M^\sharp$ is sparse paving, Proposition~\ref{prop:sumdef}
gives $\mathfrak d(M^\sharp)=\mathfrak d(U)$. Summing proves~\eqref{eq:dimstab}.
The identity
\[
 V(M^\sharp)-V(M)=\Delta_M+C_{r,n}
                          \big(\beta(M^\sharp)-\beta(M)\big)
\]
proves~\eqref{eq:volstab}.
\end{proof}

\begin{corollary}\label{cor:threevalues}
Assume $r,q\ge2$ and $n>4$. Let $\mathcal S$ consist of all
matroids with $\mathfrak d(M)=\mathfrak d(U)$. Then
\begin{align*}
 \max_{K,L}\dim C(K,L) &= A_r(n)\\
 &=\max_{M\in\mathcal S}\bigl(\beta(U)-\beta(M)\bigr)\\
 &=\max_{M\in\mathcal S}\frac{V(U)-V(M)}{C_{r,n}}
   =\max_{M\in\mathcal S}\bigl(|\mathcal Z(M)|-2\bigr).
\end{align*}
\end{corollary}
\begin{proof}
Here $\mathfrak d(U)>0$ by Theorem~\ref{thm:beta-full}.
The equality face therefore contains no disconnected matroid
and consists precisely of the sparse paving points, by
Theorem~\ref{main:volume} and the circuit-hyperplane cell formula.
On each such point every lost cell is minimal, of beta one and
volume $C_{r,n}$. Hence all three numerical differences are
$h_*(M)$. Maximizing counts stable families in $J(n,r)$, and
Theorem~\ref{thm:max} gives the first equality.
\end{proof}

The restriction to the equality face matters only for the last
three maxima. Sections~\ref{sec:cyclic} and~\ref{sec:fixed} ask how much
the cyclic flat count can
increase if this restriction is removed.

\subsection{Circuits and minors of Hampe's matroid}\label{sec:minor}

We return to the question about linear relations posed in Hampe~\cite[\S6.2]{Hampe}.
Let $\mathcal H_{r,E}$ denote the vector matroid over $\Q$ with columns
$\vf_M$ for all loopless rank-$r$ matroids on $E$. A circuit is a minimally
dependent set of these columns. Theorem~\ref{thm:four} describes the shortest
possible circuits. Cubes also control the range of the longer relations.

\begin{lemma}\label{lem:binaryface}
Fix $r\ge2$ and $m\ge2$. There is a ground set of size $rm$ and a family of
loopless rank-$r$ matroids indexed by $J\subseteq[m]$, all realizable over $\Q$,
whose flag vectors are affinely equivalent to the vertices of $[0,1]^m$.
In their linear span there is an isomorphism taking these columns to
$(1,\ind_J)\in\Q^{m+1}$.
\end{lemma}
\begin{proof}
Partition the ground set into disjoint $r$-sets $B_1,\ldots,B_m$.
For $J\subseteq[m]$, let $M_J$ be obtained by removing exactly
the bases $B_j$, $j\in J$, from the uniform matroid $U$.
These matroids exist by Theorem~\ref{thm:max}. For $J=[m]$
the nonbases form $m$ isolated vertices in the induced Johnson
graph. By Theorem~\ref{thm:cube},
\[
 \vf_{M_J}=\vf_U+\sum_{j\in J}(\vf_{M_{\{j\}}}-\vf_U).
\]
The indicators of the bases $B_j$ distinguish the summands, so
the differences are linearly independent. A greedy order sum
equals one on $\vf_U$ and zero on each difference, proving the
linear assertion over $\Q$.

To realize any one matroid, assign to each selected block $B_j$ a variable
$r$ by $(r-1)$ matrix and multiply it by an $(r-1)$ by $r$ matrix of variable columns.
For every other element take a free variable column in $\Q^r$.
The forbidden determinants vanish identically. Any allowed $r$-set takes at most
$r-1$ columns from each selected block. For that set alone, assign its columns to
the distinct standard basis vectors, choosing the two matrices block by block.
This witnesses a nonzero polynomial for its determinant.
The product over allowed $r$-sets is a nonzero polynomial, and hence has a nonzero
value at some rational point, by induction on the number of variables.
The resulting configuration realizes exactly the indicated bases.
Since every $(r-1)$-set extends to a basis, each of these matroids is paving.
\end{proof}

\begin{theorem}\label{main:minor}
Fix $r\ge2$ and allow the ground set to vary. Every rationally
representable matroid is a minor of a vector matroid over $\Q$
on complete flag columns of loopless rank-$r$ matroids. The columns can
all come from rationally representable paving matroids.
\end{theorem}

\begin{proof}
For a family of vectors, contracting an independent subfamily amounts to passing
to the quotient by its span. Indeed the rank of the images of any set is the
rank of the union with the contracted set minus the rank of that set. Deleting
a column just discards it.

In Lemma~\ref{lem:binaryface} contract $(1,0)$. The images include every
nonzero binary vector of length $m$. We will choose $m$ large enough to represent
the desired minor. Start with an arbitrary rational matrix and clear denominators
in each column. Add a zero row if necessary to have at least one row.
Write $e_b$ for a standard basis vector in an auxiliary space whose coordinates
we specify next.

For each row $i$ introduce two coordinates $p_i,n_i$ and contract the vector
$e_{p_i}+e_{n_i}$. For each positive unit of an integer entry in row $i$ introduce
a fresh coordinate $b$ and contract $e_b+e_{n_i}$. For each negative unit do the
same with $e_b+e_{p_i}$. Each zero column is assigned two fresh coordinates,
one of each sign in the first row. All contracted vectors are distinct and independent.
Inspecting the fresh coordinates first leaves just the disjoint initial pairs.
In the quotient the $e_{p_i}$ form a basis, $e_{n_i}=-e_{p_i}$, and each fresh
coordinate represents its assigned signed unit.

For each original column retain the binary vector supported on all its fresh
coordinates. These retained vectors are nonzero and pairwise distinct, even for
parallel or zero target columns. They differ from the contracted vectors since
they use no initial coordinates. Their images give exactly the desired matrix.
Discarding every unused vector finishes the minor construction. Empty matrices
are covered by deletion. The converse also holds, since deletion and contraction
preserve rational representability.
\end{proof}

\begin{proposition}\label{prop:fib}
For each even $m\ge4$ the columns of Lemma~\ref{lem:binaryface} contain a circuit
of size $m+2$ whose primitive integer relation has a coefficient of absolute value at
least $F_{m-1}$, where $F_1=F_2=1$ and $F_{j+2}=F_{j+1}+F_j$.
\end{proposition}
\begin{proof}
Let $A$ be the upper triangular binary matrix with diagonal one and with
$A_{ij}=1$ above the diagonal exactly when $j-i$ is odd.
Write $a_j$ for its columns. The points $0,a_1,\ldots,a_m$ are affinely independent.
For $Ax=e_m$ we have
\[
 x_m=1,\qquad x_{m-k}=(-1)^k F_k\quad(1\le k<m).
\]
Indeed the first two steps give $-1,1$. Subtracting the row two indices later
gives $x_i=x_{i+2}-x_{i+1}$ for $i\le m-3$.
Since $m$ is even, $\sum_{k=1}^{m-1}(-1)^kF_k<0$, by pairing the even terms
with the next odd terms. Thus $1-\sum_jx_j\ne0$.
The affine dependence
\[
   \sum_j x_j(1,a_j)+\Bigl(1-\sum_jx_j\Bigr)(1,0)-(1,e_m)=0
\]
has full support, is unique up to scaling, and is primitive by its last coefficient.
Here $e_m$ is distinct from the other points because $a_m$ also contains coordinate
$m-1$. Transfer the relation by the lemma. The inequality $F_{k+2}\ge2F_k$
proves exponential growth in the support size.
\end{proof}

\subsection{Paving faces and their coordinates}\label{sec:pavingcoords}

Theorem~\ref{thm:cube} determines the minimal face through two
vertices. On the paving face, a packing description lets us compare
the two models for three vertices and test when a nonnegative
valuation admits a common formula with nonnegative flag coefficients.

\subsubsection*{The fractional packing face}
Fix $2\le r<n$. Let $\mathscr H$ be any family of subsets
$S\subsetneq E$ of size at least $r$. Define
\begin{equation}\label{eq:pack}
 \mathscr P(\mathscr H)=
 \left\{x\in\R_{\ge0}^{\mathscr H}:
       \sum_{\substack{S\in\mathscr H\\ A\subseteq S}}x_S\le1
        \quad\text{for every }A\in\tbinom E{r-1}\right\}.
\end{equation}
An integral point selects a family of blocks with pairwise
intersections of size at most $r-2$.

Keep only flags $\mathcal F$ for which $|F_j|=j$ for $j\le r-2$ and
$F_{r-1}$ is either an $(r-1)$-set or a member of $\mathscr H$. Set
all other coordinates to zero. Denote the resulting coordinate face
of $\FP$ by $\mathscr B(\mathscr H)$.

\begin{theorem}\label{thm:packingface}
There is an affine isomorphism
$\mathscr P(\mathscr H)\longrightarrow\mathscr B(\mathscr H)$.
On a retained flag its coordinate is
\begin{equation}\label{eq:packingmap}
 z_{\mathcal F}=
 \begin{cases}
  x_S,& F_{r-1}=S\in\mathscr H,\\
  1-\displaystyle\sum_{S\in\mathscr H:\,S\supseteq A}x_S,
     & F_{r-1}=A,\quad |A|=r-1 .
 \end{cases}
\end{equation}
The corresponding face of $\MP$ is the integer hull. Its vertices
are the paving matroids whose hyperplanes of size at least $r$
belong to $\mathscr H$. An affine function of $x$ admits a
nonnegative flag representation on this class of matroids if and
only if it is nonnegative throughout $\mathscr P(\mathscr H)$.
\end{theorem}
\begin{proof}
First fix the last proper member $B$ of a retained flag. All
coordinates ending there are equal. For $r=2$ there is only one
such flag. Otherwise a prefix of length $r-2$ is an ordered choice
of distinct elements of $B$. Interchanging two successive entries
does not change the value, by \eqref{eq:balance} in a gap of size two.
Holding the first $r-3$ entries fixed, one may also replace the last
one by any unused element of $B$. Indeed in the gap ending at $B$
only singleton increases at rank $r-2$ survive, and
\eqref{eq:balance} equates their weights. These moves connect all
such prefixes.

Call the common value $x_S$ when $B=S\in\mathscr H$. For an
$(r-1)$-set $A$, start an order with its elements. A retained greedy
flag must start with the first $r-2$ prefix sets. Its last proper
member may be any allowed set containing $A$, each yielding just one
flag for that order. The equation $\epsilon(z)=1$ now gives the
second line of \eqref{eq:packingmap}. Nonnegativity gives all the
constraints of \eqref{eq:pack}.

Conversely, let $M_S$ have as bases the $r$-sets not contained in
$S$. More generally, for any selected family of blocks meeting
pairwise in at most $r-2$ elements, declare the $r$-sets contained in
no selected block to be bases. Every $(r-1)$-set lies in at most
one selected block and can extend outside it. If for two bases
$B,B'$ and $e\in B\setminus B'$ every candidate exchange failed,
the unique selected block containing $B\setminus\{e\}$ would also
contain $B'\setminus B$, hence $B'$. This contradiction proves basis
exchange. The closure of each $(r-1)$-set is its block when covered
and the set itself otherwise. This proves the stated description of
the hyperplanes.

For $x\in\mathscr P(\mathscr H)$, the vector
\begin{equation}\label{eq:fracdecomp}
  \vf_U+\sum_{S\in\mathscr H}x_S(\vf_{M_S}-\vf_U)
\end{equation}
has exactly the coordinates \eqref{eq:packingmap}. Thus it lies
in the affine span and is nonnegative. This proves the isomorphism
and, by Theorem~\ref{thm:flag-hull}, the integer-hull description.

Finally each variable and each slack in \eqref{eq:pack} is the value
of an individual allowed flag. Their nonnegative combinations include
the constant one, by adding a slack to its row sum. By the affine
Farkas lemma these are precisely the affine functions nonnegative on
the packing polytope. Equality of affine functions on actual packings
implies equality on the full space, since the origin and each unit
vector are actual packings.
\end{proof}

\subsubsection*{A triangle in the integer hull}

\begin{theorem}\label{thm:triangle}
For $2\le r<n$ take a set $D$ of size $r-2$ and three distinct labels
$a,b,c$ outside $D$. The three matroids obtained by removing,
respectively, $D\cup\{a,b\}$, $D\cup\{a,c\}$ and $D\cup\{b,c\}$ from
the bases of $U_{r,n}$ span a triangular face of $\MP$. Their
smallest common face in $\FP$ is a triangular bipyramid.
\end{theorem}
\begin{proof}
Take these three blocks as $\mathscr H$. Each pair shares $r-1$
elements, and no $(r-1)$-set lies in all three. Theorem~\ref{thm:packingface}
therefore identifies the two coordinate faces with
\[
  \{x\ge0:x_i+x_j\le1\ (i\ne j)\},
  \qquad
  \conv(0,e_1,e_2,e_3).
\]
The first polytope has the four indicated integral vertices and
$h=(1/2,1/2,1/2)$. Indeed on each coordinate plane it is a triangle,
and a vertex with all coordinates positive must make all three pair
bounds tight. In the integer hull the unit vectors span a facet.
In the fractional polytope their centroid is
$\tfrac13\,0+\tfrac23 h$, so any face containing them contains both
apices. A face of a face is a face of the ambient polytope.
Thus the coincidence of the two minimal faces in
Theorem~\ref{thm:pairintro} can fail for three vertices.
\end{proof}

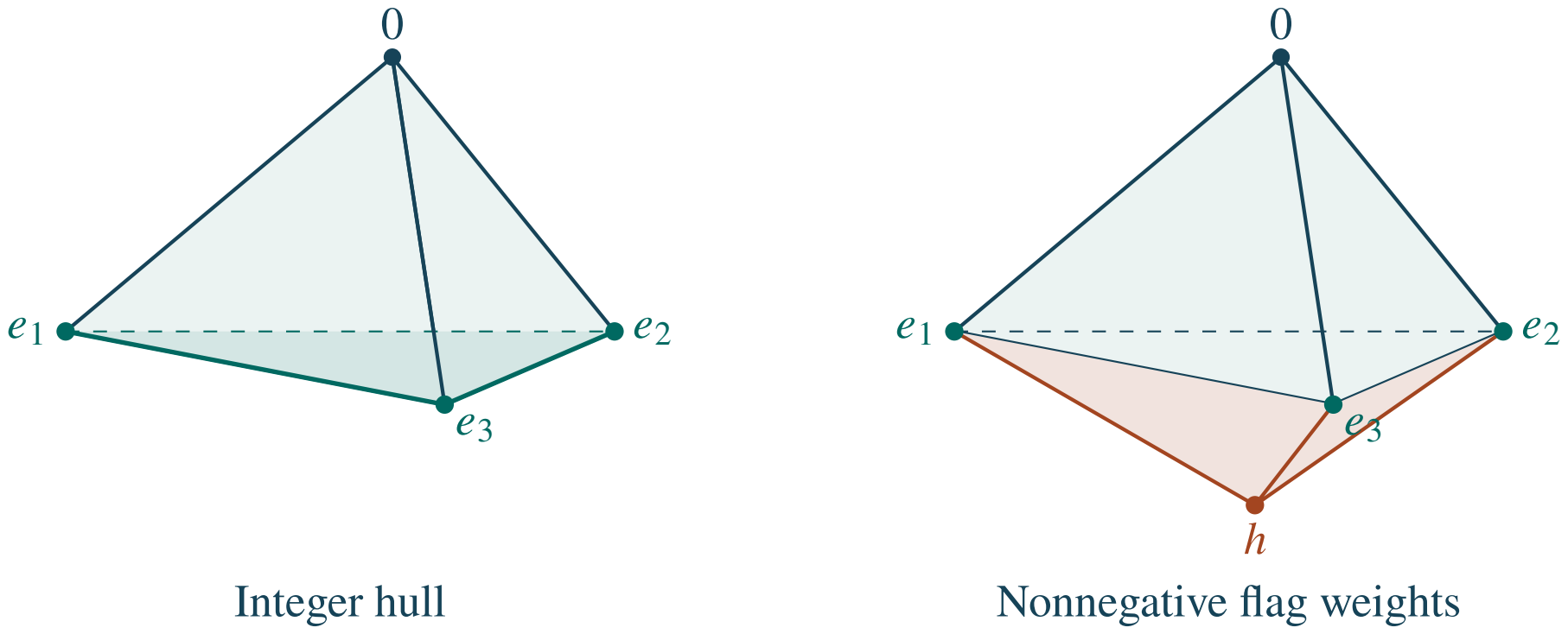
\begin{figure}[htbp]
\centering
\begin{tikzpicture}[x=1cm,y=1cm,font=\small]
\foreach \shift in {0,6.8}{
 \begin{scope}[shift={(\shift,0)}]
 \coordinate (A) at (-2.1,0);
 \coordinate (B) at (2.1,0);
 \coordinate (C) at (.8,-.56);
 \coordinate (O) at (.4,2.10);

 \fill[Teal!8] (O)--(A)--(C)--(B)--cycle;
 \draw[Ink,thick] (O)--(A)--(C)--(B)--cycle (O)--(C);
 \ifdim\shift pt=0pt
  \fill[Teal!17] (A)--(C)--(B)--cycle;
  \draw[Teal,line width=1pt] (A)--(C)--(B);
  \draw[Teal,dashed] (A)--(B);
  \draw[Ink,thick] (O)--(C);
  \node[Ink] at (0,-2.1) {Integer hull};
 \else
  \coordinate (H) at (.20,-1.33);
  \fill[Ochre!15] (A)--(H)--(B)--(C)--cycle;
  \draw[Ochre,thick] (A)--(H)--(B) (C)--(H);
  \draw[Ink,dashed] (A)--(B);
  \fill[Ochre] (H) circle (2pt) node[below] {$h$};
  \node[Ink] at (0,-2.1) {Nonnegative flag weights};
 \fi
 \fill[Ink] (O) circle (1.9pt) node[above] {$0$};
 \fill[Teal] (A) circle (2pt) node[left] {$e_1$};
 \fill[Teal] (B) circle (2pt) node[right] {$e_2$};
 \fill[Teal] (C) circle (2pt) node[below right,inner sep=2pt] {$e_3$};
 \end{scope}}
\end{tikzpicture}
\caption{The three unit vertices have the same pairwise edges in
both polytopes. Their triangle is a facet on the left. On the right
its relative interior meets the segment joining $0$ and $h$.}\label{fig:triangle}
\end{figure}

To describe all relations on paving columns, fix $2\le r<n$ and
let $[M]$ denote the formal basis element indexed by a rank-$r$
paving matroid on $E$. Consider the map $[M]\mapsto\vf_M$ on the
free abelian group with these basis elements.

\begin{proposition}\label{prop:pavingkernel}
The kernel on paving columns is generated over $\Z$ by four-column square
relations. More precisely, there is a basis of such relations indexed by paving
matroids having at least two hyperplanes of size at least $r$.
\end{proposition}
\begin{proof}
For a paving matroid the large hyperplanes form a packing $\mathcal I$
as in~\eqref{eq:pack}. Conversely write $M_{\mathcal I}$ for the paving
matroid of that packing. The coordinate formula~\eqref{eq:fracdecomp}
makes the four-term differences
\[
 [M_{\mathcal I}]-[M_{\mathcal I\setminus\{S\}}]
 -[M_{\{S\}}]+[U_{r,n}]
\]
relations whenever $S\in\mathcal I$ and $|\mathcal I|\ge2$.
Choose one such $S$ for each $\mathcal I$. In descending order of cardinality,
the leading coefficient one eliminates every set of size at least two over $\Z$.
The remaining columns are independent. A flag with last proper flat $S$ detects
the single-block column for $S$ among them, and the uniform column is nonzero.
The same triangular argument proves independence of the chosen relations.
This is compatible with Proposition~\ref{prop:fib}, since generators for a
kernel need not have support contained in a given circuit.
\end{proof}

\section{Nested vertices and their simplex faces}\label{sec:nested}

\subsection{The branching inequalities}\label{sec:branch}

Bonin~\cite[p.~46]{BoninSlides26} asked which nested matroids
give vertices of the unlabeled polytope. His sufficient conditions
for extremality and his obstruction involving consecutive uniform
factors appear in~\cite[Corollary~4.9 and Theorem~4.10]{BoninFP}.
Here two chains of cyclic flats may branch over an entire block
of factors. Comparing the two branches, even when they have
different types, gives a criterion for simplex faces. For pairs
of nested vertices this resolves the corresponding case of
Ferroni and Fink's adjacency question~\cite[Question~7.4
and Problem~7.5]{FF}.

Fix $r,n$ and work on the face of matroids without loops or
coloops. Maximizing the sum of the singleton ranks in the matroid
and its dual exposes this face. A nested type is a list $A$ of
pairs $(s,b)$ strictly increasing in both rank and nullity.
Adjoin the end pairs $0=(0,0)$ and $1=(r,q)$ for all comparisons.
For an interior list $D$, the coordinate $z_D(N_A)$ is one if
$D\subseteq A$ and zero otherwise.

\begin{definition}\label{def:branch}
For two lists $A,B$, possibly equal, select two common entries
$P<Q$, allowing the ends. Require that the lists agree outside
the open interval $(P,Q)$ and that both interiors are nonempty.
Let $u_A,u_B$ be their first interior entries and $v_A,v_B$ their
last. Let $s$ and $b$ denote rank and nullity, respectively.
For this choice of $P,Q$ consider the inequalities
\begin{equation}\label{eq:branch26}
 \begin{split}
      s(u_A)+s(u_B)&\ge s(P)+s(Q),\\
      b(v_A)+b(v_B)&\le b(P)+b(Q).
 \end{split}
\end{equation}
The two interior lists may have common entries. In particular
we allow $A=B$, since distinct chains of flats may have the same
numerical type.
\end{definition}

\begin{theorem}[Face criterion for nested matroids]\label{thm:branch26}
Let $\mathcal H$ be a nonempty collection of distinct nested types.
Their points in $\unlab$ span a simplex face if and only if no
pair $A,B\in\mathcal H$, possibly equal, satisfies both inequalities
in~\eqref{eq:branch26} on any interval as in Definition~\ref{def:branch}.
In particular, every clique of nested vertices spans a simplex face.
\end{theorem}

\begin{proof}
\emph{Necessity of the inequalities for a branch.}
Suppose that two actual chains coincide except on $(P,Q)$,
and there the cyclic flats of the two branches are pairwise
incomparable across branches, with meet $P$ and join $Q$. We use
the same letters for actual flats and their types in this argument.
By~\eqref{eq:cycleaxiom} the two first ranks satisfy the first
inequality. For any cross pair $X,Y$ that axiom gives
\[
   b_X+b_Y\le b_P+b_Q-|Q\setminus(X\cup Y)|\le b_P+b_Q.
\]
Applying this to the last pair gives the second inequality.

\emph{Constructing the two branches.}
Suppose~\eqref{eq:branch26} holds. Realize the common
part as a chain of sets of the required sizes. In $Q\setminus P$
choose a linear order. Enlarge $P$ along the first branch by initial
segments and along the second by final segments of this order.
The two segments of a cross pair are nonempty and proper, hence
incomparable. Their overlap outside $P$ has size
\[
    \max(0,|X|+|Y|-|P|-|Q|).
\]
For any such pair $X,Y$, the meet in this family is $P$ and the join
is $Q$. The first inequality in~\eqref{eq:branch26} implies
$s_X+s_Y\ge s_P+s_Q$. The second gives
\[
 s_X+s_Y-s_P-s_Q
 \ge |X|+|Y|-|P|-|Q|
\]
by substituting $b_X=|X|-s_X$ and similarly for the other flats.
Taking the larger of these two lower bounds gives exactly the
overlap term in~\eqref{eq:cycleaxiom}. The realization argument in
Section~\ref{sec:cycinc} now gives a matroid $K$ with precisely
these cyclic flats.

Let $C$ be the common exterior, retaining the selected endpoints
when interior to the whole list. Every chain in $K$ lies on one
of the branches. Double counting the chains of the exterior gives
\begin{equation}\label{eq:diamond26}
              z(N_A)+z(N_B)=z(K)+z(N_C),
              \qquad z=(z_D)_D .
\end{equation}
Here $z(K)$ is outside the convex hull of all nested points.
Indeed its expansion in the independent nested columns has
coefficient $-1$ on $N_C$, since $C$ is strictly shorter than
both $A$ and $B$. This argument also covers $A=B$ and $A\subsetneq B$. By~\eqref{eq:diamond26},
a face containing $z(N_A)$ and $z(N_B)$ contains the midpoint of
$z(K)$ and $z(N_C)$ and hence $z(K)$ itself. It therefore cannot
be the convex hull of the proposed nested points.

\emph{Exposing the face.}
Suppose no pair satisfies both inequalities on any such interval. We construct an integer-valued
valuation whose minimizing matroids are the nested matroids of the
specified types. For a numerical list $D$ put
\[
    \widehat m_D(K)=\sum_{A\supseteq D}(-1)^{|A|-|D|}z_A(K),
       \qquad T=1+2^n n^{n+1}.
\]
Here and below lengths omit the fixed ends. On $N_A$ these signed
coordinates are the unit vector indexed by $A$, by inversion on
sublists. Define the invariant valuation
\begin{equation}\label{eq:expose26}
       W_{\mathcal H}(K)=\sum_{D\notin\mathcal H}T^{|D|}\widehat m_D(K).
\end{equation}
We show that~\eqref{eq:expose26} is positive on every other
matroid in the face without loops or coloops.

For a matroid $K$ without loops or coloops, let $m_D(K)$ count actual
\emph{maximal} cyclic chains of type $D$. If any maximal chain
has type outside $\mathcal H$, let $k$ be the greatest length of
such a chain. Otherwise set $k=0$. Every maximal chain of length
strictly greater than $k$ has type in $\mathcal H$.

We claim that each actual partial chain of length at least $k$
lies in exactly one maximal chain. Prove this by descending
induction on length, the maximal cases being immediate. If a
partial chain had two distinct maximal extensions, both would be
longer, so both types would be in $\mathcal H$. They cannot share
any additional flat by induction. No two of their additional flats,
one from each extension, can be comparable. Otherwise they could
be adjoined together to the partial chain and extended to a maximal
chain. Uniqueness for each single enlargement would identify the
two extensions. Thus all extra flats are in a single gap $(P,Q)$,
since extra flats in distinct gaps would be comparable.

Take extra flats $X,Y$ from different extensions in this gap.
If their meet exceeds $P$, it lies strictly below both $X$ and
$Y$ by incomparability. Enlarge the partial chain by $X$ and its
meet with $Y$. Any maximal extension must be the unique one
containing $X$, so that extension contains the meet. The argument
with $Y$ puts the same meet in the other extension, contradicting
uniqueness for the chain enlarged by the meet alone. Hence the
meet is $P$, and dually the join is $Q$. The first part of the
proof now gives an interval satisfying~\eqref{eq:branch26}, even if the
two maximal chains have the same numerical type. This proves
the claim.

Each maximal chain of type $A$ contains exactly one occurrence of
every sublist $D\subseteq A$. By uniqueness,
$z_D(K)=\sum_{A\supseteq D}m_A(K)$ for $|D|\ge k$, so
$\widehat m_D(K)=m_D(K)$ at those lengths. If there is a maximal
chain of excluded type, the leading nonzero coefficient
in~\eqref{eq:expose26} is therefore a positive integer at degree
$k$. The lower degrees cannot cancel it. Indeed
\[
       \sum_D|\widehat m_D(K)|\le\sum_A 2^{|A|}z_A(K)
                                      \le 2^n n^{n+1}<T .
\]
A chain with the two ends added gives an ordered partition into
at most $n$ nonempty successive differences. For a fixed number
$j$ of differences there are at most $j^n$ assignments of the
labels. For $k\ge1$, all terms of degree below $k$ therefore
have total absolute value less than $T\cdot T^{k-1}$, while the
leading term is at least $T^k$. When $k=0$ and the empty type is
excluded, the positive constant is the only term.

If all maximal chains have allowed type, the claim applies to the
empty chain. There is a unique maximal chain. Every cyclic flat
lies on it, so $K$ is nested and has allowed type. Conversely
each such nested matroid gives zero by the unit-vector property.
Since the matroids without loops or coloops span a face of
$\unlab$, the minimizers on this face also form a face of $\unlab$.
The points indexed by
$\mathcal H$ are affinely independent by Theorem~\ref{thm:cycinc}.
For a clique of nested vertices,
extremality rules out such an interval for each repeated pair
and adjacency rules it out for each distinct pair. Hence the
clique spans a simplex face.
\end{proof}

For a single list the criterion determines extremality.
For two known vertices it suffices to compare the two distinct
lists. Since the uniform list has no interior entry, the uniform
vertex is adjacent to every other nested vertex on this face.

For lists $A,B$, merge their entries and record prefix and suffix
agreement at common positions. Each pair of positions then takes
constant time to check. The entire test needs
$O((|A|+|B|+2)^2)$ integer comparisons.

\begin{corollary}\label{cor:bonin26}
Let $A$ have successive rank and nullity increments
$(a_1,b_1),\ldots,(a_m,b_m)$, including the final step to $E$.
Assume first that all increments are positive. The nested matroid
is extremal in the averaged polytope exactly when, for every
$1\le i<j\le m$, at least one of
\begin{equation}\label{eq:bonin26}
          a_i<\sum_{\ell=i+1}^{j}a_\ell,\qquad
          b_j<\sum_{\ell=i}^{j-1}b_\ell
\end{equation}
holds. This answers Bonin's question~\cite[p.~46]{BoninSlides26}
for matroids without loops or coloops. Corollary~\ref{cor:branchends}
covers the remaining cases.
\end{corollary}
\begin{proof}
Use the list twice in~\eqref{eq:branch26} with endpoints just
before step $i$ and just after step $j$. The first interior
rank is $s(P)+a_i$ and the last interior nullity is $b(Q)-b_j$.
The simultaneous failures of~\eqref{eq:bonin26} are exactly the
inequalities in~\eqref{eq:branch26}.
\end{proof}

The integer functional~\eqref{eq:expose26} can also be evaluated
without listing all chains when the cyclic flats of the input
are given. The sum over all $D$, before excluding $\mathcal H$,
is $\sum_A (T-1)^{|A|}z_A(K)$. On the inclusion graph of nonempty
proper cyclic flats with an arc for each strict inclusion, compute
weighted path sums in increasing rank, with a factor $T-1$ for
each visited flat and with the empty path counted once. For a
specified $D\in\mathcal H$, compute $\widehat m_D$ by the same
recursion with a factor $-1$ for each visited flat and a state
recording the length of the prefix of $D$ already seen. Advance
whenever the next required type occurs. A type cannot repeat on
a chain. Keep only paths reaching the full list and multiply by
$(-1)^{|D|}$. Subtract these answers with factors $T^{|D|}$.
This takes polynomially many operations in the number of supplied
cyclic flats, the list lengths and $n$. The preceding chain bound
also gives polynomial bit length.

\begin{corollary}\label{cor:branchends}
Group nested matroids by their numbers of loops and coloops.
Within each group, apply Theorem~\ref{thm:branch26} after deleting
the loops and contracting the coloops. If no elements remain,
the group gives a single vertex. Vertices in different groups are
adjacent. Every clique of nested vertices spans a simplex face of
the full polytope.
\end{corollary}
\begin{proof}
The full polytope is the join of the convex hulls obtained by
fixing the two counts. To prove this, first prescribe disjoint
sets $L,C$. Then
the tests that the elements of $L$ are loops and those of $C$ are
coloops are $\rho(L)=0$ and $\rho(E\setminus C)=r-|C|$.
Inclusion--exclusion rules out additional loops and coloops.

To recover the remaining chain counts, fix the numbers $\ell$
of loops and $c$ of coloops. The loop set is the unique cyclic
flat of rank zero, and the complement of the coloop set is the
unique cyclic flat of nullity $q$. Every cyclic flat contains the
former and lies in the latter. A residual cyclic flat of type
$(s,b)$ lifts by adding all loops, giving type $(s,b+\ell)$.
Thus we translate an interior residual list and prepend $(0,\ell)$
if $\ell>0$, appending $(r-c,q)$ if $c>0$. Count coincident ends
only once. When $\ell=0$, subtract the counts obtained by prepending
each possible nonempty rank-zero flat. When $c=0$, do the same
at the other end for proper flats of nullity $q$. If both ends
are absent, use inclusion--exclusion for these two operations,
again counting a coincident pair as one flat. In these sums
an impossible type list contributes zero.

These linear functionals give the residual chain counts on
matroids with the prescribed numbers of loops and coloops and
zero on all others. The empty residual list gives the indicator
of this class. Conversely the residual counts and fixed ends
recover the original coordinates.
These disjoint coordinate blocks, each with its own constant
coordinate, realize the join. Faces of the join are joins of
faces of its factors, giving both assertions about vertices.
Ranks zero and $n$ give single points.
\end{proof}

\begin{example}\label{ex:longbranch}
Take the increments in rank and nullity, including the final step,
to be $(4,2),(1,1),(2,4)$. For the first consecutive pair the
nullity increments decrease. For the second the rank increments
increase. Thus
neither single-position obstruction of~\cite[Theorem~4.10]{BoninFP}
applies. On the entire interval the first interior rank is $4$
and the last interior nullity is $3$. Since $8\ge7$ and $6\le7$,
both inequalities in~\eqref{eq:branch26} hold on the entire interval.
Formula~\eqref{eq:diamond26} writes
this nested point as the midpoint of the uniform point and the
point with the two parallel chains of cyclic flats.
\end{example}

\begin{example}\label{ex:nonadjacentnested}
Let $r=q=3$ and take $A=((1,1))$ and $B=((2,2))$.
For $(A,A)$ the first inequality of~\eqref{eq:branch26} fails,
since $2<3$. For $(B,B)$ the second fails, since $4>3$.
Thus $N_A$ and $N_B$ give vertices. For $(A,B)$ both inequalities
hold with equality, so the vertices are nonadjacent.

Indeed, $K=U_{1,2}\oplus U_{2,4}$ has two nonempty proper cyclic
flats, the complementary summands of types $(1,1)$ and $(2,2)$.
In these two coordinates the points of $U_{3,6},N_A,N_B,K$
are $(0,0),(1,0),(0,1),(1,1)$, respectively. All other
nonconstant chain counts vanish. The segments joining opposite
pairs therefore have the same midpoint.
\end{example}

\section{General unlabeled adjacency and packing directions}\label{sec:trades}

Averaging over labels can identify distinct vertices or map a
vertex to the relative interior of a segment. For nested vertices,
Section~\ref{sec:branch} gives a criterion in terms of two lists.
For arbitrary vertices we first project the edge directions of
the labeled polytope. We then give a certificate of nonadjacency
and, in rank two, a polynomial-time algorithm when $n$ is given in unary.

\subsection{Profiles and their support}
Write $p(M)_a$ for the number of complete flags of $M$ of type
\[
 a=(a_0,\ldots,a_r)=(|F_0|,|F_1\setminus F_0|,\ldots,|F_r\setminus F_{r-1}|).
\]
We call $p(M)$ the profile of $M$. Its types record the number
$a_0$ of loops. For loopless matroids, multiplying each count
by the corresponding greedy probability per flag gives the
probability vector used earlier.
If there are $N_a$ candidate flags of type $a$, each coordinate of that type
in the averaged vector is $p(M)_a/N_a$. Thus these count coordinates give
an affine isomorphism of $\unlab$ onto the convex hull of the profiles.
There is a common rational normalization
\begin{equation}\label{eq:profilenorm}
             \sum_a \gamma_a p(M)_a=1,\qquad
 \gamma_a=\prod_{j=1}^r\frac{a_j}{n-\sum_{h=0}^{j-1}a_h}>0 .
\end{equation}
Indeed, choose a permutation of $E$ uniformly at random.
Conditional on reaching $F_{j-1}$ along the prescribed flag, the
first label outside $F_{j-1}$ is uniform on $E\setminus F_{j-1}$.
Exactly $a_j$ choices lead to $F_j$.

Fix two distinct profiles $p=p(M)$ and $q=p(N)$ and put
$S=\supp(p)\cup\supp(q)$. In this section $q$ denotes the second
profile.
List the differences $p(K)-p$ for which $G(M,K)$ is connected with at least one vertex
and $\supp(p(K))\subseteq S$. Denote this list by $\mathcal D_M(S)$, allowing repetitions.
Use $\mathcal D_N(S)$ at the other endpoint.
One may generate the list entirely from the rank function at the chosen endpoint.
Choose a nonempty connected set of proper nonempty subsets in the graph of
inclusions and exchanges. Change the ranks on exactly these subsets, using integers
between zero and $r$, and test the cover and elementary diamond conditions.
For each surviving rank function, test each subset for flatness
by single-element extensions. Count its complete flags by type
and retain the profile only if its support lies in $S$. This
enumeration is finite but may be large.

\begin{lemma}\label{lem:changes}
If $\supp(p(K))\subseteq S$, then $p(K)-p$ is a sum, with multiplicity,
of members of $\mathcal D_M(S)$.
\end{lemma}
\begin{proof}
For each component $C_i$ of $G(M,K)$ let $K_i$ agree in rank
with $K$ on $C_i$ and with $M$ elsewhere. Let $K'_i$ make the
complementary choice. Equation~\eqref{eq:affine} gives
\[
 p(K)-p=\sum_i\bigl(p(K_i)-p\bigr),\qquad
 p(K_i)+p(K'_i)=p+p(K).
\]
Nonnegativity gives $\supp(p(K_i))\subseteq S$. Since
$G(M,K_i)$ consists of $C_i$, each summand belongs to
$\mathcal D_M(S)$.
\end{proof}

\begin{theorem}\label{main:trade}
The segment $[p,q]$ is an edge if and only if both tests hold.
\begin{enumerate}
\item At each endpoint, every nonzero listed difference parallel
to $q-p$ points toward the other endpoint.
\item Project the list at $p$ modulo $\R(q-p)$ and discard zeros.
No nonempty sublist has a positive linear combination equal to zero.
\end{enumerate}
\end{theorem}

\begin{proof}
Write $d=q-p$. All profiles supported on $S$ form the generating points of
a face, obtained by setting the other coordinates to zero. Work in that face.
Suppose $[p,q]$ is an edge. A supporting linear functional minimized exactly
on the edge is constant along $d$ and strictly increases on every listed change
leaving the line. It forbids a positive relation in the quotient. The two endpoint
tests on the line hold by extremality.

Conversely, project $\mathcal D_M(S)$ to the quotient by $\R d$
and discard zeros. If any projected vectors remain, their convex
hull avoids zero by the second test. Choose an inner product on
the quotient and let $y$ minimize the norm on this hull.
For each projected vector $x$, differentiating the squared norm
along $y+t(x-y)$ at $t=0$ gives
$\langle y,x\rangle\ge\langle y,y\rangle>0$.
Pull this linear functional back from the quotient. If no vectors
remain, take the zero functional. In both cases the functional
vanishes on $d$ and is nonnegative on every
supported difference from $p$, by Lemma~\ref{lem:changes}. Equality requires
each summand to be parallel to $d$ or zero. The minimizing profiles thus lie on the line.

For a minimizing profile $p(K)=p+td$, the first endpoint test at $M$ now forces $t\ge0$.
Apply the same functional to its decomposition at $N$. Each difference there is
nonnegative under this functional, since all supported profiles have value at least
the common endpoint value. Their sum has value zero, so every term reaches the minimum
and lies on the line. The endpoint test at $N$ gives $t\le1$.
Thus the minimizing face is exactly $[p,q]$. Transitivity of faces proves the assertion.
The argument never requires a unique isomorphism type over an averaged point.

Finally all supported differences belong to the kernel of the normalization
in~\eqref{eq:profilenorm}, of dimension $|S|-1$. Factoring out $d$ reduces
the dimension by one more. If zero belongs to the convex hull of the projected
nonzero directions, a minimal sublist witnessing this is affinely independent.
Otherwise a nontrivial affine dependence permits removing a coefficient while
preserving nonnegativity and sum one. There are at most $|S|-1$ members.
The unique coefficients solve a rational linear system in a rational quotient
basis. Clearing denominators gives the positive integer certificate.
\end{proof}

\subsection{A uniform endpoint and integral packing}
At $U=U_{r,n}$ the connected changes are exactly the matroids of
Theorem~\ref{cor:uniform} with connected nonempty proper cyclic-flat graph.
A difference between size profiles and actual hyperplanes already occurs for $r=2$.
The next consequence also gives the simple rank-three case.

\begin{corollary}\label{cor:unlpaving}
Among nonuniform paving matroids of rank $2\le r<n$, the neighbors of the uniform
point in $\unlab$ are exactly the following profiles. Choose $r\le s<n$.
All large hyperplanes have size $s$, and their number is as large as possible
among families of $s$-sets with pairwise intersections of size at most $r-2$.
In rank two there are $\lfloor n/s\rfloor$ such parallel classes, and all remaining
classes are singletons.
\end{corollary}
\begin{proof}
The paving condition cuts out a face before and after averaging. Indeed
the sum of ranks over all $(r-1)$-sets is maximal exactly there.
By~\eqref{eq:fracdecomp}, the difference from the averaged uniform
point is a sum of vectors, one per large hyperplane. After averaging,
each vector depends only on the size of the hyperplane. For each
$s\ge r$, the number of flags with $|F_{r-1}|=s$ changes only in
the direction corresponding to size $s$. Hence these directions
are independent, and each occurs alone.

A supporting functional minimized at the uniform point is
nonnegative on all these directions. If another minimizer uses
two sizes, the functional vanishes in both directions, so its
minimizing face has dimension at least two. Conversely, fixing
all counts but one at zero exposes a segment. The far endpoint
corresponds to a maximum packing of the prescribed size. In rank
two the blocks are disjoint, giving the stated value.
\end{proof}

The possible edge directions thus follow from the admissible
hyperplane sizes. Determining the other endpoint on a given ray
requires the corresponding packing number.

\subsection{A test from two profiles and incidence data}\label{sec:compressed}
The preceding test starts from two rank functions. We now give
a certificate of nonadjacency that uses only the two profiles
as input. Each certificate describes a bounded number of weighted
lattices of flats. We verify it by rank tests and counts of
maximal chains.

Keep the count coordinates of~\eqref{eq:profilenorm}. Write $p,q$
for the distinct inputs, $S$ for their joint support, $s=|S|$ and
$m=(p+q)/2$. The vertex status of either input need not be known.
An incidence description consists of the following data.
\begin{enumerate}
\item A loop count $\ell$ and $t$ atoms of positive integer weights
summing to $n-\ell$.
\item A collection of distinct subsets of the atoms, with ranks
from 0 through $r$. It contains the empty set, the full set and all
singletons at ranks $0,r,1$, respectively. Rank strictly increases
under strict inclusion, and the collection is closed under intersection.
\item For each listed set $X$ and atom $a\notin X$ there is a listed
superset of $X\cup\{a\}$ of rank $\rho(X)+1$.
\end{enumerate}
The identical sets in the prescriptions for rank one are counted once.
The size of a listed set is $\ell$ plus its total atom weight.
Read the profiles of all maximal chains using those sizes. Only types
in $S$ are allowed. At rank $i$, at most
\begin{equation}\label{eq:levelbound}
 B_i=\min\left\{\binom ni,\
 \left\lfloor\max_{a\in S}
 \prod_{j=0}^{i-1}\frac{n-s_j(a)}{s_i(a)-s_j(a)}\right\rfloor\right\}
\end{equation}
sets are needed, where $s_j(a)=\sum_{l=0}^j a_l$ includes the loops.
At $i=0$ the product is one.

\begin{lemma}\label{lem:diagrams}
These rules produce precisely the profiles of matroids supported
on $S$. The bound~\eqref{eq:levelbound} excludes none of them.
\end{lemma}
\begin{proof}
A matroid supplies its simplification with the parallel class sizes as
weights. Conversely take the closure of a set of atoms to be the
intersection of its listed supersets. If $X$ is the closure and
$a\notin X$, the third rule places the closure of $X\cup\{a\}$
inside a listed set of rank $\rho(X)+1$. Since it strictly
contains $X$, its rank must equal $\rho(X)+1$. An atom already
in the closure gives increment zero. These increments decrease
weakly under inclusion because closure is monotone. They give
a matroid rank function, and its flats are precisely the listed
sets. Replace each atom by its prescribed parallel copies and
adjoin $\ell$ loops to recover the required profile.

The first bound follows because each rank-$i$ flat is the closure
of an $i$-set. For the second, fix a flat $X$ of rank $i$ and
choose independent uniform greedy orders for the restriction to
$X$ and the contraction by $X$. For a flag through $X$ of type $a$,
the probability below $X$ is
$\prod_{j<i}(s_{j+1}-s_j)/(s_i-s_j)$, where $s_j=s_j(a)$.
Above $X$ the factors are unchanged from~\eqref{eq:profilenorm}.
Thus its probability under these two orders equals $\gamma_a$
times the product in~\eqref{eq:levelbound}. Summing over flags
through $X$ gives one. Summing next over all rank-$i$ flats
counts each flag once, so the number of such flats is the mean of
that product under the unrestricted greedy distribution. It is at
most the maximum over $S$.
\end{proof}

\begin{theorem}[A certificate of nonadjacency]\label{thm:certedge}
The segment $[p,q]$ fails to be an edge of $\unlab$ if and
only if $k\le s$ admissible incidence descriptions with profiles
$u_1,\ldots,u_k$ and positive integers $b_1,\ldots,b_k,L$ satisfy
\begin{equation}\label{eq:middle}
  \sum_i b_i=L,\qquad 2\sum_i b_i u_i=L(p+q),\qquad
  u_1\notin[p,q].
\end{equation}
One may take $L\le2s!\,(n^r)^s$. For fixed rank and $n$ in
unary this gives polynomial-size certificates of nonadjacency.
\end{theorem}

\begin{proof}
If the segment is a face, every positive summand of a representation
of $m$ belongs to it. Conversely if the segment is not a face, the
minimal face of $m$ contains a vertex outside the segment. Otherwise
it would equal the segment since it contains both endpoints.

Since $m$ lies in the relative interior of its minimal face, the
segment from that vertex to $m$ extends a little past $m$ inside
the face. Expressing the new endpoint as a convex combination of
vertices gives a representation of $m$ with positive weight outside
$[p,q]$.

No summand can use a type outside $S$. Maximize the total weight
outside the segment among the representations of $m$, and among
maximizers take one with fewest nonzero coefficients. Its columns are
linearly independent. Any dependence has coefficient sum zero by
\eqref{eq:profilenorm}. Perturbing in both signs either improves the
objective or removes a column. There are thus at most $s$ columns.

All entries are at most $n^r$, since a flag is determined by some
ordered basis. Solving on a nonsingular square minor and clearing
denominators gives~\eqref{eq:middle} with $L$ at most twice the absolute
determinant. The Leibniz bound suffices. Apply Lemma~\ref{lem:diagrams}.

For the size assertion reserve $B_i$ slots at level $i$, each with a
presence bit and at most $n$ incidence bits, and store the atom weights
in binary. Test containment by coordinate comparisons, intersections
by bitwise products and existence by a disjunction over slots.
For a prescribed sequence of sizes count chains ending at each slot
by summing over contained slots at the preceding level with the
prescribed size. It suffices to retain prefixes of types in $S$.
The sum of the retained full counts must equal the full count
computed with no size restriction. Equivalently one may check
\eqref{eq:profilenorm} on the retained counts since every possible
omitted type has positive weight. There are at most $(n+1)^r$
types and the counts and products in~\eqref{eq:middle} have polynomial
bit length for fixed $r$. Signed comparison in any coordinate on
which $p,q$ differ, followed by cross multiplication in the remaining
coordinates, tests segment membership. These operations give the
claimed encoding and certificate verifier.
\end{proof}

In particular, the resulting Boolean and integer feasibility
problem uses only $n,r,p,q$ and has polynomial size at fixed rank
with $n$ measured in unary. This bounds the length of a certificate.
The time needed to find one is a separate question.

\subsection{Support components and a direct adjacency test}\label{sec:join}
For a flag of type $a$, the flat of rank $i$ has size
$s_i(a)=\sum_{j=0}^i a_j$. Join two types $a,a'$ if $a_0=a'_0$ and
$s_i(a)\ne s_i(a')$ for exactly one rank $i$. All flags of a given matroid have the same loop count.

\begin{proposition}\label{prop:supportjoin}
For a prescribed set of types, the corresponding coordinate face
of $\unlab$ is the join of the nonempty faces on the connected
components of this type graph. In particular, two known vertices
whose joint support is disconnected are adjacent. The same conclusion
holds for two known vertices with joint support of size two.
\end{proposition}
\begin{proof}
A permutation realizes a greedy flag, and every actual flag is
obtained in this way. Interchanging adjacent elements changes at most
one proper flat in that flag. Indeed if the two elements cause two
successive increases, only the intermediate closure can change.
With at most one increase even the intermediate flat list agrees.
Connecting permutations by adjacent transpositions proves connectedness
of the support of any one profile. Each generating profile of the
coordinate face therefore lives on one component. The blocks of
coordinates are disjoint and the normalization of a convex combination
on each block reads its total weight on that block. This is precisely
the join description. Vertices in different factors of a join give an
edge. With just two types the entire face lies on a line by
\eqref{eq:profilenorm}, proving the last assertion.
\end{proof}

\subsection{Rank two without listing integer partitions}
Here we give an explicit separation method in the smallest nontrivial
rank. For the partition-polytope background see Shlyk~\cite{ShlykPart}.
Collins and Schleis~\cite{CS} study the rank-two and rank-three
matroid polytopes by recursive constructions. Our test restricts
the partition sizes to the support of the two inputs. Fix the number $\ell$ of loops, write
$N=n-\ell$ and take coordinates $m_j$ counting parallel classes of
size $j$, for $1\le j<N$. Profiles are the nonnegative integer
solutions of $\sum j m_j=N$.
Let $J$ be the set of part sizes used by at least one input and
write $p,q$ in the coordinates $(m_j)_{j\in J}$. No other part
size occurs in any representation of their midpoint, by
nonnegativity. On the nodes $0,\ldots,N$ put arcs $a\to a+j$
for $j\in J$ and $a+j\le N$. Define $T$ by
$(Tf)_j=\sum_{a=0}^{N-j} f_{a,a+j}$.

\begin{proposition}\label{prop:partitionedge}
For fixed $\ell$, adjacency can be decided by at most $2|J|+2$ linear
programs on pairs of flows, each having $O(N|J|)$ variables.
If the endpoints are known vertices then $|J|\le2\log_2(N+1)$.
\end{proposition}
\begin{proof}
Projecting a unit path gives a partition of $N$, and every allowed
partition occurs. A nonnegative flow from 0 to $N$ is a sum of path
flows. Indeed one can repeatedly follow positive arcs to $N$ and
subtract their minimum flow, eliminating an arc each time.
Write the segment by inequalities $a_j\cdot x\le c_j$ using one
coordinate that varies, its two bounds and the two signs of each
linear equality fixing another coordinate from it.
For each inequality maximize
\[
      a_j\cdot T(f)-c_j\theta
\]
over nonnegative flows $f,g$ of values $\theta,1-\theta$ with
$T(f+g)=(p+q)/2$. All the optima are zero exactly when the segment
is an edge. In fact $f=0$ is possible, and a positive objective means
that some path in the first flow is outside the segment. Conversely a
midpoint representation with a positive coefficient on an outside
profile can put just that path into $f$ and choose a violated inequality.
This uses the criterion in the proof of Theorem~\ref{thm:certedge}.

At a vertex all submultisets of its parts have distinct sums.
If two different submultisets had the same sum, adding or
subtracting the difference of their multiplicity vectors would
give two different valid profiles with the given midpoint.
Thus $2^{|\{j:m_j>0\}|}\le\prod_j(1+m_j)\le N+1$.
Taking the union of the two supports gives the bound on $|J|$.
\end{proof}

\subsection{Beyond the split face}\label{sec:orbit}

At the uniform point we can separate the choice of an extreme
ray from the problem of finding the farthest point of the
polytope on that ray.

For $N\ne U$ let $b(N)=\binom nr-|\cB(N)|$ and
$z_N=(q_N-q_U)/b(N)$. The negative sum of the basis indicators
is a linear functional taking the value $b(N)$ on $q_N-q_U$.
Call the collection of all $N\ne U$ whose nonempty proper cyclic flats
have connected comparability graph $\mathcal K$. This connectivity
condition differs from matroid connectivity.

\begin{proposition}\label{prop:reduction}
Put $D=\conv\{z_K:K\in\mathcal K\}$. A point $q_N\ne q_U$
is adjacent to $q_U$ in $\unlab$ if and only if $z_N$ is a
vertex of $D$ and $b(N)$ is maximal on this direction.
If the proper nonempty cyclic flats of $N$ have components
$\mathcal Z_1,\ldots,\mathcal Z_c$, there exist $N_i\in\mathcal K$
with the corresponding cyclic flats and ranks, and
\[
             z_N=\sum_{i=1}^c\frac{b(N_i)}{b(N)}z_{N_i}.
\]
For an edge all these directions coincide.
\end{proposition}
\begin{proof}
For each component $C_i$ of $G(U,N)$, let $N_i$ have the ranks
of $N$ on $C_i$ and uniform ranks elsewhere, as in
Theorem~\ref{thm:cube}. Every nonempty proper cyclic flat of
$N_i$ is dependent and nonspanning, so it belongs to $C_i$.
Its rank and the ranks of all sets one deletion or addition away
agree with those in $N$, by comparability. These ranks characterize
cyclic flats, proving the assertion in both directions by
Theorem~\ref{cor:uniform}.
Average~\eqref{eq:affine} and apply the missing-basis count to obtain
the convex combination. Thus $D$ is exactly the section of the tangent
cone at $q_U$ at missing-basis count one. The count is positive on
all nonzero directions of that cone. Its section vertices correspond
to extreme rays, and the farthest point on each ray gives the opposite
endpoint of the edge.
\end{proof}

\section{Faces determined by three vertices and their extension complexity}\label{sec:compare}
The construction for Theorem~\ref{main:three} assigns a possible
large hyperplane to each vertex of an auxiliary graph. Two of these
hyperplanes can occur together precisely when their vertices are
nonadjacent. Integral choices therefore correspond to stable sets.
We will impose the same face equations on the integral polytope
and its relaxation.

Write $\Pol=\MP$ and $\Relax=\FP$ for the loopless polytopes
in~\eqref{eq:intro-inclusion}, and $\vf_M$ for the flag columns.
For a family $\Hyp$ of allowed large hyperplanes, write
$\Pol(\Hyp)$ and $\Relax(\Hyp)$ for the corresponding faces in
Theorem~\ref{thm:packingface}. The same flag coordinates vanish on
both faces, and the same affine map gives their packing coordinates.

\begin{remark}\label{rem:slacks}
On the cube $C(M,N)$ of Theorem~\ref{thm:cube} both $t_i$ and $1-t_i$
are individual flag coordinates. For a component $C_i$, choose
$X\in C_i$ and start an order with $X$. The greedy flags of $N$
and $M$ differ since they give different ranks on $X$. Their
respective probabilities are $t_i$ and $1-t_i$.
We will use the normalization
\begin{equation}\label{eq:greedyunit}
                  \sum_{\Cf\in\mathscr G_\pi} z_{\Cf}=1
\end{equation}
for every order $\pi$.
\end{remark}

Our three rank-$r$ matroids, for any fixed $r\ge2$, are isomorphic.
Label averaging therefore sends all three vertices in
Theorem~\ref{main:three} to the same point.
By~\eqref{eq:fracdecomp}, the map taking stable-set indicators to
matroid flag vectors extends affinely to the fractional relaxation.
Fractional points give vectors in $\Relax$ and need not represent matroids.

For a polytope $Q$ write $\xc(Q)$ for the minimum number of inequalities
in a polyhedron admitting an affine map onto $Q$. We do not count equations.
For the triple in Theorem~\ref{main:three}, let $F$ denote its
minimal face in $\Pol$ and $F'$ its minimal face in $\Relax$.
Section~\ref{c-sec:xc} proves the following bounds.

\begin{corollary}\label{c-cor:mainxc}
For each fixed $r\ge2$, every minimal face determined by two matroid vertices on $n$ labels
admits a formulation with at most $2\binom nr$ inequalities.
For arbitrarily large $n$, three pairwise adjacent, isomorphic matroids as in
Theorem~\ref{main:three} give
\[
 \xc(F)\ \ge\ 2^{\Omega(\sqrt n)},\qquad \xc(F')=O(n).
\]
\end{corollary}

We choose three stable sets that form the color classes of a
proper coloring. Automorphisms of the graph will permute the
classes transitively, ensuring that the three matroids are isomorphic.

\subsection{A realization on edge labels}
Let $H$ be a finite simple graph of minimum degree at least two. Use the edges of
$H$ as labels and fix a disjoint set $D$ of size $r-2$. Write
\begin{equation}\label{c-eq:stars}
 E=D\sqcup E(H),\qquad S_v=D\cup\delta_H(v),\qquad
 \Hyp_H=\{S_v:v\in V(H)\},
\end{equation}
where $\delta_H(v)$ is the set of incident edges. Each $S_v$ has size at least $r$
and is proper. Indeed any neighbor of $v$ has an incident edge missing $v$.
Distinct stars intersect in the unique common edge if their centers are adjacent
and are disjoint otherwise.

\begin{lemma}\label{c-lem:star}
In the common coordinates of Theorem~\ref{thm:packingface},
\[
  \Pol(\Hyp_H)\simeq\stab(H),\qquad
  \Relax(\Hyp_H)\simeq\fracp(H).
\]
Every vertex of the first face is realizable over $\Q$.
Every graph automorphism acts on these matroids by relabeling.
\end{lemma}
\begin{proof}
Two blocks share an $(r-1)$-set precisely when their centers are adjacent.
The shared set is $D$ together with the edge joining the centers.
No $(r-1)$-set is in three blocks. Thus the only two-variable inequalities
in~\eqref{eq:pack} are the edge inequalities, and each variable is bounded by one.
This proves the two identifications.

For a stable set $I$, the stars at $v\in I$ are disjoint on the edge labels.
Make each such star a class and make each remaining edge label a singleton class.
Represent $D$ by a basis of a fixed $(r-2)$-space $W$ over $\Q$.
In the two-dimensional quotient $\Q^r/W$, assign a distinct rational direction to each
class and choose a nonzero vector on it. Lift each edge label's quotient vector
independently, with free coordinates in $W$.

An $r$-set inside a selected block has rank at most $r-1$. Any other $r$-set
has two edge labels with distinct quotient directions. Indeed at least two edge labels
are needed and a singleton class cannot supply both. For this $r$-set, lift the two chosen
vectors with zero $W$-coordinates in a fixed splitting. Assign to the remaining edge labels
in the set the missing basis vectors of $W$ as their $W$-coordinates.
The resulting determinant is nonzero. The product of these finitely many determinant
polynomials is therefore nonzero and admits a rational specialization avoiding all its zeros.
This realizes exactly the required bases. For $r=2$ the quotient itself suffices.
The final assertion follows by permuting the edge labels and fixing $D$.
\end{proof}

The rank-two construction uses partitions into parallel classes. In rank three it has a
plane interpretation. Choose a point $p$ for the single element of $D$. The labels of
each selected star lie on a distinct line through $p$. Generic placement on those lines
and on the remaining singleton directions prevents additional collinear triples.

\subsection{The minimal face containing the three color classes}
For a graph $L$ let $H=K_3\times L$ denote the categorical product, so
\[
  V(H)=\{(i,v): i\in\{1,2,3\},\ v\in V(L)\},\qquad
  (i,v)\sim(j,w)\ \Longleftrightarrow\ i\ne j\ \text{and}\ vw\in E(L).
\]
Write $C_i=\{(i,v):v\in V(L)\}$. These sets are stable.
We use the following elementary interior criterion.

\begin{lemma}\label{c-lem:interior}
Suppose that $L$ is connected and nonbipartite and that a random stable set of $L$
contains every vertex with probability strictly greater than $1/3$.
In $H=K_3\times L$, the three vectors $\one_{C_i}$ are pairwise adjacent in both
$\stab(H)$ and $\fracp(H)$. Their smallest face is the entire polytope in each case.
\end{lemma}

\begin{proof}
Any two classes induce the bipartite double cover of $L$. It is connected.
Between any two vertices of $L$ one has walks of both parities, by inserting
a detour through an odd cycle. Such walks lift to walks between
any prescribed sheets of the cover.

For a pair $C_i,C_j$, set every coordinate outside the pair equal to zero and
make every edge inequality between them tight. These are valid face conditions in
both polytopes. By connectivity the coordinates are $t$ on the first class and
$1-t$ on the second. The resulting segment has both endpoints in $\stab(H)$,
which proves adjacency.

The barycenter of all three vectors is $b=\tfrac13\one$. It satisfies the coordinate
and edge inequalities of $\fracp(H)$ strictly. If $S$ has the asserted law on $L$,
then all three copies of $S$ together form a stable set of $H$.
Let $p$ be its expected incidence vector, so $p_v>1/3$ for every
$v\in V(H)$. Given any $x\in[0,p]$, retain each selected vertex
$v$ independently with probability $x_v/p_v$. The resulting set
is stable and has expected incidence vector $x$. Hence the box
$[0,p]$ lies in $\stab(H)$ and contains $b$ in its interior.
Any face containing all three vectors contains $b$, so it must
be the whole polytope.
\end{proof}

\begin{remark}
The hypothesis on the inclusion probabilities cannot be weakened
to $\ge1/3$. For $L=K_3$, a uniform random singleton attains
$1/3$ at every vertex. Yet $H$ contains a triangle $T$.
The clique inequality $\sum_{v\in T}x_v\le1$ is tight at $b$
and strict at the origin. Its equality face is therefore proper
and contains all three color classes.
\end{remark}

\subsection{Recovering an arbitrary graph inside the face}
Given $G$, first form a connected nonbipartite supergraph $G^+$ by adding a vertex
joined to each original vertex and completing this new vertex to a triangle with
two more new vertices. Thus $G$ is induced and $m^+=|E(G^+)|=|E(G)|+|V(G)|+3$.
Orient its edges arbitrarily for bookkeeping. Replace each edge $u\to v$ by a path
\begin{equation}\label{c-eq:path}
             u\ \text{---}\ a_{uv}\ \text{---}\ b_{uv}\ \text{---}\ v
\end{equation}
with two new internal vertices used only on that edge. Call the resulting graph $L$.
It is connected and contains an odd cycle of length nine.

\begin{lemma}\label{c-lem:subdivision}
The graph $L$ admits a stable set distribution as in Lemma~\ref{c-lem:interior}.
It has a proper three-coloring. A common system of face equations in
$\stab(L)$ and $\fracp(L)$ gives affine copies of $\stab(G)$ and $\fracp(G)$.
\end{lemma}
\begin{proof}
Include each original vertex of $G^+$ independently with probability $1/2$.
On each path select one available internal vertex uniformly if there is an available one,
where availability means that the neighboring original vertex was not selected.
There are no edges between different internal pairs. Each internal vertex is selected
with probability $1/4+(1/4)(1/2)=3/8$. This proves the strict inequalities.

Color the original vertices $1$, all $a_{uv}$ by $2$ and all $b_{uv}$ by $3$.
For the face equations set the coordinates of the three vertices of $G^+\setminus G$
to zero. On each path make the first two edge inequalities tight, obtaining
\begin{equation}\label{c-eq:wire}
 x_{a_{uv}}=1-x_u,\qquad x_{b_{uv}}=x_u,\qquad
 x_{b_{uv}}+x_v\le1 .
\end{equation}
The last inequality is exactly $x_u+x_v\le1$. The lift is unique and affine and it
preserves zero-one coordinates in both directions. It identifies the relaxed faces.
Taking the convex hull of the zero-one solutions gives the assertion for stable sets.
\end{proof}

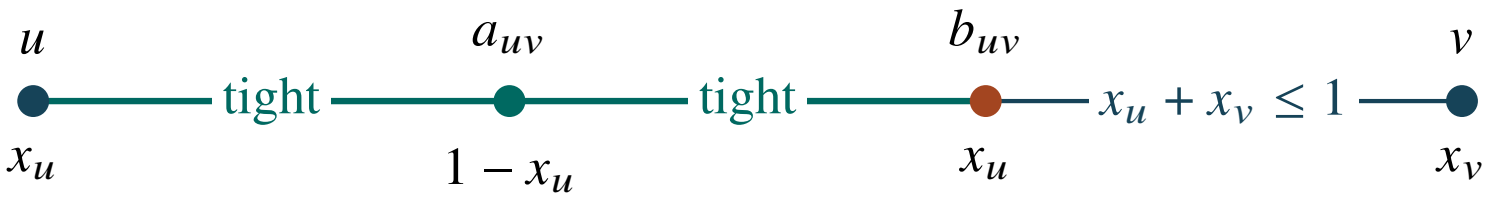
\begin{figure}[htbp]
\centering
\begin{tikzpicture}[x=1cm,y=1cm, every node/.style={font=\small}]
\draw[teal,very thick] (0,0)--(3.15,0)--(6.3,0);
\draw[ink,thick] (6.3,0)--(9.45,0);
\foreach \x/\c/\lab/\val in {0/ink/u/x_u,3.15/teal/a_{uv}/1-x_u,6.3/ochre/b_{uv}/x_u,9.45/ink/v/x_v}{
 \fill[\c] (\x,0) circle (3pt);
 \node[above=5pt] at (\x,0) {$\lab$};
 \node[below=5pt] at (\x,0) {$\val$};
}
\node[teal,fill=white,inner sep=2pt] at (1.575,0) {tight};
\node[teal,fill=white,inner sep=2pt] at (4.725,0) {tight};
\node[ink,fill=white,inner sep=2pt] at (7.875,0) {$x_u+x_v\le1$};
\end{tikzpicture}
\caption{Equality in the first two edge inequalities gives
$x_{b_{uv}}=x_u$. A proper three-coloring embeds $L$ as an
induced subgraph of $K_3\times L$.}
\label{c-fig:path}
\end{figure}

\begin{proof}[Proof of the graph construction in Theorem~\ref{main:three}]
Take $H=K_3\times L$. Every degree in $H$ is at least two.
For each $i$ use $C_i$ as the chosen stable set in Lemma~\ref{c-lem:star} to obtain $M_i$.
The permutations of the three sheets act by graph automorphisms, so the matroids are isomorphic.
The two faces of Lemma~\ref{c-lem:star} are faces of $\Pol$ and $\Relax$.
Lemma~\ref{c-lem:interior} shows that they are exactly the minimal faces of our triple
and gives the pairwise adjacency. Lemma~\ref{c-lem:star} gives a rational realization at every
integral vertex of the first face. Paving of rank at least three implies simplicity.

The three-coloring $\gamma$ in Lemma~\ref{c-lem:subdivision} gives
an induced copy of $L$ in $H$ via $v\mapsto(\gamma(v),v)$.
Indeed, adjacent vertices of $L$ have different colors, and any
edge of $H$ projects to an edge of $L$. Setting all coordinates
outside this copy to zero gives the two polytopes on $L$ as faces.
Now impose the same tight edges and coordinate zeros as in~\eqref{c-eq:wire}.
Since a face of a face is a face, we obtain precisely the two asserted subfaces.
Finally $|E(L)|=3m^+$ and each edge of $L$ gives six edges of $H$.
By~\eqref{c-eq:stars} the ground-set size is
$r-2+18(|V(G)|+|E(G)|+3)$, as claimed in the introduction.
\end{proof}

\subsection{Bounds on extension complexity}\label{c-sec:xc}
We prove Corollary~\ref{c-cor:mainxc} by encoding Boolean products in a stable set face
and counting disjoint pairs of subsets. The encoding follows the method of
Fiorini, Massar, Pokutta, Tiwary and de Wolf~\cite{FMP}.
The counting argument is due to Kaibel and Weltge~\cite{KW}.
We give the details, including the passage from inequalities in an extension
to the combinatorial bound.

For $k\ge1$, define the correlation polytope $\mathsf{Cor}_k$ by
\[
 \conv\{\bigl((x_i)_{i=1}^k,(x_ix_j)_{1\le i<j\le k}\bigr):x\in\{0,1\}^k\},
\]
with one coordinate per index and one per unordered pair.
We write $(x,y)$ for its points.

\begin{lemma}\label{c-lem:corlower}
Every extended formulation of $\mathsf{Cor}_k$ with $s$ inequalities satisfies $s+1\ge(3/2)^k$.
\end{lemma}
\begin{proof}
Index the generating points by $B\subseteq[k]$, using $x=\one_B$, and write them as $v_B$.
For each $A\subseteq[k]$ the affine function
\[
 f_A(x,y)=1-\sum_{i\in A}x_i+2\sum_{\{i,j\}\subseteq A,\ i<j}y_{ij}
\]
has value $(1-|A\cap B|)^2$ at $v_B$. It is nonnegative on the entire polytope.

Let an affine map $\pi$ take a polyhedron onto $\mathsf{Cor}_k$, choose lifts $q_B$ of $v_B$,
and work in the affine space defined by the equations of the formulation.
Write its inequalities as $g_i\ge0$ and put $g_0=1$.
Lemma~\ref{c-lem:affine} applied to $f_A\circ\pi$ gives
\[
             (1-|A\cap B|)^2=\sum_{i=0}^{s} c_{Ai}g_i(q_B),\qquad c_{Ai}\ge0.
\]
For fixed $i$, the pairs on which the $i$th summand is positive form a Cartesian
product. No such product contains a pair meeting in exactly one element. The products
together cover every disjoint pair.

We claim that each product contains at most $2^k$ disjoint pairs.
More generally, suppose $T$ is a set of disjoint ordered pairs with
$|A\cap B'|\ne1$ whenever $(A,B),(A',B')\in T$.
For $k=0$ the claim is immediate. Split $T$ by membership of $k$ in the first and
second sets and then erase $k$. Denote the resulting three sets by $T_{00},T_{10},T_{01}$.
The two unions $T_{00}\cup T_{10}$ and $T_{00}\cup T_{01}$ obey the same condition
on $[k-1]$, because the erased index is absent on one entire side.
Also $T_{10}\cap T_{01}=\varnothing$, since two lifts of a common pair would
meet across the two sides in exactly $\{k\}$. Consequently
\[
 |T|\le |T_{00}\cup T_{10}|+|T_{00}\cup T_{01}|\le 2\cdot 2^{k-1}.
\]
This applies to the disjoint pairs of each Cartesian product by closure under
crossing the two sides. There are $3^k$ ordered disjoint pairs in all, so
$(s+1)2^k\ge3^k$.
\end{proof}

\begin{lemma}\label{c-lem:corgraph}
There is a graph $G_k$ on $2k^2$ vertices with $7k^2-6k$ edges such that
$\stab(G_k)$ has a face affinely isomorphic to $\mathsf{Cor}_k$.
\end{lemma}
\begin{proof}
For each $i$ take a clique of size two with labels $0,1$.
For each $i<j$ take a clique of size four labeled by the possible values of the
ordered pair of bits at $i,j$. Join each pair label to the incompatible label in
each of its two single-index cliques. The vertex count is $2k+4\binom k2$
and the edge count is $k+(6+8)\binom k2$.
Make every clique bound for these specified cliques tight.
The stable sets on the resulting face choose exactly one label from each clique,
so they are precisely the consistent assignments. Keep the coordinates for a single
one and a pair of ones. These give $(x_i,y_{ij})$ on $\mathsf{Cor}_k$. The omitted single
coordinates are $1-x_i$, and the other three pair coordinates are
$x_i-y_{ij}$, $x_j-y_{ij}$ and $1-x_i-x_j+y_{ij}$. This proves affine invertibility.
\end{proof}

\begin{proof}[Proof of Corollary~\ref{c-cor:mainxc}]
Two vertices give a cube of dimension at most $\binom nr$ by Theorem~\ref{thm:max}.
For three vertices apply Theorem~\ref{main:three} to $G_k$.
By Lemma~\ref{c-lem:corgraph} the face $F$ has an affine copy of $\mathsf{Cor}_k$ as a face.
A face cannot have larger extension complexity than its parent, since supporting
equalities can be imposed on the extension. Lemma~\ref{c-lem:corlower} gives
\[
  n=r-2+18(9k^2-6k+3),\qquad \xc(F)\ge(3/2)^k-1.
\]
For fixed $r$ we have $k=\Theta(\sqrt n)$, giving the claimed
lower bound. The auxiliary graph $H$ has $O(n)$ edges and vertices,
so its vertex bounds and edge inequalities describe $F'$ with
$O(n)$ inequalities.
\end{proof}

\subsection{Faces whose images under label averaging are segments}\label{sec:oneline}

Label averaging identifies the three vertices in
Theorem~\ref{main:three}. We now modify the construction so that
the entire face they determine projects onto a segment. We keep
the rank fixed as the encoded graph grows.

\begin{theorem}\label{thm:oneline}
For every finite simple graph $G$ and fixed $r\ge2$ the three
vertices of Theorem~\ref{main:three} can be chosen on
$O(r+|V(G)|+|E(G)|)$ labels so that every large hyperplane
at every matroid vertex of their minimal integral face $F$
has size $r+4$. The image of $F$ under label averaging is a
nondegenerate segment. The same is true under the Schubert
coefficient map of Section~\ref{sec:schubert}.
Two points of $F$ have the same image under label averaging
exactly when the affine extension of the number of large
hyperplanes takes the same value at both points.
\end{theorem}
\begin{proof}
\emph{Reducing the maximum degree.}
Form $G^+$ as in the proof of Theorem~\ref{main:three}.
At a vertex $v$ of degree $d$ replace $v$ by the path
\[
 v_1,\ w_1,\ v_2,\ w_2,\ \ldots,\ w_{d-1},\ v_d
\]
with the auxiliary vertices private to $v$. Attach each of
the $d$ old incident edges to a different $v_i$. Call the new
graph $J$. Its degrees lie between one and three. It is connected,
and an odd cycle lifts to an odd cycle since the distances along
the new paths between attachment vertices are even.
The total number of new vertices and edges is linear in $|E(G^+)|$.

Tightness of every internal path edge forces $x_{v_i}=x_{v_1}$
and $x_{w_i}=1-x_{v_1}$. This gives a unique lift of each feasible
point of $\fracp(G^+)$, preserving zero--one points in both
directions. Taking convex hulls of the integral points gives the
same identification for the stable set polytopes. For each of
the three vertices added to $G$ to form $G^+$, set the coordinate
of its first copy $v_1$ to zero. This gives the required pair
of faces for $G$.

\emph{The three color classes.}
Subdivide each edge of $J$ twice to obtain $L$, and set
$H=K_3\times L$. The coloring and sampling argument of
Lemma~\ref{c-lem:subdivision} applies to $J$ in place of $G^+$.
Its vertices have inclusion probability $1/2$ and the subdivision
vertices have probability $3/8$. Thus the interior criterion still
applies. Restricting to the induced copy of $L$ given by the
coloring and imposing~\eqref{c-eq:wire} recovers the two polytopes
on $J$ as subfaces. The path equations above then give the two
polytopes on $G$. Each degree in $H$ is twice the corresponding
degree in $L$, hence lies between two and six.

\emph{Making all block sizes equal.}
In~\eqref{c-eq:stars} give $S_v$ an additional $6-\deg_H(v)$
new labels used in no other block. This makes its size
$(r-2)+6=r+4$. Pairwise intersections are unchanged, and a
permutation of the sheets extends to the private labels.
The argument of Lemma~\ref{c-lem:star} still gives a rational
realization. Assign each private label in a selected star to
the class of that star and make every remaining private label
a singleton. The choice of $W$-coordinates and the determinant
argument are unchanged.

There are $r-2+6|V(H)|-|E(H)|$ labels in total, by summing
$6-\deg_H(v)$ over the vertices. Since $L$ contains an odd
cycle of length at least nine, $H$ has at least $54$ edge labels.
A large hyperplane contains at most six of them, so no hyperplane
has size $n-1$. A coloop would have a hyperplane as its complement,
so there are no coloops.

At the vertex indexed by a stable set $I$, the only nonconstant
cyclic chain coordinate that can be nonzero is
$z_{((r-1,5))}=|I|$. It extends to $\sum_v x_v$ on the face.
Its range is $[0,\alpha(H)]$, where $\alpha(H)$ is the stability
number, since the empty set and a maximum stable set are feasible.
Theorem~\ref{thm:cycinc} now gives the first segment assertion.
For the Schubert image, even the hook coefficient is nonconstant.
Formula~\eqref{eq:pavingrow26} for the hook gives
\[
               \beta=C_{r,n}-\binom{r+3}{r-1}\sum_v x_v.
\]
This proves the second assertion, including rank two.
\end{proof}

\begin{corollary}\label{cor:linecomplexity}
For each fixed $r\ge2$ there are triples on arbitrarily large
$n$ for which the two bounds of Corollary~\ref{c-cor:mainxc}
hold and the entire minimal integral face maps onto a segment
under both maps in Theorem~\ref{thm:oneline}.
\end{corollary}
\begin{proof}
Apply the construction to the graphs $G_k$ of
Lemma~\ref{c-lem:corgraph}. The ground-set size is $O_r(k^2)$.
The same correlation polytope is a subface, so the lower bound is
$(3/2)^k-1$. The relaxed face is the fractional stable set polytope
of a graph with $O(n)$ vertices and edges.
\end{proof}

For $r\ge3$, Theorem~\ref{thm:colrec} recovers the entire averaged
paving point on this segment. All loss of information about the
labeled face therefore occurs at the averaging step. Once the
large hyperplanes have a common size, each invariant valuation on
the face is affine in their number. The chamber count at the end
of this section has this form, although the best lower bound
obtainable from flags depends on the labeled face.

\subsection{Nonnegative representations on a face}\label{c-sec:positive}

Fix a nonempty face $F$ of $\Pol$. An affine function $f$ on
$\aff F$ has a \emph{nonnegative flag representation on $F$}
if a single family of coefficients $c_\Cf\ge0$ satisfies
\begin{equation}\label{c-eq:certificate}
 f(\vf_M)=\sum_{\Cf\in\allfl}c_\Cf\,\vf_M(\Cf)
 \qquad(\vf_M\in F).
\end{equation}
It suffices to check these equalities at the vertices. Allowing
indicators of partial chains of flats of prescribed ranks gives
the same cone. Fix an order on $E$. Adjoin the empty flat and $E$
to a partial chain if either is missing. In each gap
with upper flat $Y$, pass from the current flat $X$ to the closure
of $X$ together with the first label of $Y\setminus X$.
A candidate complete flag refines the given chain greedily exactly
when, at each such step, the next flat contains that first label.
Indeed, the closure is then contained in the next flat and has the
same rank. This test depends only on the candidate flag and the
fixed order. Each matroid satisfying the partial tests has exactly
one such completion. Summing the corresponding flag indicators
therefore gives the partial-chain indicator.

\begin{proposition}\label{c-prop:dual}
Set $F^+=\aff(F)\cap\Relax$. An affine function $f$ on $\aff F$
has a nonnegative flag representation on $F$ if and only if
$f\ge0$ on $F^+$. Consequently, every nonnegative affine function
on $F$ admits such a representation exactly when $F=F^+$.
\end{proposition}
\begin{proof}
An identity on the vertices holds on $\aff F$. This proves necessity.
On $\aff F$ the only inequalities defining $F^+$ are coordinate nonnegativities.
Lemma~\ref{c-lem:affine} writes any affine function nonnegative on $F^+$ as a nonnegative
combination of the coordinates and the constant one. Equation~\eqref{eq:greedyunit}
supplies the constant. If $F^+$ strictly contains $F$, separation gives an affine
function nonnegative on $F$ and negative at a point of $F^+\setminus F$.
\end{proof}

For the triangle in Theorem~\ref{thm:triangle}, intersecting the
bipyramid with the plane $\sum_i x_i=1$ gives the triangle itself.
Here $F^+=F\subsetneq F'$, so every nonnegative affine function
on the triangle admits a nonnegative flag representation.

The construction in the proof of Theorem~\ref{main:three} gives
a single affine map $\phi$ for the auxiliary graph $H$ such that
\[
 F=\phi(\stab(H)),\qquad F'=\phi(\fracp(H)).
\]
Both graph polytopes contain the origin and every standard unit
vector, so their affine hulls coincide. Hence $\aff(F)=\aff(F')$ and
\[
 F^+=\aff(F')\cap\Relax=F',
\]
since $F'$ is a face of $\Relax$. Here we use both minimal faces for $H$,
which contain the respective subfaces for $G$.

\begin{theorem}\label{c-th:positive}
If the smallest face of $\Pol$ containing two matroid vertices
has dimension $c>0$, then every nonnegative affine function on
this face is a nonnegative linear combination of a fixed family
of $2c$ flag indicators.

For each fixed $r\ge2$, there are minimal faces $F$ determined by
triples as in Theorem~\ref{main:three} on arbitrarily large ground sets of
size $n$ with the following property. If a family of nonnegative
functions on the vertices of $F$ generates the restrictions of
all nonnegative affine functions on $F$ by nonnegative combinations,
then it has size at least $2^{\Omega(\sqrt n)}$.
\end{theorem}
\begin{proof}
On the cube use the $2c$ coordinates $t_i,1-t_i$ of Remark~\ref{rem:slacks}.
For an affine function subtract its minimum on the cube. Each positive coefficient
of $t_i$ now contributes that multiple of $t_i$, and each negative coefficient
contributes its absolute value times $1-t_i$. The nonnegative minimum can be restored
using $t_1+(1-t_1)$. On a singleton a single nonzero flag indicator suffices.

For the second assertion let $g=(g_1,\ldots,g_s)$ be such a
generating family and choose affine facet slacks $\ell_1,\ldots,\ell_m$ of $F$,
nonnegative on $F$. By assumption there is an $m\times s$ nonnegative matrix $A$
with $\ell(v)=A g(v)$ at each vertex $v$.
Then
\[
    x\in\aff F,\qquad \ell(x)=A t,\qquad t\in\R^s_{\ge0}
\]
is an extended formulation of $F$. It contains a lift of every vertex and projects
into $F$ by the facet inequalities. Thus $s\ge\xc(F)$, as in the slack factorization
of Yannakakis~\cite{Yan}. Apply Corollary~\ref{c-cor:mainxc}.
\end{proof}

\subsection{An exact gap for a Tutte evaluation}
We compute both the minimum number of bases and the best lower
bound certified by nonnegative flag coefficients on a single face.
Take $L=C_5$ in Lemma~\ref{c-lem:interior}. A uniformly chosen stable
pair in the pentagon contains each vertex with probability $2/5$.
The graph $H=K_3\times C_5$ has $15$ vertices, $30$ edges and degree four.
Its three color classes give three pairwise adjacent isomorphic matroids by Lemma~\ref{c-lem:star}.
Write $F,F'$ for their minimal faces. Here $n=r+28$.
Write $b(M)=T_M(1,1)$ for the number of bases and use the same letter for its affine
extension. Linearity follows by summing basis tests.

\begin{proposition}\label{c-prop:gap}
Let $\lambda_*$ be the largest $\lambda$ for which $b-\lambda$
admits a nonnegative flag representation on $F$. Then
\[
 \min_{z\in F} b(z)=\binom{r+28}{r}-6\binom{r+2}{r},
 \qquad
 \lambda_*=\binom{r+28}{r}-\frac{15}{2}\binom{r+2}{r}.
\]
\end{proposition}
\begin{proof}
Write $z(x)$ for the flag vector given by~\eqref{eq:packingmap}
with $\mathscr H=\Hyp_H$ and $x_{S_v}=x_v$. Each selected star
removes exactly $\binom{r+2}r$ bases, with no double counting.
The empty set and the singleton stable sets affinely span the
graph coordinates. Thus on the entire affine hull we have
\begin{equation}\label{c-eq:bases}
 b(z(x))=\binom{r+28}{r}-\binom{r+2}r\sum_{v\in V(H)} x_v .
\end{equation}
The largest stable set in $H$ has size six. Taking all three copies of a stable pair
in $C_5$ gives six vertices. For the upper bound, a proper three-coloring of $C_5$
gives an induced pentagon in $H$. The graph $H$ is vertex-transitive under permutations
of the three sheets and rotations of the pentagon. A uniform translate of that pentagon
contains each vertex with probability $5/15$. A stable set $I$ meets each translate
in at most two vertices, so $\abs I/3\le2$.

On $\fracp(H)$, summing the $30$ edge inequalities gives $4\sum_v x_v\le30$.
The vector $\tfrac12\one$ attains equality. Since $F^+=F'$,
Proposition~\ref{c-prop:dual} gives the claimed bound. More
explicitly, the difference between $b(z(x))$ and the certified
lower bound is
\[
 \frac14\binom{r+2}{r}
 \sum_{\{u,v\}\in E(H)}(1-x_u-x_v).
\]
Each summand is a flag coordinate by~\eqref{eq:packingmap}.
\end{proof}

\begin{figure}[htbp]
\centering
\begin{tikzpicture}[scale=.89, line cap=round]
\foreach \j in {0,...,4}{
   \pgfmathtruncatemacro{\nextj}{mod(\j+1,5)}
   \foreach \i in {0,...,2}{
     \coordinate (a\j\i) at (90-72*\j:{1.46+.58*\i});
   }
}
\foreach \j in {0,...,4}{
   \pgfmathtruncatemacro{\nextj}{mod(\j+1,5)}
   \foreach \i in {0,...,2}{
     \foreach \k in {0,...,2}{
       \ifnum\i=\k\relax\else\draw[ink!55,thin] (a\j\i)--(a\nextj\k);\fi
     }
   }
}
\foreach \j in {0,...,4}{
  \foreach \i/\col in {0/teal,1/ochre,2/ink}{
    \filldraw[draw=white,fill=\col,line width=.6pt] (a\j\i) circle (3.6pt);
    \ifnum\j=0 \draw[ink,thick] (a\j\i) circle (5.4pt);\fi
    \ifnum\j=2 \draw[ink,thick] (a\j\i) circle (5.4pt);\fi
  }
  \node[font=\small] at (90-72*\j:3.08) {$\j$};
}
\node[anchor=west,align=left,text width=6.5cm,inner sep=0pt] at (3.8,.15) {
 \small Each color class contains five vertices.\\[4pt]
 The six circled vertices form a maximum stable set.\\[9pt]
 \begin{tabular}{@{}crrr@{}}
 \toprule
 Rank & Labels & Actual & Flag bound\\
 \midrule
 $2$ & $30$ & $399$ & $390$\\
 $3$ & $31$ & $4435$ & $4420$\\
 \bottomrule
 \end{tabular}
};
\end{tikzpicture}
\caption{The graph $K_3\times C_5$ and the two lower bounds on the number of bases.
The numbers at the five positions are the vertices of $C_5$.
The bounds refer to the entire minimal face, including stable sets other than the three defining classes.}
\label{c-fig:pent}
\end{figure}

\subsection{Chambers of a rational arrangement}\label{c-sec:chamber}
The same face gives a gap for the number of chambers, a different evaluation of
the Tutte polynomial. In rank three replace each normal vector in the construction
by its orthogonal plane in $\R^3$. The result is a central arrangement of $31$
distinct planes. We give a concrete realization to specify the class precisely.

\begin{corollary}\label{c-cor:chambers}
For the rank-three face of Figure~\ref{c-fig:pent}, the minimum chamber count is $860$.
The largest lower bound on this count with a nonnegative flag representation on the
same face is $842$.
\end{corollary}
\begin{proof}
Identify the edge labels with $0,\ldots,29$ and use $(0,0,1)$ for the core label.
Partition the edge labels into the selected stars and the remaining singletons.
Let $d_j$ be the least label of the class of $j$. Use the normal vectors
\[
          a_j=(1,d_j,64^j),\qquad 0\le j\le29 .
\]
A triple containing the core is dependent exactly when the two other labels have
the same $d_j$. For three edge labels the determinant is a sum of three distinct
powers of 64 with coefficients equal, up to sign, to differences of the $d_j$.
Unless all coefficients vanish, the largest power with a nonzero coefficient
dominates all smaller terms, since each coefficient has absolute value at most 29.
Thus the only rank-two flats of size greater than two are the selected five-element blocks.

Let $I$ index the selected stars. Insert the core plane first and
then the edge planes in order. A new plane cut by $k\ge1$ distinct
lines through the origin creates $2k$ chambers. Each sector splits
the old chamber containing it, and two sectors cannot lie in the
same old chamber since its intersection with the new plane is
convex. In the plane normal to $a_j$, the core gives one line.
The determinant test gives one further distinct line for each
earlier label $i$ with $d_i\ne d_j$. Each selected star accounts
for $\binom42$ pairs with equal $d_i$. Hence the chamber count is
\[
  2+2\left(30+\binom{30}{2}-\binom42|I|\right)=932-12|I|.
\]
We can also see directly the specialization $T_M(2,0)$ of the chamber formula
of Zaslavsky~\cite{Zaslavsky}. For a nonempty ground set the alternating sum over all
subsets vanishes. Thus in rank three the subset formula for $T_M(2,0)$ is twice
the sum of $(-1)^{|S|}$ over sets of even rank. The empty set contributes one.
In a simple matroid, a rank-two flat of size $q$ contributes
$\sum_{j=2}^q(-1)^j\binom qj=q-1$, since each subset of size at least two
in it spans it. Starting with $\binom{31}2$ pairs, each five-point line
replaces ten contributions of one by a contribution of four.
This gives $2(1+\binom{31}2-6|I|)=932-12|I|$ as above. The extension is the affine
function $932-12\sum_v x_v$ on our face. The two maxima of $\sum_v x_v$ are
$6$ and $15/2$ by Proposition~\ref{c-prop:gap}. Proposition~\ref{c-prop:dual}
gives the stated bounds.
\end{proof}

To count the matroids on this face, group the vertices of
$K_3\times C_5$ into five columns by
their pentagon coordinate. If two adjacent columns are both occupied by a
stable set, each is a singleton and the two selected colors agree.
A run of $j\ge2$ occupied columns thus has generating polynomial $3t^j$,
where $t$ marks the size of the stable set. An isolated occupied column gives
$w=(1+t)^3-1$. For two occupied columns there are five adjacent and five
nonadjacent pairs. For three there are five triples in a run and five consisting
of a pair and an isolated column. Grouping by the number of occupied columns gives
\[
 1+5w+(15t^2+5w^2)+(15t^3+15t^2w)+15t^4+3t^5 .
\]
At $t=1$ this is $434$. Each stable set gives a distinct matroid by the
invertible coordinates of Theorem~\ref{thm:packingface}.

The hook coefficient gives a second expression for the chamber
count. In the notation of Section~\ref{sec:column}, each large
hyperplane has size five and
$\beta=\binom{29}{2}-\binom42|I|=406-6|I|$.
Thus the chamber count equals $2\beta+120$ throughout the face.

The coefficient of $t^6$ in the counting polynomial is five.
Thus exactly five of the $434$ matroids attain the minimum of
$860$ chambers. Each of the three defining matroids has five
selected stars and hence $872$ chambers. Only the relaxation
attains the bound $842$.

\majorpart{Extremal cyclic flat counts}{sec:cyclic}{sec:fixed}{%
In the Johnson graph, each
circuit-hyperplane is an isolated vertex of the subgraph induced by
the nonbases. A largest stable set gives both a cube of maximum
dimension and a matroid with many cyclic flats. How much can the
other cyclic flats contribute?}

\section{The maximum with unrestricted rank}\label{sec:cyclic}

Theorem~\ref{cor:uniform} counts the components of the comparability
graph on the nonempty proper cyclic flats. The number of vertices
of this graph leads to a question of Bonin and de Mier~\cite[Problem~6.2]{BdM}.
How many cyclic flats, including the end flats when cyclic, can a
matroid on $n$ elements have? Hampe~\cite[\S6.2]{Hampe} related
this question to optimization on the flag polytope.
Corollary~\ref{cor:threevalues} connects the packing number to
both the maximum cube dimension and the volume deficit.

We first use random maximal chains in the Boolean lattice to count
cyclic flats across all ranks. Deleting two elements from a cyclic
flat, when possible without lowering its rank, allows us to bound
the contribution from flats other than circuit-hyperplanes.
At fixed rank, contractions give sharper bounds
(Section~\ref{sec:fixed}).

\subsection{The objective and its rank layers}
Write $\mathcal Z(M)$ for the set of all cyclic flats of $M$.
The inclusion--exclusion argument of Theorem~\ref{thm:cycinc} for chains of length one
also applies to $X=\varnothing$ and $X=E$.
For any $X\subseteq E$, the indicator of $X\in\mathcal Z(M)$ is
\begin{equation}\label{eq:ztest}
 \sum_{B\subseteq X,\ A\subseteq E\setminus X}
 (-1)^{|A|+|B|}
 \ind\{\rho(X\setminus B)=\rho(X)-|B|,\quad \rho(X\cup A)=\rho(X)\}.
\end{equation}
The first equality holds exactly when every element of $B$ is a
coloop of $M|X$. Indeed, if deleting $B$ lowers the rank by $|B|$,
each deletion must lower it by one in every ordering of $B$.
Conversely, every basis contains all the coloops. The second equality
holds exactly when $A\subseteq\cl(X)\setminus X$. Thus the sum
in~\eqref{eq:ztest} is one precisely when $M|X$ has no coloops and
$X$ is closed, and zero otherwise.
Each summand involves only the ranks along
$X\setminus B\subseteq X\subseteq X\cup A$.
By Lemma~\ref{lem:coords}, summing over $X$ gives the linear
objective $|\mathcal Z(M)|$ on the labeled polytope. Invariance
under relabeling gives the same objective on the averaged polytope.

The dual rank formula $\rho^*(X)=|X|-r+\rho(E\setminus X)$
shows that $X$ is cyclic in $M^*$ exactly when $E\setminus X$ is
a flat of $M$. Applying this in both directions gives
$z_{n,r}=z_{n,n-r}$.

If $F$ is a rank-$j$ cyclic flat, then $M|F$ has at least $j+1$
bases. Fix a basis $B$. For each $e\in B$, the set $F\setminus\{e\}$
still has rank $j$, so $B\setminus\{e\}$ extends to a basis missing
$e$. These $j$ new bases are distinct since they omit different
elements of $B$. Each basis spans a unique flat, so there are at
most $\binom nj/(j+1)$ cyclic flats of rank $j$. Since the only
flat of rank $r$ is $E$, we obtain
\begin{equation}\label{eq:zlayer}
 z_{n,r}\le 1+\sum_{j=0}^{r-1}\frac{\binom nj}{j+1}.
\end{equation}

For a lower bound, let $2\le r\le n-2$ and label $E$ by the
residues modulo $n$. A single exchange changes the sum of the
labels modulo $n$, so each sum class is stable in $J(n,r)$.
Remove a largest class, of size at least $\binom nr/n$, from the
bases of $U_{r,n}$. By Theorem~\ref{thm:max}, every removed set is
a circuit-hyperplane. For each label, the $r$-sets containing it
include two adjacent ones, as do the $r$-sets avoiding it. Thus
each label belongs to some basis and is absent from another.
Both $\varnothing$ and $E$ are cyclic flats, giving
\begin{equation}\label{eq:zres}
 z_{n,r}\ge 2+\binom nr/n.
\end{equation}
This is the Graham--Sloane construction~\cite{GS80}, applied to
cyclic flats by Bonin~\cite{BoninZ}.

Suppose $r=k=o(n)$ and $k\ge2$. In the sum in~\eqref{eq:zlayer}
the ratio of the term at $j-1$ to that at $j$ is
$(j+1)/(n-j+1)\le k/(n-k+2)$. The last term is
$\binom nk/(n-k+1)$, so the sum exceeds it by a relative
$O(k/n)$. Combining this estimate with~\eqref{eq:zres} and
using duality gives
\[
 z_{n,r}=(1+O(k/n))\binom nk/n,\qquad
                   2\le k=\min(r,n-r)=o(n).
\]

Near the middle rank the ratio of successive terms can approach
one. A bound that sums over several sizes at once is then more
effective.

\subsection{A chain estimate across ranks}
Bonin~\cite[Theorem~3.1]{BoninZ} proved $z_n\le 2^{n+1}/(n+2)$.
The set-difference theorem of Leader and Long~\cite[Theorem~1.2]{LeaderLong}
already gives the order of growth in the next proposition.
Indeed, two cyclic flats cannot satisfy $|Z\setminus Z'|=1$.
Deleting the exceptional element would leave a subset of $Z'$
spanning $Z$, contrary to flatness of $Z'$. We give an explicit
finite bound by counting prefixes of a random permutation.

\begin{proposition}\label{prop:shadow}
Put $N=n+1$ and $B_n=\binom n{\lfloor n/2\rfloor}$. For $n\ge4$,
\[
 2+\frac{B_n}{n}\ \le z_n\le\
 1+\frac{B_{n+1}}{n+1}+\frac{52\,2^{n+1}}{(n+1)^2}.
\]
In particular $z_n=\Theta(2^n/n^{3/2})$. The ratio of these upper and lower
bounds is at most $2+O(n^{-1/2})$.
\end{proposition}
\begin{proof}
For the lower bound take $r=\lfloor n/2\rfloor$ in~\eqref{eq:zres}.

Order the ground set uniformly at random and let $S_i$ consist of
the first $i$ labels. For $1\le k\le n$, let $H_k$ be the event
that $S_{k-1}=Z\setminus\{e\}$ for a cyclic flat $Z$ of size $k$
and some $e\in Z$. Since $\cl(S_{k-1})=Z$, the set $S_{k-1}$
determines both $Z$ and $e$. If $a_k$ counts the cyclic flats
of size $k$, there are $k a_k$ such sets. Thus $p_k=\Pr(H_k)$
satisfies
\[
 p_k=\frac{k a_k}{\binom n{k-1}}=\frac{N a_k}{\binom Nk}.
\]

Fix a realization of $S_{k-1}$ for which $H_k$ holds. The remaining
$N-k$ labels are uniformly ordered. For $k\le b\le n$, the
conditional probability of $\bigcup_{i=k+1}^b H_i$ is at most
\begin{equation}\label{eq:repeat}
                       \frac{2(b-k)}{N-k}.
\end{equation}
Indeed $e$ occurs by position $b-1$ with probability $(b-k)/(N-k)$.
For $1\le j\le b-k$, suppose $H_{k+j}$ occurs and
$e\notin S_{k+j-1}$. The closure of $S_{k+j-1}$ contains $Z$,
so its only missing label must be $e$. Consequently the next $j$
labels form a set $T\subseteq E\setminus Z$ with $Z\cup T$ cyclic
and flat.

Two such sets $T$ cannot share a $(j-1)$-subset $S$, since the
closure of $Z\cup S$ would recover both flats. There are at most
$\binom{N-k-1}{j-1}/j$ choices for $T$. Conditional only on the
fixed prefix, $S_{k+j-1}\setminus S_{k-1}$ is uniform among all
$\binom{N-k}{j}$ possible $j$-sets. The probability of $H_{k+j}$
with $e$ still absent is therefore at most $1/(N-k)$. Adding
these bounds and the probability that $e$ appears by position
$b-1$ proves~\eqref{eq:repeat}.

For a consecutive interval $I$ of length $L$ in $1\le k\le 3N/4$ we claim
\[
                       \sum_{k\in I}p_k\le1+48(L-1)/N .
\]
For $L-1\le N/16$, put $\theta=8(L-1)/N\le1/2$.
Since $N-k\ge N/4$ for $k\in I$, \eqref{eq:repeat} with
$b=\max I$ gives
\[
 \Pr\left(H_k\cap\bigcap_{\substack{i\in I\\i>k}} H_i^c\right)
 \ge(1-\theta)p_k .
\]
These events are disjoint as $k$ varies. Summing gives
$\sum_{k\in I}p_k\le (1-\theta)^{-1}\le1+2\theta$.
For $L-1>N/16$, split $I$ into consecutive blocks of length
$\lfloor N/16\rfloor+1$ and a possible shorter final block.
There are at most $1+16(L-1)/N$ blocks, each contributing at most
two. Their total is at most $2+32(L-1)/N\le1+48(L-1)/N$.

For $0<t\le B_N$, the set
$I_t=\{k:1\le k\le3N/4,\ \binom Nk\ge t\}$ is an interval by
unimodality. Since $\int_0^{B_N}|I_t|\,dt\le 2^N$, integration gives
\[
 \sum_{1\le k\le3N/4}\binom Nk p_k
 =\int_0^{B_N}\sum_{k\in I_t}p_k\,dt
 \le B_N+48\,2^N/N .
\]
For $k>3N/4$ use $p_k\le1$. Chebyshev's inequality for a
$\operatorname{Bin}(N,1/2)$ variable bounds this tail by
$2^N(N/4)/(N/4)^2=4\,2^N/N$. Dividing by $N$ counts all
nonempty cyclic flats. Adding at most one for the empty set proves
the upper bound. The asymptotic statements follow from
$B_n\sim 2^n\sqrt{2/(\pi n)}$ and $B_{n+1}\le 2B_n$.
\end{proof}

\subsection{The unrestricted maximum for almost all ground-set sizes}\label{sec:mostorders}

For $n\ge4$ write
\[
  A(n)=\max_{2\le j\le n-2}\alpha(J(n,j)),\qquad
  u_n=\frac{nz_n}{B_n},\qquad v_n=\frac{nA(n)}{B_n},
  \quad B_n=\binom n{\lfloor n/2\rfloor}.
\]
Recall that $\alpha(J(n,j))=A_j(n)$ is the largest size of
a family of $j$-sets in which no two differ by a single exchange.
In rank $r$, each circuit-hyperplane contributes to the length-one
coordinate of size $r$ and rank $r-1$ in Theorem~\ref{thm:cycinc}.
Two circuit-hyperplanes cannot share an $(r-1)$-set, which would
be independent and span both. Conversely, deleting any stable
family from the bases of $U_{r,n}$ gives a sparse paving matroid.
For $2\le r\le n-2$, the nonempty proper cyclic flats of a sparse
paving matroid are exactly its circuit-hyperplanes. Indeed, paving
forces such a flat to have at least $r$ elements, and dual paving
forces its complement to have at least $n-r$.
Thus $2+A(n)$ is the largest cyclic-flat count among sparse paving
matroids in this rank range.

\begin{theorem}[The asymptotic maximum for almost all $n$]\label{thm:mostorders}
Fix $0<\theta<1$. For all sufficiently large $N$, the following
bounds hold for all but $O_\theta(N^\theta)$ integers $n\in[N,2N]$.
\begin{equation}\label{eq:mostorders}
       2+A(n)\le z_n\le
       2+A(n)+O_\theta\!\left(\frac{B_n}{n\log n}\right).
\end{equation}
For each such $n$, every matroid attaining $z_n$ has all its
circuits and cocircuits of size at least
$\lfloor\theta\log_2 N\rfloor$. In each of these matroids all but
an $O_\theta(1/\log n)$ fraction of the cyclic flats are
circuit-hyperplanes. In particular
\[
        \limsup u_n=\limsup v_n,\qquad
        \liminf u_n=\liminf v_n.
\]
\end{theorem}

A cocircuit is a circuit of the dual. We first bound the number of
cyclic flats other than circuit-hyperplanes when all circuits and
cocircuits are large. A short circuit or cocircuit, on the other hand,
forces a drop in $u_n$ if the matroid attains $z_n$.

\begin{lemma}\label{lem:twolabel}
Suppose every circuit and cocircuit of $M$ has size at least $g$,
with $3\le g\le n$. For all sufficiently large $n$, the number
of nonempty proper cyclic flats that are not circuit-hyperplanes
is at most
\begin{equation}\label{eq:twolabel}
           \frac{24B_n}{ng}+2^{n+1}\exp(-n/2048).
\end{equation}
\end{lemma}
\begin{proof}
First count cyclic flats $F$ of nullity $|F|-\rho(F)\ge2$.
Write $k=|F|$. The dual $K=(M|F)^*$ is loopless because $F$
is cyclic, and its rank is the nullity of $F$. Each parallel class
$P$ of $K$ is therefore a proper flat. Its complement in $F$ is
a nonempty cyclic set of $M|F$, so it contains a circuit of $M$.
Consequently $k-|P|\ge g$. Each pair of elements in different
parallel classes is independent in $K$, so deleting the pair from
$F$ leaves a spanning set. The number of such pairs is
\[
        \frac12\sum_{P}|P|(k-|P|)\ge\frac{kg}{2}.
\]
The closure of each remaining $(k-2)$-set recovers $F$, and
the two missing labels then recover the pair. Thus all the
$(k-2)$-sets counted in this way are distinct.

Let $I$ be the integers in $[n/2-n/64,n/2+n/64]$.
For a uniform random permutation of $E$, denote by $S_i$ the
set of its first $i$ labels. Let $H'_k$ be the event that
$S_{k-2}$ is one of the spanning sets just counted.
If $p'_k=\Pr(H'_k)$ and $a_k'$ counts cyclic flats of size $k$
and nullity at least two, then
\[
                  p_k'\ge\frac{kg\,a_k'}{2\binom n{k-2}} .
\]

We show that $\sum_{k\in I}p_k'\le2$. Fix a realization of
$S_{k-2}$ for which $H'_k$ holds. This fixes its closure $F$
and the two missing labels. Put $L=\max I-k$. The probability
that at least one of these two labels occurs in the next $L$
positions is at most $2L/(n-k+2)$.

For $1\le j\le L$, suppose that $H'_{k+j}$ occurs with both
labels still absent. The new closure contains $F$, so the two
missing labels are the original ones. The next $j$ labels form
a set $T\subseteq E\setminus F$ with $F\cup T$ cyclic and flat.
As in the proof of~\eqref{eq:repeat}, distinct choices for $T$
cannot share a $(j-1)$-subset. Among all extensions of the fixed
prefix by $j$ labels, the proportion satisfying both conditions
is therefore at most
\[
  \frac{\binom{n-k}{j-1}}{j\binom{n-k+2}{j}}
    =\frac{n-k+2-j}{(n-k+2)(n-k+1)}
    \le\frac1{n-k+2}.
\]
Thus the conditional probability of $\bigcup_{i\in I,\,i>k}H'_i$
is at most $3L/(n-k+2)<1/2$, since $L\le n/32$ and
$n-k\ge31n/64$. The probability that $H'_k$ occurs and no
$H'_i$ with $i\in I$, $i>k$, occurs is at least $p_k'/2$.
These events are disjoint, proving the claim.

Since $k\ge n/3$,
\[
 \sum_{k\in I} a_k'\le\frac{6B_n}{ng}\sum_{k\in I}p_k'
 \le \frac{12B_n}{ng}.
\]

By duality the same bound holds for cyclic flats $F$ with
$|F|\in I$ and corank $r-\rho(F)\ge2$. Indeed, $E\setminus F$
is cyclic and flat in $M^*$, its size belongs to $I$, and its
nullity in $M^*$ is $r-\rho(F)$. A nonempty proper cyclic flat
has positive nullity and corank. If both are one, it is a
circuit-hyperplane.

It remains to count subsets whose sizes lie outside $I$.
For the size $X$ of a uniformly random subset,
$\mathbb E e^{t(X-n/2)}=\cosh(t/2)^n\le e^{nt^2/8}$.
Taking $t=1/16$ in Markov's inequality gives
$\Pr(X-n/2>n/64)\le e^{-n/2048}$. Symmetry gives the other tail,
so at most $2^{n+1}e^{-n/2048}$ subsets have size outside $I$.
This proves~\eqref{eq:twolabel}.
\end{proof}

\begin{lemma}\label{lem:trace26}
If $M$ has a circuit or cocircuit of size $c<n$ then
\begin{equation}\label{eq:trace26}
          |\mathcal Z(M)|\le(2^c-c)\,z_{n-c}.
\end{equation}
For every $n\ge2$ we also have $z_n\le2z_{n-1}$.
\end{lemma}
\begin{proof}
Fix $C\subseteq E$ and group cyclic flats $F$ by $T=F\cap C$.
Within each group $F\mapsto F\setminus C$ is injective.
Its image consists of cyclic flats of $M'=(M/T)\setminus(C\setminus T)$.
Indeed, $F\setminus T$ is a flat after contracting $T$ and remains
one after deleting elements outside it. For $e\in F\setminus C$,
\[
 \rho_{M'}((F\setminus C)\setminus\{e\})
 =\rho_M(F\setminus\{e\})-\rho_M(T)
 =\rho_M(F)-\rho_M(T)=\rho_{M'}(F\setminus C).
\]
Taking $C$ to be a singleton proves $z_n\le2z_{n-1}$.
If $C$ is a circuit, a flat containing $c-1$ of its elements
contains them all. This excludes $c$ of the $2^c$ possible
intersections $T$. Apply duality when $C$ is a cocircuit.
\end{proof}

\begin{proof}[Proof of Theorem~\ref{thm:mostorders}]
Put $w_m=\log u_m$ for $m\ge4$. Proposition~\ref{prop:shadow}
bounds $w_m$ above and below by absolute constants. For $m\ge5$,
$2B_{m-1}/B_m$ is $1$ for even $m$ and $1+1/m$ for odd $m$.
Lemma~\ref{lem:trace26} therefore gives
\[
 w_m-w_{m-1}
 \le\log\!\left(\frac{m}{m-1}\frac{2B_{m-1}}{B_m}\right)
 \le\frac{2}{m-1}.
\]
In particular on $[\lfloor N/2\rfloor,2N]$ the total positive
variation is bounded by an absolute constant. By telescoping, the
total negative variation is also bounded.

Let $g=\lfloor\theta\log_2 N\rfloor$ and $\delta=g/2^g$, with
$N$ large enough that $g\ge3$. Call $n\in[N,2N]$ exceptional if
some maximizer has a circuit or cocircuit of size less than $g$.
For each exceptional $n$ choose one such circuit or cocircuit and
write $c$ for its size. Since $c/2^c\ge\delta$,~\eqref{eq:trace26}
and the preceding bounds on the binomial ratios give
\[
 w_n-w_{n-c}
 \le \log(1-c/2^c)+\sum_{j=n-c+1}^n\frac{2}{j-1}
 \le -\delta+O(g/N)\le-\delta/2 .
\]
Indeed $(g/N)/\delta=2^g/N\le N^{\theta-1}=o(1)$.
The negative increments of $w$ from $n-c$ to $n$ thus have total
magnitude at least $\delta/2$. An increment occurs in at most
$g$ of these sums, one per possible right endpoint. Since all the
intervals lie in $[\lfloor N/2\rfloor,2N]$, the bound on total
negative variation gives $O(g/\delta)=O(2^g)=O(N^\theta)$
exceptional orders.

At every remaining order, each maximizer has rank and corank at
least two, since a matroid of rank at most one on $n\ge2$ elements
has a circuit of size at most two. There are at most $A(n)$
circuit-hyperplanes. Lemma~\ref{lem:twolabel} bounds the number
of other nonempty proper cyclic flats by $O_\theta(B_n/(n\log n))$,
using $g\asymp_\theta\log n$ and $B_n\asymp 2^n/\sqrt n$.
Allowing for the two end flats proves~\eqref{eq:mostorders}.
Since $A(n)\ge B_n/n$ by the residue construction, the error is
$O_\theta(A(n)/\log n)$ and the claimed fraction follows.

To compare the limits, split a maximum stable family on $m$
labels according to membership of a fixed label and then remove it.
Each part remains stable in its own layer of the Boolean lattice
on $m-1$ labels. A layer of rank one or corank one contributes
at most one, so $A(m)\le2A(m-1)$ for $m\ge5$. Thus $\log v_m$
satisfies the same upper increment bound as $w_m$.

For each large $n$, choose a nonexceptional $a\le n$ in
$[\lceil n/2\rceil,2\lceil n/2\rceil]$ and a nonexceptional
$b\ge n$ in $[n,2n]$, taking each as close to $n$ as possible.
The exception bound gives $b-a=O_\theta(n^\theta)$. The sums of
the upper increment bounds over these distances are $o(1)$.
As $u_m$ and $v_m$ are bounded and $u_m-v_m=o(1)$ at the
chosen orders, we obtain
\[
         u_n\le u_a+o(1)=v_a+o(1),\qquad
         v_n\ge v_b-o(1)=u_b-o(1).
\]
The first inequality gives $\limsup u_n\le\limsup v_n$, and
the second gives $\liminf v_n\ge\liminf u_n$. The reverse
inequalities follow from $v_n\le u_n$.
\end{proof}

\begin{corollary}\label{cor:central26}
Outside the same exceptional orders, every maximizing rank satisfies
\[
       |r-n/2|\le \left(\sqrt{(\log 2)/2}+o(1)\right)\sqrt n.
\]
\end{corollary}
\begin{proof}
The circuit-hyperplanes alone number at least $(1-o(1))B_n/n$.
Counting their $(r-1)$-subsets, and doing the same for complements,
bounds their number by $\binom nr/(\max(r,n-r)+1)$. Hence
$\binom nr/B_n\ge1/2-o(1)$. At distance $t\sqrt n+O(1)$
from the center for fixed $t>0$, the ratio tends to $e^{-2t^2}$
by Stirling's formula. Unimodality proves the bound.
\end{proof}

The estimates above locate the rank of an extremal matroid near
$n/2$. At fixed rank a different issue arises. Parallel classes
may contribute more cyclic flats than a maximum packing does.

\section{Fixed ranks and packings}\label{sec:fixed}

\subsection{The rank-three calculation}\label{sec:rankthreecalc}
Recall that $D(n)$ is the maximum size of a triple packing on
$n$ points, or equivalently the independence number of $J(n,3)$.
For $n\ge5$, Theorem~\ref{thm:max} also identifies $D(n)$ as the
maximum dimension of a face $C(M,N)$ in rank three.

\begin{lemma}\label{lem:triplelift}
For $n\ge5$, $D(n)\ge D(n-1)+1$. For $n\ge3$, $D(n)\ge(n-1)(n-2)/6$.
\end{lemma}
\begin{proof}
Take a maximum packing on $n-1$ points. If some pair is uncovered,
add the triple formed by that pair and the new point $p$.
Otherwise choose a triple $abc$ outside the packing. Such a triple
exists because there are at least four old points and each pair is
used only once. The blocks covering its pairs have the form
$abx,bcy,caz$, where $x,y,z$ are distinct and lie outside $\{a,b,c\}$.
Replace those three blocks by
\[
             abc,\quad pax,\quad pby,\quad pcz .
\]
The deleted blocks free all the old pairs used here, and the six
pairs through $p$ are distinct. This proves the first inequality.
For the second, group the triples by their sums modulo $n$ as
in~\eqref{eq:zres}. A largest group has size at least
$\binom n3/n=(n-1)(n-2)/6$.
\end{proof}

\begin{proof}[Proof of the rank-three assertion in Theorem~\ref{main:cyclic}]
Removing loops preserves the cyclic-flat count, since adjoining
them to every cyclic flat of the deletion gives the inverse map.
Simplify the resulting matroid to $m$ points. Let $T$ consist
of the points representing nonsingleton parallel classes, put
$t=|T|$ and let $h=\lfloor n/2\rfloor$. Then $m+t\le n$ and
$t\le h$.

The points of $T$ correspond to the $t$ cyclic flats of rank one.
A line of the simplification lifts to a cyclic flat if and only
if it contains at least three points or consists of two points
of $T$. In the first case, deleting any one label leaves at least
two distinct points. On a two-point line this holds precisely
when both parallel classes have size at least two.

Let $b$ count lines with at least three points and $a$ count
two-point lines contained in $T$. Choosing a triple on each longer
line gives a packing. Distinct lines use disjoint sets of pairs,
so
\[
 b\le D(m),\qquad 3b+a\le\binom m2,\qquad a\le\binom t2 .
\]
Thus $t+a+b$ counts the cyclic flats of ranks one and two.
For $t=0$ it is at most $D(n)$, and for $t=1$ it is at most
$1+D(n-1)\le D(n)$ by Lemma~\ref{lem:triplelift}.

If $t=h$, then $m\le h+1$, so at most one point lies outside $T$.
Each line lifting to a cyclic flat contains a distinct pair of
points of $T$. Hence
$t+a+b\le h+\binom h2=\binom{h+1}2$.
For $2\le t\le h-1$, combine $3b+a\le\binom m2$ with
$a\le\binom t2$ to get
\[
 t+a+b\le f_n(t):=t+\tfrac13\left(\binom{n-t}2+2\binom t2\right).
\]
Convexity reduces the estimate to the endpoints.
At $t=h-1$ the value is at most
$f_{2h+1}(h-1)=\binom{h+1}2$. At $t=2$ it is
$((n-2)(n-3)+16)/6$, at most $(n-1)(n-2)/6\le D(n)$ for $n\ge10$.
For $n=6,7,8,9$ the values at $2$ are $28/6,36/6,46/6,58/6$,
respectively, each at most $\binom{h+1}2$. There is at most one
cyclic flat of each of ranks zero and three, proving the upper bound.

Removing a maximum triple packing from the bases of $U_{3,n}$
gives $2+D(n)$ cyclic flats by the sparse paving construction.
For the other lower bound, replace each point of $U_{3,h}$ by a
parallel pair, enlarging one pair to a triple when $n$ is odd.
All $h$ points and all $\binom h2$ lines lift to cyclic flats, and
both end flats are cyclic. This gives $2+\binom{h+1}2$. Duality
gives the same maximum in corank three.
\end{proof}

\subsection{Evaluating the packing term}
The formula of Sch\"onheim and Spencer~\cite{Schonheim,Spencer}
makes the rank-three maximum in Theorem~\ref{main:cyclic} explicit.
We give a construction using the three layers of Bose and Skolem and
the five-point modification in~\cite[Sections 1.2--1.4 and 4.2]{Design}.

\begin{lemma}\label{lem:packingexact}
For $n\ge6$ the largest size of a triple packing is
\[
 D(n)=\left\lfloor\frac n3\left\lfloor\frac{n-1}{2}\right\rfloor\right\rfloor
          -\ind\{n\equiv5\pmod 6\}.
\]
\end{lemma}
\begin{proof}
In a packing by edge-disjoint triangles of the complete graph,
each vertex belongs to at most $\lfloor(n-1)/2\rfloor$ triangles.
Counting vertex--triangle incidences and dividing by three gives
the rounded upper bound. For $n\equiv5\pmod6$, attaining this bound
would leave a single edge uncovered, yet every vertex has even
degree in the uncovered graph. It therefore suffices to construct
packings with the following numbers of uncovered edges.
\[
\begin{array}{c|cccc}
 n\bmod 6 & 1,3 & 0,2 & 4 & 5\\ \hline
 \text{uncovered edges} & 0 & n/2 & (n+2)/2 & 4 .
\end{array}
\]

Use three copies of a set $Q$, writing $x_i$ for the copy of $x$
in layer $i\in\Z/3\Z$. For each $i$ choose a symmetric function
$f_i:Q^2\to Q$ that is bijective in each argument with the other
fixed. For each unordered pair of distinct $x,y\in Q$ take the
triangle
\[
                     \{x_i,y_i,f_i(x,y)_{i+1}\}.
\]
This covers every within-layer edge once. At $x_i$ the values
$f_i(x,y)$ for $y\ne x$ exhaust $Q\setminus\{f_i(x,x)\}$ without
repetition. Hence the only uncovered edges between layers $i$ and
$i+1$ are $x_i f_i(x,x)_{i+1}$.

For $n=6a+3$ take $Q=\Z/(2a+1)\Z$ and $f_i(x,y)=(x+y)/2$ in each layer.
The uncovered edges are the vertical triangles, which we add.
For $n=6a+1$ take $Q=\Z/(2a)\Z$ and add a point $\infty$.
On the residues $0,\ldots,2a-1$ use the permutation
$\sigma(2j)=j,\ \sigma(2j+1)=a+j$ for $0\le j<a$.
Set $f_i(x,y)=\sigma(x+y)$, reducing the sum modulo $2a$ first.
For $0\le x<a$ both $f_i(x,x)$ and $f_i(x+a,x+a)$ equal $x$.
Thus the uncovered edges among the three layers form the vertical
triangles on the first $a$ residues and the perfect matching
$(x+a)_i x_{i+1}$ over all $0\le x<a$ and $i\in\Z/3\Z$.
Add the triangles and join each matching edge to $\infty$.
For $n\equiv0,2\pmod6$ delete one point and its incident triangles
from the full design on $n+1$ vertices. The uncovered edges form
a perfect matching.

For $n=6a+5$, use the midpoint rule on $2a+1$ residues. In layer
two only, compose the midpoint with a permutation fixing zero and
cycling the $2a$ nonzero residues. Following the uncovered edges
around the three layers once applies this permutation. They thus
form a triangle on the three copies of zero and a cycle of length
$6a$. Add two points $p,q'$. Join alternate edges of the cycle to
$p$ and the remaining edges to $q'$. The uncovered graph is now
the complete graph on the three copies of zero and the two new points.
Two triangles sharing just one vertex leave four edges uncovered.

For $n=6a+4$, use only $p$ and its alternating matching. This
leaves the other matching of $3a$ edges and the complete graph
on $p$ and the three copies of zero. One further triangle leaves
$3a+3=(n+2)/2$ uncovered edges.
\end{proof}

At $n=6$ a maximum triple packing gives six cyclic flats, whereas
three parallel pairs give eight. At $n=7$ the seven triples of a
maximum packing give nine cyclic flats, one more than the parallel
construction. For simple rank-three matroids, $t=0$ in the upper
bound, so the maximum is $2+D(n)$ for every $n\ge6$.

\subsection{Contraction bounds beyond rank three}\label{sec:rankhigher}

Recall that $\mathcal Z^\circ(M)$ excludes $\varnothing$ and $E$.
For each $i$ put
\[
 a_i(M)=|\{F\in\mathcal Z^\circ(M):\rho(F)=i\}|.
\]
In particular $a_0(M)=1$ if the loop set is nonempty and proper,
and $a_0(M)=0$ otherwise. Removing loops preserves the total
number of cyclic flats and the counts in all positive ranks
strictly below $\rho(E)$. Define
\[
 J_3(m)=D(m),\qquad
 J_j(m)=\left\lfloor\frac{m}{j}J_{j-1}(m-1)\right\rfloor\quad(j\ge4).
\]
In a family of $r$-sets with no repeated $(r-1)$-set, the blocks
through any one point give, after its removal, a family of
$(r-1)$-sets with no repeated $(r-2)$-set. Counting incidences
therefore bounds the packing size by $J_r(m)$ for $r\ge3$.
We will use contractions to obtain the same bound on the number
of nonempty proper cyclic flats in sufficiently large matroids of
fixed rank.

\subsubsection*{An identity with a correction for one-element extensions}
Let $M$ be loopless of rank $j\ge2$. For $Z\in\mathcal Z^\circ(M)$
of rank at most $j-2$, let $d(Z)$ count the elements $e\notin Z$
for which $Z\cup\{e\}$ is a flat. For nonnegative weights
$w_0,\ldots,w_{j-2}$ we have
\begin{align}
 \sum_{e\in E}\sum_{i=0}^{j-2}w_i a_i(M/e)
 &=
 \sum_{Z\in\mathcal Z^\circ(M)} |Z| w_{\rho(Z)-1}
   +\sum_{\substack{Z\in\mathcal Z^\circ(M)\\ \rho(Z)\le j-2}}
         d(Z) w_{\rho(Z)} .\label{eq:weightexact}
\end{align}
Indeed, a nonempty proper cyclic flat $Y$ of $M/e$ lifts to
a proper flat $F=Y\cup\{e\}$ of $M$. Deleting any element of $Y$
preserves the rank of $F$ by the contraction rank formula.
If $F$ is cyclic, the pair $(F,e)$ contributes to the first sum.
Otherwise $e$ is the sole coloop of $M|F$. Then $Y$ is cyclic in
$M$ and is a flat since $\cl_M(Y)\subseteq F$ and
$e\notin\cl_M(Y)$. This gives the second sum. Conversely, a pair
in the first sum yields $Z\setminus\{e\}$ in $M/e$, which is
nonempty since $M$ is loopless. A pair in the second yields $Z$
itself, since $e$ is a coloop of $M|(Z\cup\{e\})$. In particular,
a nonsingleton parallel class containing $e$ yields the nonempty
loop set of $M/e$.

\begin{theorem}[A recursive packing bound]\label{thm:higherrank}
For $R\ge5$ and $n\ge 2R^2+2R+2$,
\begin{equation}\label{eq:johnson-sandwich}
 2+\alpha(J(n,R))\ \le\ z_{n,R}=z_{n,n-R}\ \le\ 2+J_R(n),
\end{equation}
where $\alpha$ denotes the maximum stable set size. More precisely,
put $L=n-(2R^2+2R+2)\ge0$ and $\eta=(R+L)/(2R)$.
If $J_R(n)-\alpha(J(n,R))<\eta$, then
$z_{n,R}=2+\alpha(J(n,R))$ and every maximizing rank-$R$ matroid is paving.
If the packing bound is attained, the value is $2+J_R(n)$.
For example, whenever a Steiner system $S(R-1,R,n)$
exists in this range,
\[
                   z_{n,R}=2+\binom n{R-1}/R .
\]
\end{theorem}

\begin{proof}
The sparse paving construction of Theorem~\ref{thm:max} gives the lower
bound. Its ground set is cyclic since $n\ge R+2$, as in~\eqref{eq:zres}.
Fix $R$ for the proof of the upper bound. For $3\le j\le R$ and a
rank-$j$ matroid on $m$ elements put
\[
 w_{j,i}=\frac{\binom{R}{j-i-1}}{\binom{j}{i+1}}\quad(0\le i<j),
 \qquad W_j(M)=\sum_{i=0}^{j-1}w_{j,i}a_i(M),\qquad
 m_j=2R^2+L+8+2(j-3).
\]
We prove $W_j(M)\le J_j(m)$ for $m\ge m_j$ by induction on $j$.
The weights satisfy $(i+1)w_{j-1,i-1}=j w_{j,i}$ for $1\le i<j$.
For $j\ge4$ and loopless $M$, apply~\eqref{eq:weightexact} with
weights $w_{j-1,i}$. Each rank-$i$ cyclic flat in the first sum
has at least $i+1$ elements, and the second sum is nonnegative.
Since $a_0(M)=0$, this gives
\begin{equation}\label{eq:weightedind}
              jW_j(M)\le\sum_{e\in E}W_{j-1}(M/e).
\end{equation}

For $j<R$ the weights may be fractional, so we cannot simply round
down the bound for $W_j$. To account for the floors in $J_j(m)$,
we prove the following stronger estimate whenever $M$ has a circuit
of size less than $j$, including a loop.
\begin{equation}\label{eq:roundclaim}
 W_j(M)\le J_j(m)-\varepsilon_j,\qquad
          \varepsilon_j=\frac{R^2+L-j(j-1)}{2j}>0 .
\end{equation}

At rank three the weights on ranks $2,1,0$ are $1,R/3,R(R-1)/6$.
We first treat loopless matroids, proving $W_3\le D(m)$ also at
$m=m_3-1$ for use when loops occur. Let $t$ count the nonsingleton
parallel classes, as in Section~\ref{sec:rankthreecalc}. If $t=0$,
choosing one triple on each cyclic line gives $W_3\le D(m)$.
If $t=1$, then
$W_3\le D(m-1)+R/3$. By Lemma~\ref{lem:packingexact},
\[
 D(m)-D(m-1)\ge (m-8)/6 .
\]
Indeed, for even $m$ use $D(m)\ge m(m-2)/6-1$ and
$D(m-1)\le(m-1)(m-2)/6$. For odd $m$ use
$D(m)\ge m(m-1)/6-4/3$ and $D(m-1)\le(m-1)(m-3)/6$.
The difference exceeds $R/3$ for $m\ge m_3-1$, and for $m\ge m_3$
it is at least $R/3+\varepsilon_3$.

For $2\le t\le m/2$ the pair count of
Section~\ref{sec:rankthreecalc} bounds $W_3$ by the convex quadratic
\[
          \frac{R t}3+\frac{\binom{m-t}2+2\binom t2}{3}.
\]
Subtract this expression from $(m-1)(m-2)/6\le D(m)$ and
multiply by six. At $2$ and $m/2$ the resulting differences are
$2m-4R-8$ and $m^2/4-(R+3/2)m+2$, respectively.
Both are at least $R^2+L-6=6\varepsilon_3$ for
$m\ge2R^2+L+7$. For the second, use $m/4-(R+3/2)\ge1$.

If $M$ has loops, delete them and add parallel copies to reach
$m-1$ elements. Each positive-rank cyclic flat lifts by taking all
copies of its members, so none of these counts decreases. Allowing
for the original loop set gives
$W_3\le D(m-1)+R(R-1)/6$. For $m\ge m_3$ the difference bound
above gives
$D(m)-D(m-1)-R(R-1)/6\ge(R^2+R+L)/6>\varepsilon_3$.

Now let $j\ge4$ and assume both estimates at rank $j-1$.
For loopless $M$,~\eqref{eq:weightedind} gives
$W_j\le mJ_{j-1}(m-1)/j$. If $M$ is paving, every nonempty
proper cyclic flat has rank $j-1$ and weight one, so $W_j$ is an
integer and we may take the floor.

Otherwise choose a circuit of size $g<j$. If $g=j-1$, contracting
any of its elements leaves a circuit of size $j-2$. If $g<j-1$,
contracting an element outside the circuit leaves it dependent,
and contracting one inside it leaves a smaller circuit. Thus at
least $j-1$ contractions satisfy~\eqref{eq:roundclaim} at rank
$j-1$. The fractional part of $mJ_{j-1}(m-1)/j$ is at most
$(j-1)/j$, whence
\[
 W_j\le J_j(m)+\frac{j-1}{j}
               -\frac{j-1}{j}\varepsilon_{j-1}
       = J_j(m)-\varepsilon_j .
\]

If $M$ has loops, delete them and again add parallel copies to
reach $m-1$ elements. The loopless argument at rank $j$ applies
at $m-1$ because $m-2\ge m_{j-1}$. Hence
$W_j(M)\le J_j(m-1)+w_{j,0}$. By the recursion for $J_j$,
monotonicity of $J_{j-1}$ and the residue construction,
\[
 J_j(m)-J_j(m-1)
 \ge\left\lfloor\frac{J_{j-1}(m-1)}j\right\rfloor,\qquad
 J_{j-1}(m-1)\ge\frac{\binom{m-1}{j-1}}{m-1}.
\]
Write $B=\binom{m-1}{j-1}/(m-1)$ and $C=\binom R{j-1}$.
Since $3\le j-1\le (m-1)/2$, we have
$B\ge(m-2)(m-3)/6\ge R^2+L+2R$. Also
\[
 \frac BC=\frac1{m-1}\prod_{i=0}^{j-2}\frac{m-1-i}{R-i}
 \ge\frac{(m-1)^{j-2}}{R^{j-1}}\ge4 ,
\]
where the last step uses $j\ge4$ and $m-1\ge2R^2$.
Averaging the two bounds on $B$ gives
\[
 \left\lfloor B/j\right\rfloor
 \ge\frac{R^2+L+2R+4C}{2j}-1
 \ge w_{j,0}+\varepsilon_j ,
\]
since $w_{j,0}=C/j$ and $R\ge j$. This proves the induction step
with loops.

At $j=R$ we have $m_R=n$ and all weights equal one. Adding at
most two end flats gives the upper bound. For a nonpaving matroid
the bound decreases by $\varepsilon_R=\eta$. Under the strict gap
hypothesis this puts its count below the sparse paving lower bound.
For a paving matroid the nonempty proper cyclic flats are the large
hyperplanes. Choosing $R$ elements of each gives a stable family,
since any common $(R-1)$-set would span both hyperplanes. Thus every
maximizer under the gap hypothesis is paving and has exactly
$2+\alpha(J(n,R))$ cyclic flats.

A Steiner system has $\binom n{R-1}/R$ blocks. This is also an
upper bound on $J_R(n)$, obtained by replacing $D(m)$ with
$\binom m2/3$ and omitting the floors. The two bounds therefore
coincide.
\end{proof}

For fixed $R$, the design existence theorem of Keevash~\cite{Keevash}
and the alternative proof of Glock, K\"uhn, Lo and Osthus~\cite{GKLO}
give the Steiner conclusion at every sufficiently large admissible
order. The admissibility conditions are
$(R-i)\mid\binom{n-i}{R-1-i}$ for $0\le i\le R-2$.
Deleting one point from such a design gives a second family of
orders at which the recursive bound is attained.

\begin{corollary}\label{cor:puncture}
Suppose $R\ge5$, $n\ge 2R^2+2R+2$ and a Steiner system
$S(R-1,R,n+1)$ exists. Then $z_{n,R}=2+J_R(n)$ and every
rank-$R$ maximizer is paving.
\end{corollary}
\begin{proof}
We show by induction on $j$ that deleting one point and all
incident blocks from an $S(j-1,j,m+1)$ leaves $J_j(m)$ blocks.
For $j=3$ the deleted triples pair off the $m$ remaining points.
These are exactly the uncovered pairs, so the retained triples
number $(\binom m2-m/2)/3=m(m-2)/6$. This attains the upper
bound obtained by counting triples at each point.

For $j>3$, take the link at a remaining point, removing that
point from the blocks containing it. Taking this link commutes
with discarding blocks through the deleted point. The original
link was an $S(j-2,j-1,m)$, so by induction the remaining link
has $J_{j-1}(m-1)$ blocks. Counting incidences over the $m$
remaining points gives $mJ_{j-1}(m-1)/j$ blocks, already an
integer and hence equal to $J_j(m)$. Apply Theorem~\ref{thm:higherrank}
with $j=R$ and $m=n$.
\end{proof}

For each fixed $R$ this adds all sufficiently large $n$ for which
$n+1$ is admissible. The two order classes are disjoint, since
admissibility at $i=R-2$ requires the order to have the parity of $R$.

\subsection{An exact bound in rank four}\label{sec:rankfour}

Each nonempty proper cyclic flat $Z$ contributes $4/|Z|$ at each
of its elements. For a loopless matroid, the sum at $e$ can be
bounded using the rank-three contraction $M/e$. Only for $n=9,11$
will we need to compare the sums at different elements.

\begin{theorem}\label{thm:rankfour}
For $n\ge8$ sparse paving matroids attain the maximum, and
\begin{equation}\label{eq:rankfour}
 z_{n,4}=z_{n,n-4}=2+\left\lfloor\frac n4D(n-1)\right\rfloor .
\end{equation}
\end{theorem}

The lower bound uses the maximum quadruple packing theorem,
completed by Bao and Ji~\cite[Theorem~4.9]{BaoJi}. Its Johnson
bound is $\lfloor nD(n-1)/4\rfloor$, including the correction for
$n\equiv0\pmod6$, when the inner triple packing bound drops by
one. For the upper bound we use the rank-three calculation.
We also give direct constructions for two infinite families of
orders.

\subsubsection*{A bound from a single contraction}
Let $M$ be a loopless rank-four matroid on $n$ elements. For
$e\in E$ put
\[
        c_e=\sum_{\substack{Z\in\mathcal Z^\circ(M)\\e\in Z}}\frac4{|Z|},
 \qquad \sum_e c_e=4|\mathcal Z^\circ(M)|.
\]
Put $N=n-1$. Let $\ell$ count the loops of $M/e$ and let $m$
be the number of points of its simplification. Let $T$ consist
of the points representing nonsingleton parallel classes of $M/e$,
and put $t=|T|$. Thus $m\le N-\ell-t$.

Each $Z$ in the sum defining $c_e$ gives a nonempty proper cyclic
flat $Z\setminus\{e\}$ of $M/e$ by~\eqref{eq:weightexact}. All
such flats contain the $\ell$ loops. At rank zero only the loop
set can occur. At rank one each such flat also contains the class
of a point of $T$. At rank two, let $a$ count those supported on
two points of $T$ and $b$ those supported on at least three points.
Restoring $e$ gives the respective minimum sizes
$\ell+1,\ell+3,\ell+5,\ell+4$ for $Z$. Thus
\begin{align}
 c_e&\le\frac{4\ind_{\ell>0}}{\ell+1}
       +\frac{4t}{\ell+3}+\frac{4a}{\ell+5}+\frac{4b}{\ell+4},
       \label{eq:charge4}\\
 a&\le\binom t2,\qquad
 b\le\min\left\{D(m),\left\lfloor\frac{\binom m2-a}{3}\right\rfloor,
               \binom t2+\binom{m-t}2-a\right\}.\label{eq:chargepairs}
\end{align}
For the first two bounds on $b$, choose a triple on each longer
line. The resulting packing uses none of the $a$ pairs already
counted. For the third, each longer line contains two points of
$T$ or two outside $T$, and each pair determines a unique line.

\begin{lemma}\label{lem:bulkcharges}
For $N\ge7$ we have $c_e\le D(N)$ unless all three conditions
$N\in\{8,10\}$, $\ell=0$ and $t=N/2$ hold.
For $N=10$, $\ell=0$ and $1\le t\le4$, one has
$c_e\le 13-7/15$.
\end{lemma}
\begin{proof}
Suppose first that $\ell=0$. For $t=0$ the bound follows from
$b\le D(N)$. For $t=1$ we have $c_e\le4/3+D(N-1)$.
For $N\ge11$ we have $D(N)-D(N-1)\ge2$. Indeed, this difference
is integral and at least $(N-8)/6>1$ for $N\ge15$.
For $N=11,12,13,14$ the differences are $4,3,6,2$, respectively,
by Lemma~\ref{lem:packingexact}.
For $t\ge2$ discard the floor in the middle bound
of~\eqref{eq:chargepairs} and use $m\le N-t$ to get
\[
      c_e\le \tfrac43 t+\tfrac13\binom{N-t}2+\tfrac7{15}\binom t2 .
\]
The right side is convex in $t$. For $N\ge15$ evaluate it at
$2$ and $N/2$. Subtracting each value from $(N-1)(N-2)/6$ and
multiplying by six gives $2N-114/5$ and $(2N^2-29N+10)/5$,
both nonnegative. For $N=11,12,13,14$, the larger of the values
at $2$ and $\lfloor N/2\rfloor$ is respectively
$49/3,20,22,392/15$. These are bounded by the corresponding
values $17,20,26,28$ of $D(N)$.

If $\ell\ge1$ and $N\ge12$, the last three terms
of~\eqref{eq:charge4} sum to at most $D(N-1)$ by the loopless
estimate, since $m\le N-1-t$ and the denominators only increase.
Hence $c_e\le2+D(N-1)\le D(N)$.

The table gives bounds on $15c_e$ for successive values of $t$
starting at zero, before the refinement for $t=1$.
\begin{center}
\small
\begin{tabular}{@{}rllr@{}}
\toprule
 $N$ & $\ell=0$ & $\ell\ge1$ & $15D(N)$\\
\midrule
7 & $105,80,82,99$ & $78,69,82,105$ &105\\
8 & $120,125,112,114,152$ & $114,93,94,107$ &120\\
9 & $180,140,145,144,158$ & $126,129,118,119,150$ &180\\
10& $195,200,172,186,176,220$ & $174,141,144,143,154$ &195\\
11& $255,215,220,216,206,226$ & $186,189,166,177,168,205$ &255\\
\bottomrule
\end{tabular}
\end{center}
To reproduce the entries, take $s=0$ in the column $\ell=0$
and $s=1$ in the column $\ell\ge1$. Put $m_0=N-s-t$,
$A=\binom t2$, $P=\binom{m_0}2$ and $U=A+\binom{m_0-t}2$.
The range is $0\le t\le\min(\lfloor(N-s)/2\rfloor,N-s-3)$,
since the simplification has rank three. Replacing $\ell$ by $s$
and $m$ by $m_0$ can only increase the bounds in
\eqref{eq:charge4} and~\eqref{eq:chargepairs}. To the first two
terms in~\eqref{eq:charge4} at $\ell=s$ add the maximum, over
integers $0\le i\le A$, of
\[
 \frac{4i}{s+5}+\frac4{s+4}
       \min\{D(m_0),\lfloor(P-i)/3\rfloor,U-i\}.
\]
Here $D(3)=D(4)=1$ and $D(5)=2$ by inspection. For example, when
$N=8$, $s=0$ and $t=3$, we have $m_0=5$, $A=3$, $P=10$ and $U=4$.
The candidates are $2,14/5,18/5,17/5$. Adding four to their
maximum gives $38/5$, hence the table entry $114$.

It remains to refine the entries with $N\in\{8,10\}$,
$\ell=0$ and $t=1$. Then $m\le N-1$. If $m<N-1$, monotonicity
and Lemma~\ref{lem:triplelift} give $D(m)\le D(N-1)-1$.
Unless $m=N-1$ and $b=D(m)$, we therefore have
$c_e\le4/3+D(N-1)-1$.

In the remaining case $m=7$ or $9$. Since $3D(m)=\binom m2$,
the triples chosen on the $b$ longer lines cover every pair.
Each such line has exactly three points, since a fourth point
would give pairs left uncovered on that line. The unique point of
$T$ belongs to $(m-1)/2$ of these triples. Each corresponding flat
has at least five labels after restoring $e$, so it contributes
at most $4/5$. Thus $c_e\le4/3+D(m)-(m-1)/10$, which gives
$c_e\le8$ for $N=8$ and $c_e\le13-7/15$ for $N=10$.
\end{proof}

\subsubsection*{The cases $n=9$ and $n=11$}
Suppose $\ell=0$ and $t=N/2$. Then every parallel class of $M/e$
is a pair. Put $h=N/2$ and let $u$ count the pairs that are
parallel in $M$. For such a pair $P$, the element $e$ is a coloop
of $M|(P\cup\{e\})$, so $P\cup\{e\}$ contributes nothing to $c_e$.
Each of the other $h-u$ pairs is independent in $M$ and forms
a three-point line with $e$. Its elements belong to singleton
parallel classes of $M$, since a further parallel copy would
remain in the same class of $M/e$.

Each line of the simplification of $M/e$ with at least three points
uses at least six labels before restoring $e$. Hence
\begin{equation}\label{eq:exceptional4}
      c_e\le\tfrac43(h-u)+\tfrac45 a+\tfrac47 b,\qquad
                       a+3b\le\binom h2 .
\end{equation}

Suppose two pairs independent in $M$ give a two-point line
counted by $a$. Their four labels together with $e$
form a five-element flat of $M$ containing two three-point lines
through $e$. These are its only three-point lines. A triple
through $e$ on a line would give a parallel pair in $M/e$, and a
triple missing $e$ contains two labels from the same pair, whose
line already contains $e$.

At any of the four other labels $f$, contraction thus gives one
pair and two singleton classes within the flat. No label outside
the flat can become parallel to either singleton, since it would
then lie in the closure of that singleton together with $f$.
Consequently $M/f$ has no loops, and its number $t_f$ of
nonsingleton parallel classes satisfies $1\le t_f<N/2$.

\begin{proof}[Proof of Theorem~\ref{thm:rankfour}]
Choose $e$ maximizing $c_e$. If $c_e\le D(N)$, summing gives
$4|\mathcal Z^\circ(M)|\le nD(N)$. Suppose now that $c_e>D(N)$.
By Lemma~\ref{lem:bulkcharges}, $N=8$ or $10$, $\ell=0$ and
$t=N/2$. On the $N/2$ parallel classes of $M/e$ form the graph
whose edges are the $a$ two-point lines counted above.

For $N=8$, if $c_e\le 8+1/3$, the sum is at most $75$, hence
at most $72$ by divisibility by four. Suppose $c_e>8+1/3$.
By~\eqref{eq:exceptional4}, $b\ge1$ would
give $c_e\le16/3+12/5+4/7<8+1/3$. Thus $b=0$.
For $u=0$ at least four edges are needed, so the graph on four
vertices has no isolated vertex. For $u=1$ all six edges are
needed, and larger $u$ is impossible.

Every pair independent in $M$ therefore has a neighbor independent
in $M$, and the preceding argument applies to both its elements.
Contracting a member of a parallel pair in $M$ creates a loop.
Hence $c_f\le8$ for every $f\ne e$ by Lemma~\ref{lem:bulkcharges}.
Since $c_e\le152/15$, the sum is less than $76$ and again at most $72$.

For $N=10$ we have $c_e>13$. Again $b=0$, since
$20/3+28/5+4/7<13$. For $u=0$ at least eight edges are needed,
so none of the five vertices is isolated. For $u=1$ all ten
edges are needed, and larger $u$ is impossible. As before,
$c_f\le13$ whenever $f\ne e$. At least one edge joins two pairs
independent in $M$, so at least two elements $f$ satisfy the
sharper bound $c_f\le13-7/15$ by Lemma~\ref{lem:bulkcharges}.
Since $c_e\le220/15=13+5/3$, the sum is at most
$11\cdot13+5/3-14/15<144$. Divisibility by four gives the
upper bound $140$.

For every loopless $M$ this proves
\[
             |\mathcal Z^\circ(M)|\le\lfloor nD(n-1)/4\rfloor .
\]
If $M$ has loops, remove them and add parallel copies to return to
$n$ elements. As in the proof of Theorem~\ref{thm:higherrank},
this cannot decrease the total count. Applying the loopless bound
and allowing for the two end flats gives the desired upper bound.

For the reverse inequality, any maximum quadruple packing yields a
sparse paving matroid by deleting its blocks from the bases of the
uniform matroid. The two end flats are cyclic. By the quadruple packing
theorem cited above the number of blocks is exactly $\lfloor nD(n-1)/4\rfloor$.
Duality proves the corank assertion.
\end{proof}

For $n=2^k\ge8$, take the points of $\Ftwo^k$ and the quadruples
with zero sum. Each triple determines a unique fourth point,
distinct from all three. This gives $\binom n3/4$ blocks.
Each point belongs to $\binom{n-1}2/3$ blocks, so deleting one
point and all its incident blocks leaves $(n-1)(n-2)(n-4)/24$
quadruples on $n-1$ points. Both counts attain the bound at their
respective orders by the formula for $D$.

For rank two on $n\ge4$ labels the only possible nonempty proper
cyclic flats of positive rank are the parallel classes of size at
least two, with the loops adjoined. There are at most $\lfloor n/2\rfloor$
such classes and at most one cyclic flat at each of ranks zero and
two. Taking $\lfloor n/2\rfloor$ parallel classes, each of size
at least two, attains $2+\lfloor n/2\rfloor$. It follows from
the free case, duality and the rank-three formula that the rank-four
maxima for $n=4,5,6,7$ are $1,2,5,9$, respectively.

\setsectionlevel{0}
\addtocontents{toc}{\protect\addvspace{4pt}}
\section{Open questions}\label{sec:closing}

\subsection*{Schubert coefficients on elementary split faces}

Let $T$ be a set of allowed types for elementary split matroids
without loops or coloops. Let $p$ count the orbits of
$t\mapsto\bar t$ contained in $T$. When does the dimension-$(n-1)$
Schubert vector on $\mathcal E_T$ have affine rank
$|T|-\max(0,p-1)$, the rank of all invariant additive valuations
(Theorem~\ref{thm:splitker})?

For $r\ge3$ and $q\ge2$ this holds when the ranks in $T$ lie in
$\{1,r-1\}$ (Theorem~\ref{thm:boundary}). This covers the entire
elementary split face in rank three and, by duality, in corank
three. The next case is a pair of complementary ranks $s,r-s$
with $1<s<r-1$. On the full face without loops or coloops,
equality already fails for $r=3$ and $q\ge5$
(Corollary~\ref{cor:rankthreecompare}).

\subsection*{Adjacency after averaging}

Can the criterion of Theorem~\ref{thm:branch26} for nested
matroids be extended to matroids whose cyclic flats have width
two? A subchain may then have several maximal extensions.

For the unlabeled adjacency problem of Ferroni and
Fink~\cite[Question~7.4]{FF}, is there a polynomial-time
algorithm at fixed rank when $n$ is given in unary?
Theorem~\ref{thm:certedge} gives certificates of polynomial size
for nonadjacency. Section~\ref{sec:trades} settles rank two.

\subsection*{The number of cyclic flats}

For $2\le r\le n-2$, deleting a maximum stable family in $J(n,r)$
from the bases of $U_{r,n}$ gives a sparse paving matroid with
$2+A_r(n)$ cyclic flats. Together with $U_{r,n}$ it determines
a cube of maximum dimension $A_r(n)$. In rank three, parallel
classes can give more cyclic flats. In rank four,
$z_{n,4}=2+A_4(n)$ for $n\ge8$. Does $z_{n,r}=2+A_r(n)$ hold for
each fixed $r\ge5$ and all sufficiently large $n$?

Bonin and de Mier~\cite[Problem~6.2]{BdM} ask for the exact
maximum $z_n$ without a rank constraint. Can the exceptional
set in Theorem~\ref{thm:mostorders} be removed? One approach is
to exclude short circuits and cocircuits in all sufficiently
large extremizers. The exact difference $z_n-2-A(n)$ would
remain to be determined.

\FloatBarrier
\addtocontents{toc}{\protect\addvspace{3pt}}
\section*{Declaration of generative AI use}
\addcontentsline{toc}{section}{Declaration of generative AI use}
During the preparation of this manuscript, OpenAI's ChatGPT and Codex
were used to explore mathematical constructions and proof strategies,
develop and refine mathematical arguments, search the literature,
perform computational checks, and assist with manuscript preparation.
The authors take full responsibility for the mathematical content
and the final manuscript.

\end{document}